\newcommand{\bun}{\bar u_n}
\newcommand{\Tr}{\operatorname{Tr}}
\newcommand{\Leb}{\operatorname{Leb}}

\newcommand{\MA}{\mathfrak{A}}

\newcommand{\BI}{\mathbb{I}}
\newcommand{\CX}{\mathcal{X}}

\newcommand{\ZZ}{\mathbb{Z}}
\newcommand{\calH}{\mathscr{H}}

\newcommand{\myspacenO}{{L^{{m_\ep } }(0,T;H^{-\sfrac 12}_{r_\ep} )}}
\newcommand{\myspacenOv}{{L^{{m_\ep } }(0,T;H^{1-\sfrac 12}_{r_\ep})}}
\newcommand{\myspace}{{\CM^{{m_\ep} }(0,T;H^{-\frac 12}_{r_\ep}(\CO))}}
\newcommand{\myspacev}{{\CM^{{m_\ep} }(0,T;H^{\sfrac 12}_{r_\ep}(\CO))}}
\newcommand{\myspaceu}{{\CM^{{m} }(0,T;H^{-\frac 12}_{r}(\CO))}}

\newcommand{\Reinsn}{R_1^{n_1,n_2}}

\newcommand{\eqnnref}{(\eqref{Tsysu}-\eqref{Tsysv})_{n_1,n_2}}
\newcommand{\vnn}{v_{n_1,n_2}}
\newcommand{\unn}{u_{n_1,n_2}}
\newcommand{\CRnn}{\mathcal{R}_{n_1,n_2}}
\newcommand{\CTnn}{\mathcal{T}_{n_1,n_2}}

\newcommand{\bunn}{\bar{u}^{n_1,n_2}}
\newcommand{\bvnn}{\bar{v}^{n_1,n_2}}
\renewcommand{\bun}{{\bar u_n}}
\newcommand{\bvn}{{\bar v_n}}

\newcommand{\porous}{q} %\infty}

\newcommand{\Div}{\mbox{div}}
\newcommand{\DeltaA}{\Delta}
\newcommand{\pmat}{\begin{matrix}}
\newcommand{\emat}{\end{matrix}}

\newcounter{lil11}

\newcounter{lil22}

\newcommand{\baray}{\begin{array}{rcl}}
\newcommand{\earay}{\end{array}}
\newcommand{\barray}{\begin{array}{rcl}}
\newcommand{\earray}{\end{array}}

\newcommand\dela[1]{}

\newcommand{\bcase}{\begin{cases}}
\newcommand{\ecase}{\end{cases}}

\newcommand\del[1]{}

\del{

\newcommand\del[1]{}
}

\newcommand{\lk}{\left}

\newcommand{\rk}{\right}

\newcommand{\LL}{{\rm I \kern -0.2em L}}

\newcommand{\ep} {\varepsilon }

\newcommand{\be} {\begin{enumerate} }
\newcommand{\ee} {\end{enumerate} }

\newcommand{\CO}{{{ \mathcal O }}}
\newcommand{\CK}{{{ \mathcal K }}}

\newcommand{\CH}{{{ \mathcal H }}}

\newcommand{\CM}{{{ \mathcal M }}}

\newcommand{\CP}{{{ \mathcal P }}}
\newcommand{\BF}{{{ \mathbb{F} }}}
\newcommand{\CF}{{{ \mathcal F }}}

\newcommand{\CL}{{{ \mathcal L }}}

\newcommand{\RR}{{\mathbb{R}}}

\newcommand{\NN}{\mathbb{N}} %\newcommand{\OWi}{\mbox{ otherwise }}

\newcommand{\SubX}{\mathcal{X}_\MA(R_1)}

\newcommand{\PP}{{\mathbb{P}}}

\newcommand{\EE}{ \mathbb{E} }

\newcommand{\DEQS}{\begin{eqnarray*}}
\newcommand{\EEQS}{\end{eqnarray*}}
\newcommand{\DEQSZ}{\begin{eqnarray}}
\newcommand{\EEQSZ}{\end{eqnarray}}
\newcommand{\DEQ}{\begin{eqnarray}}
\newcommand{\EEQ}{\end{eqnarray}}

\newcounter{lil1q}
\newenvironment{steps}
{\begin{list}{\bfseries Step (\Roman{lil1q})}
{\usecounter{lil1q}
\setlength{\leftmargin}{0pt}
\setlength{\topsep}{4pt}
\setlength{\itemsep}{6pt}
\setlength{\parsep}{0pt}
\setlength{\partopsep}{0pt}
\setlength{\itemindent}{0.1cm}
\setlength{\parskip}{0pt}}}
{\end{list}}
\documentclass[11pt]{amsart}

\usepackage[T1]{fontenc}
\usepackage[utf8]{inputenc}
\usepackage{lmodern}       % Better font rendering
\usepackage{microtype}     % Improves spacing

\usepackage[a4paper,margin=0.8in]{geometry}

\usepackage{amsmath,amssymb,amsfonts,mathrsfs}
\usepackage{mathtools}     % Extensions of amsmath

\usepackage{xcolor}
\usepackage{todonotes}     % Remove for final submission

\usepackage{enumitem}
\usepackage{xfrac}

\usepackage[colorlinks=true,
            linkcolor=blue,
            citecolor=blue,
            urlcolor=blue]{hyperref}

\setlist{itemsep=2pt, topsep=4pt}

\usepackage{bbm}

\usepackage{framed}
\newtheorem{theorem}{Theorem}[section]
\newtheorem{notation}{Notation}[section]
\newtheorem{claim}{Claim}[section]
\newtheorem{lemma}[theorem]{Lemma}%[section]
\newtheorem{corollary}[theorem]{Corollary}%[section]
\newtheorem{hypo}[theorem]{Assumption}%[section]
\newtheorem{example}[theorem]{Example}%[section]

\newtheorem{definition}[theorem]{Definition}%[section]
\newtheorem{remark}[theorem]{Remark}%[section]

\newtheorem{proposition}[theorem]{Proposition}%[section]
\numberwithin{equation}{section}

\numberwithin{equation}{section} \allowdisplaybreaks

\begin{document}

\title[The stochastic Keller--Segel model in porous media]{
Degenerate Stochastic Keller--Segel Dynamics in 2D: Global Weak Solvability for $q > \frac{4}{3}$
}

\author{Erika Hausenblas}
   \address{%
   Department of Mathematics,
	Montanuniversitaet Leoben,
	Austria.}
\email{erika.hausenblas@unileoben.ac.at}
\author[Debopriya Mukherjee]{Debopriya Mukherjee}
\address{%
Department of Mathematics, Indian Institute of Technology Indore, India.
	}
\email{debopriya@iiti.ac.in}

\author[A. A. Panda]{Akash Ashirbad Panda}
\address{%
Department of Mathematics, Indian Institute of Technology Indore, India.
	}
%% TODO (authors): complete the local part of the third author's address.
\email{akashpanda@iiti.ac.in}

%\subjclass
\date{\today}
%\thanks{}

\date{\today}

\begin{abstract}
We study a stochastic Keller--Segel system with porous-medium diffusion driven by multiplicative Wiener noise on the two-dimensional flat torus
$\mathbb{T}^2=[0,2\pi]^2$. The model couples degenerate nonlinear diffusion with chemotactic aggregation under random environmental fluctuations.

We prove the existence of global probabilistic weak solutions for every diffusion exponent $q>\frac43$, without any upper restriction on $q$. Unlike the deterministic problem, the stochastic system cannot be handled by pathwise energy estimates alone: the multiplicative noise generates It\^o correction and martingale terms, forcing the energy and entropy estimates to be established in expectation and at higher moment levels. This causes a loss of integrability near the lower threshold, while the stochastic forcing weakens time compactness and complicates the identification of the nonlinear term $u\nabla v$ along random approximations.

Our proof combines a self-consistent cut-off approximation, variational methods for the stochastic porous-medium equation, semigroup estimates for the chemoattractant equation, and a Schauder--Tychonoff type fixed-point argument at the level of laws. Uniform energy and entropy bounds, higher moment estimates, fractional Sobolev regularity, and stochastic compactness then yield the convergence required to pass to the limit and construct global probabilistic weak solutions.
\end{abstract}

%In two space dimensions the deterministic theory identifies $q_c=2-\frac2d=1$ as the critical exponent, so that every $q>1$ is subcritical; our result covers the range $q>\frac43$, and the remaining interval $1<q\le\frac43$ is left open. The periodic setting is used for the explicit spectral realisation of the noise and to avoid boundary terms in the a priori estimates; the argument is otherwise insensitive to it, and the method is expected to extend to a bounded domain with no-flux boundary conditions under suitable boundary regularity, the only additional ingredient being the estimation of one boundary integral. To the best of our knowledge, a global existence theory for this system --- porous-medium diffusion coupled to Keller--Segel chemotaxis, driven by linear multiplicative Stratonovich noise, in two dimensions, at the level of probabilistic weak solutions --- has not previously been available.
%\end{abstract}

\maketitle


\vspace{0.2cm}


\section{Introduction}

\subsection*{Chemotaxis and the classical Keller--Segel model}

Chemotaxis is the directed movement of cells along chemical gradients, observed
in bacteria, slime moulds, and other microorganisms. Its classical macroscopic
description is the Keller--Segel--Patlak model, coupling the cell density $u$,
which diffuses while being advected up the gradient of a chemoattractant $v$
through the flux $\nabla u-\chi u\nabla v$ ($\chi>0$ the chemotactic
sensitivity), to an evolution equation for $v$ accounting for production,
degradation, and diffusion. The model captures aggregation, pattern formation,
and, in certain regimes, finite-time blow-up; for surveys see Horstmann
\cite{horstmann1,horstmann2}, Hillen and Painter \cite{hillen1}, Bellomo
\emph{et al.} \cite{bellomo1}, Biler \cite{biler2}, and Perthame \cite{perthame}.
Its best-known feature is the two-dimensional \emph{critical-mass phenomenon}
under linear diffusion: below a threshold mass solutions are global and regular,
above it aggregation may overcome diffusion and produce finite-time blow-up. See
\cite{MR2226917,Dolbeault2004} for the optimal critical mass and
\cite{HerreroVelazquez1997} for the blow-up mechanism.

\subsection*{Porous-medium diffusion and nonlinear Keller--Segel models}

When cell mobility depends on local density, linear diffusion is too
restrictive, which motivates nonlinear variants of the Keller--Segel model.
A common choice replaces the Laplacian by the porous-medium term
$\Delta(|u|^{q-1}u)$, $q>1$, or more generally by
$\nabla\!\cdot\!(\mathrm D(u)\nabla u)$ with $\mathrm D(u)\sim|u|^{q-1}$.
Diffusion then strengthens where the density is high and weakens where it is
low, altering the diffusion--attraction balance so that the classical
critical-mass scenario need no longer govern the dynamics.

In the deterministic setting this leads to the Keller--Segel type system
\DEQSZ\label{sys1}
\left\{
\begin{array}{rcll}
	d u(t,x)
	&=&
	\Big(r_u \Delta u^{[\porous]}(t,x)
	-\chi\,\nabla\!\cdot\!\big(u(t,x)\nabla v(t,x)\big)\Big)\,dt,
	& t\ge0,\ x\in\CO,\\
	d v(t,x)
	&=&
	\big(r_v \Delta v(t,x)+\beta u(t,x)-\alpha v(t,x)\big)\,dt,
	& t\ge0,\ x\in\CO,
\end{array}
\right.
\EEQSZ
where $\porous>1$, $\CO\subset\RR^d$ is a bounded domain, and $\xi^{[\porous]}= |\xi|^{\porous-1} \xi$.

The deterministic theory with nonlinear diffusion is extensive. Burger, Di
Francesco, Dolak-Struss, and Markowich
\cite{BurgerDiFrancescoDolakStrussMarkowich2006Overcrowding} showed how nonlinear
diffusion and volume-filling prevent overcrowding; Sugiyama and collaborators
\cite{Sugiyama2006SubcriticalSupercritical,SugiyamaKunii2006PowerDrift,Sugiyama2007TimeGlobalDegenerate}
studied global existence, blow-up, and asymptotics across diffusion regimes;
Blanchet, Carrillo, and Laurencot
\cite{BlanchetCarrilloLaurencot2009CriticalMass} established critical-mass
phenomena under nonlinear diffusion. For bounded domains and
parabolic--parabolic systems, Ishida and Yokota \cite{IshidaYokota2012WeakSolutions}
proved global weak solutions and Tao and Winkler
\cite{TaoWinkler2012QuasilinearSubcriticalSensitivity} boundedness; logistic
damping is treated by Jin \cite{Jin2017NonlinearDiffusion}, and porous effects in
multiscale chemotaxis by Porter \emph{et al.} \cite{Porter2011}. In sum,
porous-medium diffusion can substantially enlarge the global-existence regime and
modify the blow-up scenario.

\subsection*{Motivation for stochastic modelling}

Real biological systems are inevitably influenced by random effects:
environmental fluctuations, variability in chemical production, and stochastic
cellular responses. Since the deterministic Keller--Segel equations arise by
averaging microscopic interactions, in which small-scale fluctuations are
averaged out, stochastic perturbations are a natural way to reintroduce the
variability that remains relevant macroscopically. Such perturbations can be
significant: noise may alter long-time statistics or even regularise the
dynamics --- for instance, stochastic forcing can restore a unique ergodic
invariant measure where the deterministic dynamics fails to have one
\cite{hairer} --- and, in biological settings, may influence pattern formation
and transitions between states \cite{karig,noise4,noise5}. This motivates the
study of stochastic chemotaxis models.

\subsection{The stochastic Keller--Segel system}

We study the system in which both unknowns are perturbed by multiplicative noise,
\[
\begin{aligned}
du &= \big(r_u\Delta |u|^{\porous-1}u-\chi\Div(u\nabla v)\big)dt+\sigma_u\,u\circ dW_1,\\
dv &= (r_v\Delta v-\alpha v+\beta u)dt+\sigma_v\,v\circ dW_2,
\end{aligned}
\]
with Wiener processes $W_1,W_2$, posed on the two-dimensional flat torus
$\CO=\mathbb{T}^2=[0,2\pi]^2$ (periodic boundary conditions). The torus is chosen
for two reasons: the noise then has the explicit spectral realisation through
which we verify its regularity hypothesis, and the integrations by parts in the a
priori estimates produce no boundary terms. Neither is essential; Section~\ref{sec:conclusion}
indicates what to add for a bounded domain with the physically natural no-flux
conditions. Multiplicative noise is natural in population dynamics, the
fluctuation intensity depending on population size; more generally $\sigma_u u$
may be any Lipschitz $g(u)$ with $g(0)=0$.

\subsection*{Additional difficulties in the stochastic setting}

The stochastic problem is considerably more delicate than its deterministic
counterpart. Multiplicative noise introduces It\^o correction and martingale
terms, forcing the energy and entropy estimates to be derived in expectation
and at higher moment levels. Each interpolation and absorption step therefore
consumes moments of the random mass, leading to the threshold
$q>\frac43$. In addition, stochastic forcing weakens time compactness, while
the nonlinear product $u\nabla v$ must be identified along random sequences.
Thus deterministic compactness arguments do not suffice; the proof requires
tightness of laws, stochastic representation, and a fixed-point construction
on a possibly new stochastic basis.

\subsection{Related stochastic literature and contribution}\label{ssec:stochlit}

Stochastic Keller--Segel models have attracted growing interest, but mostly with
linear diffusion: the one- and two-dimensional cases in
\cite{EH+DM+TT_2020,EH+DM+JL_2020, EH+DM+TT_2026}, chemorepulsion in \cite{Chev}, modified
chemical dynamics in \cite{Misiats}, and coupling with stochastic
Navier--Stokes in \cite{tusheng}. As our density equation is of porous-medium
type, the stochastic porous-medium literature is also relevant: the monograph of
Barbu, Da Prato, and R\"ockner \cite{roeckner}, the solvability and long-time
results of Dareiotis, Gerencser, and Gess \cite{gess2019,gess2019a}, and the
recent estimates of \cite{gessrecent}.

\smallskip

\noindent \textbf{Main contribution.}
To the best of our knowledge, the specific system treated here --- two-dimensional
Keller--Segel chemotaxis with porous-medium diffusion $\Delta u^{[q]}$, coupled to
a chemoattractant equation and driven by linear multiplicative Stratonovich noise
--- has not previously been analysed at the level of global probabilistic weak
solutions; existing stochastic work addresses either linear diffusion or the
porous-medium equation without chemotactic coupling (see
Section~\ref{ssec:stochlit}). We construct such a solution by combining
variational techniques for stochastic porous-medium equations with semigroup
methods for the chemoattractant equation, the key device being a stochastic
Schauder--Tychonoff fixed-point argument that decouples porous diffusion from
chemotactic interaction and yields solutions on arbitrary time intervals.

\smallskip

\noindent
\label{sec:intro-range}
\textbf{On the admissible range of $q$.}
In dimension $d$ the scaling-critical exponent is $q_c=2-\frac2d$, so in two
dimensions $q_c=1$: every $q>1$ is \emph{subcritical}, and deterministically
global existence for arbitrary mass is known throughout, with no upper
restriction on $q$ --- see Sugiyama
\cite{Sugiyama2006SubcriticalSupercritical,Sugiyama2007TimeGlobalDegenerate},
Sugiyama and Kunii \cite{SugiyamaKunii2006PowerDrift}, Blanchet, Carrillo and
Laurencot \cite{BlanchetCarrilloLaurencot2009CriticalMass}, and, on bounded
domains, Ishida and Yokota \cite{IshidaYokota2012WeakSolutions} and Tao and
Winkler \cite{TaoWinkler2012QuasilinearSubcriticalSensitivity}. Thus $q>1$ is the
range one expects to reach, and any interior threshold is an artifact of the
method. These works use bounded domains with no-flux conditions; since the
scaling giving $q_c$ is local, the critical exponent is unchanged on
$\mathbb{T}^2$.

In the stochastic setting every interpolation and Young step is performed under
an expectation and thus consumes moments of the solution. Our threshold
$q>\frac43$ comes from a single Gagliardo--Nirenberg absorption
(Lemma~\ref{lem:GNabsorb}, in Step~1b of the proof of
Proposition~\ref{uniformbound}), in which the weighted chemotactic term is
absorbed into the porous dissipation at the cost of a power of the $L^1$-mass;
that order, $\varrho(q)=\frac{q+1}{3q-4}$, blows up as $q\downarrow\frac43$,
exactly where the method stops. The interval $1<q\le\frac43$ is
\emph{open}: run with a free H\"older exponent the same step formally covers all
$q>1$, but the leftover terms become products of two Gronwall unknowns needing a
different argument in the stochastic setting; closing this is the main open
problem here. Large $q$, by contrast, causes no difficulty --- by
Remark~\ref{rem:largeq} the natural restriction $q\le3$ is removable --- so the
theorem holds for all $q>\frac43$.

The solution is probabilistically weak, the compactness argument producing a new
stochastic basis, and uniqueness remains open at this regularity: it would
require combining chemotaxis techniques \cite{EH+DM+TT_2020,Gajewski_1994} with
porous-medium methods \cite{vazques,gess2019} at a regularity beyond what is
currently available.

\subsection*{Notations}

Throughout the paper, we shall use the following notation.

\begin{notation}
Let $E$ be a Banach space, $0\le a<b<\infty$, and let $\zeta\in(0,1]$. 
We denote by $C_b^{\zeta}([a,b];E)$ the space of all bounded and $\zeta$-H\"older continuous functions $u:[a,b]\to E$, endowed with the norm
\[
\|u\|_{C_b^{\zeta}([a,b];E)}
:=
\sup_{t\in[a,b]} |u(t)|_E
+
\sup_{\substack{s,t\in[a,b]\\ s\neq t}}
\frac{|u(t)-u(s)|_E}{|t-s|^{\zeta}}.
\]
Then $C_b^{\zeta}([a,b];E)$ is a Banach space.
\end{notation}

\begin{notation}
Let $1\le p<\infty$ and $s\in\mathbb{R}$. 
The Bessel potential space (fractional Sobolev space) $H_p^s(\mathbb{R}^d)$ is defined by
\[
H_p^s(\mathbb{R}^d) :=
\left\{
f\in \mathcal{S}'(\mathbb{R}^d):
| f |_{H_p^s(\mathbb{R}^d)}
:= \left| \mathcal{F}^{-1}\big((1+|\xi|^2)^{\frac{s}{2}}\hat f(\xi)\big)
\right|_{L^p(\mathbb{R}^d)} <\infty \right\}.
\]
Here $\hat f=\mathcal{F}f$ denotes the Fourier transform of $f$, and $\mathcal{F}^{-1}$ its inverse.

For a domain $\mathcal{O}\subset\mathbb{R}^d$, the space $H_p^s(\mathcal{O})$ is defined by restriction:
\[
H_p^s(\mathcal{O})
:=
\left\{
f\in \mathcal{D}'(\mathcal{O}):
\|f\|_{H_p^s(\mathcal{O})}
:=
\inf_{\substack{g\in H_p^s(\mathbb{R}^d)\\ g|_{\mathcal{O}}=f}}
\|g\|_{H_p^s(\mathbb{R}^d)}
<\infty
\right\}.
\]
Here $g|_{\mathcal{O}}$ denotes the restriction of $g\in\mathcal{D}'(\mathbb{R}^d)$ to $\mathcal{O}$ in the sense of distributions.
\end{notation}

\smallskip

\noindent
{\bf Organization.} \ Section~2 introduces the model, the probabilistic
framework, the assumptions, the notion of probabilistic weak solution, and the
main theorem. Section~3 proves it: It\^o reformulation, cut-off approximation and
solution operator, fixed point, compactness, and globalisation. Section~4
collects the auxiliary results for the fixed-point argument (well-posedness,
continuity, compactness, invariance), Section~5 the uniform a priori estimates
for the self-consistent system, and Section~6 concluding remarks. The appendix
contains the technical estimates.

\section{Problem description and main result}

We introduce the model, the notion of probabilistic weak solution, and the main
theorem. Throughout, let $\mathfrak A=(\Omega,\CF,\BF,\PP)$ be a complete filtered probability space with filtration
$\BF=(\CF_t)_{t\ge0}$ satisfying the usual conditions.

Throughout the paper $\CO$ denotes the two-dimensional flat torus
\[
\CO:=\mathbb{T}^2=[0,2\pi]^2 ,
\]
that is, the square $[0,2\pi]^2$ with opposite sides identified, so that
$\partial\CO=\emptyset$ and all function spaces below consist of
$2\pi$-periodic functions in each variable. The periodic setting is adopted
because it carries the explicit realisation of the driving noise used in
Example~\ref{ex:noiserealisation}, and because it removes the boundary terms
that would otherwise have to be controlled in Proposition~\ref{uniformbound};
see Section~\ref{sec:conclusion}.

Furthermore, let $\calH_1$ and $\calH_2$ be two separable Hilbert spaces, and let
$W_1$ and $W_2$ be two mutually independent cylindrical Wiener processes defined on
$\calH_1$ and $\calH_2$, respectively.

We consider the following stochastic chemotaxis system:
\begin{equation}
\label{sys1noise}
\left\{
\begin{aligned}
du(t)
&=
\Big(
r_u\Delta u^{[\porous]}(t)
-
\chi\,\Div\big(u(t)\nabla v(t)\big)
\Big)\,dt
+
\sigma_u\,u(t)\circ dW_1(t),
\\
dv(t)
&=
\Big(
r_v\Delta v(t)
+
\beta u(t)
-
\alpha v(t)
\Big)\,dt
+
\sigma_v\,v(t)\circ dW_2(t),
\qquad t\ge0,
\end{aligned}
\right.
\end{equation}
where
\[
x^{[\porous]}:=|x|^{\porous-1}x,
\qquad \porous>1.
\]

The positive constants
$r_u$ and $r_v$
denote the diffusion coefficients of the cell density and the chemoattractant, respectively,
$\chi>0$ is the chemotactic sensitivity,
$\beta\ge0$ represents the production rate of the chemoattractant,
$\alpha\ge0$ is the degradation coefficient,
and
$\sigma_u,\sigma_v>0$
measure the intensity of the stochastic perturbations.

Throughout the paper,
$\Delta$
denotes the Laplace--Beltrami operator on $\mathbb{T}^2$, with
\[
D(\Delta)=H^2_2(\mathbb{T}^2).
\]
Since $\mathbb{T}^2$ has no boundary, no boundary condition has to be imposed, and
every integration by parts performed below is exact, with no boundary
contribution.

The stochastic perturbations are interpreted in the Stratonovich sense. This formulation is particularly appropriate in the present setting since it preserves the classical chain rule and naturally arises as the limit of smooth random perturbations with small correlation time. Moreover, from the modelling perspective, Stratonovich noise is often regarded as a more faithful description of intrinsic environmental fluctuations. We refer to
\cite{duan,stratonovich}
for further background on the Stratonovich integral and its applications to stochastic partial differential equations.

To establish the existence of solutions, suitable spatial regularity of the driving Wiener processes is required. We therefore impose structural assumptions on the Hilbert spaces $\calH_1$ and $\calH_2$, which guarantee that the stochastic integrals appearing in \eqref{sys1noise} are well defined and satisfy the regularity estimates needed in the subsequent analysis.

\subsection{Assumptions on the stochastic perturbations}

The driving Wiener processes are required to have suitable spatial regularity,
encoded through the Hilbert spaces on which they are defined.

\begin{hypo}\label{wiener1}
Let $\calH_1$ and $\calH_2$ be two separable Hilbert spaces which are isomorphic to Bessel potential spaces. Assume that the continuous embeddings
\[
\calH_1
\hookrightarrow
H^{\frac d2}_2(\CO),
\qquad
\calH_2
\hookrightarrow
H^2_2(\CO)
\]
are Hilbert--Schmidt.\footnote{A typical choice is $\calH_1=H_2^{\delta_1}(\CO), \ \calH_2=H_2^{\delta_2}(\CO),$ where the regularity exponents satisfy $\delta_1>d, \ \delta_2>2+\frac d2.$ In particular, for the present two-dimensional setting $(d=2)$, it is sufficient to assume $\delta_1>2, \ \delta_2>3.$}
\end{hypo}

This regularity is used repeatedly in the stochastic estimates. A standard
realisation is as follows. Let $A=\Delta$ on $\mathbb{T}^2$, $D(A)=H^2(\mathbb{T}^2)$,
and let $\{\phi_k\}$ be an $L^2(\CO)$-orthonormal eigenbasis,
$A\phi_k=-\nu_k\phi_k$, $\nu_k\ge0$; setting
$\phi_{\delta_i,k}=(1+\nu_k)^{-\delta_i/2}\phi_k$ gives an orthonormal basis of
$H^{\delta_i}_2(\CO)$, whence the expansions
$W_j(t)=\sum_{k}\phi_{\delta_j,k}\beta_k^{(j)}(t)$, $j=1,2$, with
$\{\beta_k^{(1)}\},\{\beta_k^{(2)}\}$ independent standard Brownian families. We
shall use that the embeddings $H_2^{\delta_1}\hookrightarrow L^\infty$ and
$H_2^{\delta_2}\hookrightarrow W^{1,4}$ are $\gamma$-radonifying. The following
example realises Assumption~\ref{wiener1} concretely.

\begin{example}
\label{ex:noiserealisation}
Consider the periodic domain $\CO=[0,2\pi]^2.$ A complete orthonormal basis of
$L^2([0,2\pi])$
is given by
\[
\theta_m(x)=
\begin{cases}
\dfrac{1}{\sqrt{\pi}}\sin(mx),
&
m\ge1,
\\[2mm]
\dfrac{1}{\sqrt{2\pi}},
&
m=0,
\\[2mm]
\dfrac{1}{\sqrt{\pi}}\cos(|m|x),
&
m\le-1.
\end{cases}
\]

The corresponding basis of
$L^2(\CO)$
is obtained by tensorisation: $\Theta_m(x)
=
\theta_{m_1}(x_1)\theta_{m_2}(x_2), \ m=(m_1,m_2)\in\ZZ^2.$ Moreover,
\[
-\Delta\Theta_m
=
(m_1^2+m_2^2)\Theta_m,
\]
so that the eigenvalues of the Laplacian on $\mathbb{T}^2$ are $\lambda_m
= m_1^2+m_2^2,\ m\in\ZZ^2$, each $\Theta_m$ being $2\pi$-periodic in both
variables. We note that
\[
\sum_{m\in\ZZ^2}\lambda_m^{\,\prime}\,\Theta_m^2\equiv\text{const}
\qquad\mbox{whenever the coefficients }\lambda_m^{\,\prime}\mbox{ depend on }|m|\mbox{ only,}
\]
which is what makes the It\^o--Stratonovich correction of
Remark~\ref{rem:itostrat} a genuine scalar. This is a canonical realisation
satisfying Assumption~\ref{wiener1}.

\end{example}

\subsection{Assumptions on the initial data}

As $u$ and $v$ are a cell density and a concentration, they are taken
non-negative, and suitable moments of the initial data are required for the
uniform estimates.

\begin{hypo}\label{init}
Let $u_0:\Omega\rightarrow H^{-1}_2(\CO),$ and $v_0:\Omega\rightarrow L^2(\CO)$ be two random variables defined on the stochastic basis $\mathfrak A$. Assume that

\begin{enumerate}[label=\rm(\roman*)]

\item
$u_0\ge0$ and $v_0\ge0$
$\PP$-almost surely;

\item
$(u_0,v_0)$ is $\CF_0$-measurable;

\item
we assume
\[
\EE|u_0|_{L^{\porous+1}}^{\porous+1}
+
\EE|\nabla v_0|_{L^4}^4
<
\infty ;
\]

\item
setting
\begin{equation}
\label{eq:rhoq}
\varrho(q):=\max\Big\{\frac{q+1}{3q-4},\ 2(3-q)\Big\},
\end{equation}
there exists $m\ge\varrho(q)$ such that
\begin{equation}
\label{eq:initialmoment}
\EE\left[
\Big(
1+\Leb(\CO)
+\int_\CO\big(u_0\ln u_0-u_0\big)\,dx
+|\nabla v_0|_{L^2}^2
\Big)^{m}
\right]<\infty .
\end{equation}

\end{enumerate}

\end{hypo}

\begin{remark}[On the moment condition \eqref{eq:initialmoment}]
\label{rem:momentcost}
Condition \rm{(iv)} is the price of the admissible range $q>\frac43$, and it is
not implied by \rm{(iii)}. The energy estimate of
Proposition~\ref{uniformbound} absorbs the chemotactic drift at the cost of a
power $\varrho(q)$ of the $L^1$-mass, and $L^1$-moments of that order are
supplied by Proposition~\ref{loguniformbounde} only under
\eqref{eq:initialmoment}. Since $\varrho(q)\uparrow\infty$ as $q\downarrow\frac43$,
the required moment of the initial entropy degenerates at the lower end of the
range; note also that $\varrho(q)>2$ precisely when $q<\frac95$, so that for
$q\in\big(\frac43,\frac95\big)$ the condition is strictly stronger than the
second-moment control provided by \rm{(iii)}. For $q\ge\frac95$ one may take
$m=2$.
\end{remark}

\subsection{Weak formulation}

We next formulate the notion of a weak solution on a prescribed stochastic basis. The diffusion operators are understood in the variational sense after integration by parts, which on $\mathbb{T}^2$ produces no boundary terms.

\begin{definition}[Weak solution]
\label{def:weak-solution}

Let $\mathfrak A=(\Omega,\CF,\BF,\PP)$ be a filtered probability space satisfying the usual conditions, and let
$W_1$ and $W_2$
be two independent cylindrical Wiener processes on
$\calH_1$
and
$\calH_2$,
respectively. A pair of $\BF$-adapted stochastic processes $(u,v)$ is called a \emph{weak solution} of
\eqref{sys1noise}
with initial data
$(u_0,v_0)$
on the stochastic basis
$\mathfrak A$
if, for every $\phi_1,\phi_2\in H^1(\CO)$ and every
$t\in[0,T]$,
the following identities hold $\PP$-almost surely:

\begin{align}
\langle u(t),\phi_1\rangle
&=
\langle u_0,\phi_1\rangle
-
r_u
\int_0^t
\langle
\nabla u^{[\porous]}(s),
\nabla\phi_1
\rangle
\,ds +
\chi
\int_0^t
\langle
u(s)\nabla v(s),
\nabla\phi_1
\rangle
\,ds
\notag\\
&\quad
+
\sigma_u
\sum_{k\in\BI_1}
\int_0^t
\langle
u(s)\psi_k^{(\delta_1)},
\phi_1
\rangle
\circ
d\beta_k^{(1)}(s),
\label{weak-u}
\end{align}

and

\begin{align}
\langle v(t),\phi_2\rangle
&=
\langle v_0,\phi_2\rangle
-
r_v
\int_0^t
\langle
\nabla v(s),
\nabla\phi_2
\rangle
\,ds
+
\beta
\int_0^t
\langle
u(s),
\phi_2
\rangle
\,ds -
\alpha
\int_0^t
\langle
v(s),
\phi_2
\rangle
\,ds
\notag\\
&\quad
+
\sigma_v
\sum_{k\in\BI_2}
\int_0^t
\langle
v(s)\psi_k^{(\delta_2)},
\phi_2
\rangle
\circ
d\beta_k^{(2)}(s).
\label{weak-v}
\end{align}

\end{definition}

The previous definition is formulated on a prescribed stochastic basis. Our
construction, however, does not stay on that basis. The reason is not the final
limit $n\to\infty$, but the fixed-point step: the solution operator $\CTnn$ is
compact only in the topology of convergence in law, so the Schauder--Tychonoff
type theorem applied to it returns a fixed point together with a stochastic
basis of its own, and the basis is then modified once more when the local
solutions are concatenated across the restart times. This naturally leads to the
notion of a probabilistically weak solution, which is introduced in the next
subsection; the two places at which the basis changes are identified explicitly
in Steps~\rm{(c)} and \rm{(d)} of the proof of Theorem~\ref{main.martingal}.

\subsection{Probabilistic weak solution}

Definition~\ref{def:weak-solution} fixes the stochastic basis in advance. Our
proof instead produces it: the fixed-point argument of Step~\rm{(c)} is carried
out at the level of laws, and a Skorokhod-type representation (used inside the
fixed-point theorem of \cite{hau01}) realises the resulting law as a process, so
the original basis cannot be preserved. This motivates the following notion, in
which the probability space is part of the unknown.

\begin{definition}[Probabilistic weak solution]
\label{Def:mart-sol}

A \emph{probabilistic weak solution} of \eqref{sys1noise} with initial data
$(u_0,v_0)$ consists of a complete filtered probability space
$\mathfrak A=(\Omega,\CF,\BF,\PP)$ satisfying the usual conditions, mutually
independent cylindrical Wiener processes $W_1,W_2$ on $\calH_1,\calH_2$, and
processes $(u,v)$ that satisfy the regularity requirements and the weak
identities \eqref{weak-u}--\eqref{weak-v} of Definition~\ref{def:weak-solution}
on this basis. The distinction from Definition~\ref{def:weak-solution} is that
$\mathfrak A$ and $(W_1,W_2)$ now form part of the solution rather than being
prescribed.
\end{definition}

\begin{remark}

In the It\^o framework, the above notion is usually referred to as a \emph{martingale solution}, since the stochastic integrals define local martingales. In the present work, however, the stochastic perturbations are interpreted in the Stratonovich sense, and the corresponding stochastic integrals are not martingales. To avoid this potential ambiguity, we shall consistently use the terminology \emph{probabilistic weak solution} throughout the paper, including for the auxiliary It\^o system \eqref{sys1noise.ito}, where the term \emph{martingale solution} would in fact be accurate. We prove no uniqueness statement, and accordingly make no claim that the solutions constructed below are probabilistically strong; we return to this point in Section~\ref{sec:conclusion}.

\end{remark}

\subsection{Main result}

We now state the main result: global existence of a probabilistic weak solution,
together with the a priori estimates underlying the compactness arguments of the
subsequent sections.

\begin{theorem}\label{main.martingal}

Assume that Assumptions
\ref{wiener1} and
\ref{init}
hold.
Moreover, let
\[
q>\frac43 .
\]

Then, for every $T>0$, there exists a probabilistic weak solution
\[
\left(
\Omega,\CF,\BF,\PP,
W_1,W_2,
u,v
\right)
\]
to the stochastic chemotaxis system
\eqref{sys1noise}
on the interval $[0,T]$.

Furthermore, the solution satisfies the following properties.

\begin{enumerate}[label=\rm(\roman*)]

\item
The cell density and the chemoattractant remain nonnegative --- see
Proposition~\ref{prop:nonneg} and Corollary~\ref{cor:nonneg-limit} --- that is,
\[
u(x,t)\ge0,
\qquad
v(x,t)\ge0,
\]
for
$\PP\otimes\mathrm{Leb}$-almost every
$(\omega,t,x)\in\Omega\times(0,T)\times\CO$.

\item
There exists a positive constant
$C_1=C_1(T)$,
depending only on the structural parameters and the moments of the initial data,
such that
\[
\EE\Big[\sup_{0\le t\le T}|u(t)|_{L^2}^2\Big]
+q r_u\,\EE\int_0^T\!\!\int_\CO u^{q-1}|\nabla u|^2\,dx\,dt
\le C_1\big(1+\EE|u_0|_{L^2}^2+\EE|\nabla v_0|_{L^4}^4\big).
\]

\item
with $C_2=C_2(T)$,
$\displaystyle
\EE\Big[\sup_{0\le t\le T}|u(t)|_{H^{-1}_2}^2\Big]
+\EE\int_0^T|u(t)|_{L^{q+1}}^{q+1}\,dt\le C_2.$

\item
with $C_3=C_3(T)$,
\[
\EE\Big[\sup_{0\le t\le T}|\nabla v(t)|_{L^4}^4\Big]
+\EE\int_0^T|\nabla v(t)|_{L^4}^4\,dt
+\EE\int_0^T\!\!\int_\CO|\nabla|\nabla v|^2|^2\,dx\,dt
\le C_3\big(1+\EE|\nabla v_0|_{L^4}^4+\EE|u_0|_{L^2}^2\big).
\]

\end{enumerate}

\end{theorem}

\section{The main result: Existence of a probabilistic weak solution}\label{martingale}

As discussed in the introduction, our first objective is to establish the existence of a probabilistic weak solution to the stochastic chemotaxis system. The proof is carried out for the equivalent It\^o formulation of the problem. The reason for this is that the Stratonovich stochastic integral is, in general, not a martingale, and therefore the Burkholder--Davis--Gundy inequality cannot be applied directly. Passing to the It\^o formulation overcomes this difficulty and provides the martingale structure required for the compactness arguments developed later.

The corresponding It\^o system is given by
\DEQSZ\label{sys1noise.ito}
\qquad
\lk\{
\barray
d{u}(t)
&=&
\Big(
r_u \DeltaA u^{[\porous]}(t)
-
\chi \,\mbox{div}\big(u(t)\nabla v(t)\big)
+\mu_1 u(t)
\Big)\,dt
+
\sigma_u u(t)\,dW_1(t),
\\
d{v}(t)
&=&
\Big(
r_v\DeltaA v(t)
+\beta u(t)
-
(\alpha-\mu_2)v(t)
\Big)\,dt
+
\sigma_v v(t)\,dW_2(t),
\qquad t\in[0,\infty).
\earray
\rk.
\EEQSZ

The zeroth-order terms $+\mu_1 u$ and $+\mu_2 v$ are the It\^o--Stratonovich
corrections generated by the multiplicative noises $\sigma_u u\circ dW_1$ and
$\sigma_v v\circ dW_2$; both correction coefficients are non-negative (see
Remark~\ref{rem:itostrat}). Consequently, system \eqref{sys1noise.ito} is
equivalent to the original Stratonovich system \eqref{sys1noise}. Note that in the
$v$-equation the correction $+\mu_2 v$ combines with the degradation term
$-\alpha v$ to give $-(\alpha-\mu_2)v$. The advantage of working with the It\^o formulation is that the stochastic integrals become local martingales, allowing the use of the It\^o formula together with the Burkholder--Davis--Gundy inequality throughout the analysis. For a detailed discussion of the It\^o--Stratonovich conversion and the associated correction terms, we refer the reader to Section~2.1 of \cite{EH+DM+TT_2020}.

For notational simplicity we absorb the corrections into the coefficients:
throughout the remainder of the paper we redefine
\[
\alpha:=\alpha-\mu_2,
\qquad
\mu:=\mu_1,
\]
so that the standalone drift $+\mu_1 u$ becomes $+\mu u$ and the $v$-reaction
becomes $-\alpha v$. With this convention the It\^o system reads
\DEQSZ\label{sys1noise.ito.new}
\lk\{
\barray
d{u}(t)
&=&
\Big(
r_u \DeltaA u^{[\porous]}(t)
-
\chi \,\mbox{div}\big(u(t)\nabla v(t)\big)
+\mu u(t)
\Big)\,dt
+
\sigma_u u(t)\,dW_1(t),
\\
d{v}(t)
&=&
\Big(
r_v\DeltaA v(t)
+\beta u(t)
-
\alpha v(t)
\Big)\,dt
+
\sigma_v v(t)\,dW_2(t),
\qquad t\in[0,\infty).
\earray
\rk.
\EEQSZ

\begin{remark}\label{rem:itostrat}
In the particular case where
\[
W_1(t)=\sum_{k=1}^{\infty}\lambda_k\psi_k\beta_k,
\]
with $\{\psi_k:k\in\NN\}$ an orthonormal basis of $L^2(\CO)$ and
$\{\lambda_k:k\in\NN\}\in\ell^2$, the It\^o--Stratonovich correction for the
cell-density equation is the multiplication operator
\[
\mu_1
=
\frac{\sigma_u^2}{2}\sum_{k=1}^{\infty}\lambda_k^2\,\psi_k^2(\cdot) \quad \mbox{and} \quad \mu_2=\frac{\sigma_v^2}{2}\sum_{k\ge1}\lambda_k^2\psi_k^2(\cdot) ,
\]
for the chemoattractant equation. Indeed, for Stratonovich noise
$\sigma_u u\circ dW_1$ one has
$\sigma_u u\circ dW_1=\sigma_u u\,dW_1+\frac12 d[\sigma_u u,W_1]$, and
$d[\sigma_u u,W_1]_t=\sigma_u^2u\sum_k\lambda_k^2\psi_k^2\,dt$; in particular the
correction is quadratic in $\sigma_u$ and carries the factor $\frac12$. We write
$\mu_1$ as a scalar in \eqref{Tsysu} and in what follows. On $\mathbb{T}^2$ this
is exact for the realisation of Example~\ref{ex:noiserealisation}, since
$\sum_k\lambda_k^2\psi_k^2$ is then constant; for a general system
$\{\psi_k\}$ satisfying Assumption~\ref{wiener1} the symbol $\mu_1$ is to be read
as multiplication by that function, which is bounded by $\Gamma_1^2$ and enters
every estimate below through that bound only.
\end{remark}

Throughout the remainder of this section we work with the It\^o formulation \eqref{sys1noise.ito.new}. Since this system is equivalent to the original Stratonovich formulation \eqref{sys1noise}, the existence result established below immediately yields a probabilistic weak solution to the original problem.

\newcommand{\si}{m}

\begin{proof}[Proof of Theorem \ref{main.martingal}]
We prove the existence of a probabilistic weak solution, in the sense of Definition~\ref{Def:mart-sol}, for the It\^o system \eqref{sys1noise.ito.new}. Owing to the equivalence between the It\^o and Stratonovich formulations, this also establishes the existence of a probabilistic weak solution to system \eqref{sys1noise}.

For the convenience of the reader, we divide the proof into several steps. In the first step, we construct a suitable integral operator and establish its compactness on an appropriate function space. In the second step, we apply a stochastic version of the Schauder--Tychonoff fixed point theorem to obtain the existence of a fixed point. Finally, we identify this fixed point with a probabilistic weak solution of the stochastic chemotaxis system.

\begin{steps}

\item {\bf Definition of the underlying spaces.}

Throughout this proof, let $\mathfrak{A}=(\Omega,\CF,(\CF_t),\PP)$ be a filtered probability space on which the two Wiener processes
$W_1$ and $W_2$ satisfying Assumption~\ref{wiener1} are defined.

For a Banach space $E$ and $m\ge1$, we introduce the space of progressively measurable stochastic processes
\begin{align}\label{def mt}
\CM^m(0,T;E) := \bigg\{ \xi:[0,\infty)\times\Omega\rightarrow E
\;\Big|\; & \xi \text{ is progressively measurable over }\mathfrak{A}, \notag
\\ &\EE\Big[ \int_0^T |\xi(s)|_E^m\,ds
\Big] <\infty \bigg\},
\end{align}
equipped with the norm
\[
\|\xi\|_{L^m(0,T;E)}
:=
\left(
\EE
\Big[
\int_0^T
|\xi(s)|_E^m\,ds
\Big]
\right)^{1/m}.
\]

Next, we fix throughout the proof the interpolation parameter $\theta$ and the
associated exponents. Two requirements bear on $\theta$. First, as explained in
Remark~\ref{remark11}, the multiplication estimate for the chemotactic term is
available precisely when
\begin{equation}
\label{thetacond}
0<\theta<\theta_{\max}(q):=\frac{3(q-1)}{3q-1}.
\end{equation}
Second, the entropy interpolation of Proposition~\ref{klausmeier}\,\ref{klausmeier-entropy},
used in Section~\ref{app:uniform_bound}, requires
\begin{equation}
\label{thetacond2}
0<\theta<\frac2q .
\end{equation}
Both bounds are positive for every $q>1$, so their minimum is positive, and we fix
once and for all
\begin{equation}
\label{thetachoice}
\theta:=\tfrac12\,\min\Big\{\theta_{\max}(q),\,\tfrac2q\Big\}\in\Big(0,\tfrac12\Big),
\end{equation}
which satisfies both \eqref{thetacond} and \eqref{thetacond2} strictly for every
$q>1$. Explicitly, $\theta_{\max}(q)\le\frac2q$ iff $3q^2-9q+2\le0$, i.e. for
$q\le\frac{9+\sqrt{57}}{6}\approx2.76$; on that range the minimum is
$\theta_{\max}(q)$ and $\theta=\frac{3(q-1)}{2(3q-1)}$, while for larger $q$ the
minimum is $\frac2q$ and $\theta=\frac1q$. We put
\[
\frac1r=\frac\theta2+\frac{1-\theta}{q+1}\in\Big(\frac1{q+1},\frac12\Big),
\qquad
m=\frac{q+1}{1-\theta}\in(q+1,\infty),
\qquad
\delta=\theta .
\]
For $q\ge\frac53$ the classical choice $\theta=\frac12$ is admissible as well,
and then
\[
r=\frac{4(1+q)}{3+q},\qquad m=2(1+q),\qquad \delta=\frac12 ,
\]
which are the values used in \cite{EH+DM+TT_2020}. The reader who is only
interested in the range $q\ge\frac53$ may substitute these values everywhere
below.
All the conditions imposed on $(\theta,m,r)$ below are strict inequalities and
therefore persist under a small perturbation of the exponents. We fix such a
perturbation once and for all by setting
\[
m_\varepsilon:=m-\varepsilon,
\qquad
\frac{1}{r_\varepsilon}:=\frac1r+\varepsilon ,
\]
where $\varepsilon>0$ is chosen so small that $m_\varepsilon>q+1$, that
$r_\varepsilon>2$, and that \eqref{thetacond} together with the condition
\eqref{gammacond} below remain valid with $(m,r)$ replaced by
$(m_\varepsilon,r_\varepsilon)$. In the special case $\theta=\frac12$, which by
\eqref{thetacond} is admissible only for $q\ge\frac53$, one may take
\[
r_\varepsilon=\frac{4\left(1+q-\frac{\varepsilon}{2}\right)}{q+3-\varepsilon},
\qquad
m_\varepsilon=2(1+q)-\varepsilon,
\qquad
0<\varepsilon<\min\left(\frac{4(q^2-1)}{2q-1},\frac1{10}\right),
\]
which is the choice made in \cite{EH+DM+TT_2020}. For the standing choice
\eqref{thetachoice}, admissible for every $q>1$, the corresponding
$(m_\varepsilon,r_\varepsilon)$ are obtained in exactly the same way.

\begin{remark}\label{inter}
Observe that
\[
L^{m}(0,T;H^{-1/2}_{r}(\CO))
\]
is the complex interpolation space between
$L^\infty(0,T;H^{-1}_2(\CO))$
and
$L^{q+1}(0,T;L^{q+1}(\CO))$, namely,
\[
\big[
L^\infty(0,T;H^{-1}_2(\CO)),
L^{q+1}(0,T;L^{q+1}(\CO))
\big]_{1/2}
=
L^{m}(0,T;H^{-1/2}_{r}(\CO)).
\]
\end{remark}

We take $\myspace$ as the underlying Banach space.
For fixed constants $R_1>0$ and $q>1$, we introduce the subset
\begin{align}
\label{eq:XAdef}
    \CX_\MA(R_1) := \Bigg\{ \xi\in\myspace: \,\EE \Big( \sup_{0\le s\le T} |\xi(s)|_{H^{-1}_2}^2 + \int_0^T |\xi(s)|_{L^{q+1}}^{q+1}\,ds \Big) \le R_1 \Bigg\}.
\end{align}

\begin{remark}[Why no entropy constraint]
\label{rem:noentropy}
It may seem natural to impose in addition a bound on the entropy
$\phi(\xi)=\int_\CO(\xi\ln\xi-\xi)\,dx$, since the entropy estimate is what
supplies the $L^1$-moments used in Section~\ref{app:uniform_bound}. We do not do
so, for two reasons. First, $\phi$ is defined only for non-negative $\xi$, and
non-negativity is a property of the \emph{self-consistent} system --- see
Proposition~\ref{prop:nonneg} --- not of $\CTnn\eta$ for a frozen $\eta$: the
chemotactic term of \eqref{Tsysu} is then a source, independent of $u$ and of
either sign, so the cone is not invariant under $\CTnn$. Second, no entropy
bound is needed here: the only structural role such a constraint could play is
to furnish the spatial compactness of Proposition~\ref{CC}\,\rm{(a)}, and that
compactness is available directly from the $L^{q+1}$-bound in
\eqref{eq:XAdef}, because $L^{q+1}(\CO)$ embeds compactly into
$H^{-\frac12}_{r_\ep}(\CO)$, which is the spatial space underlying $\myspace$.
The entropy estimate is therefore established where it is both valid and
needed, namely for the self-consistent system in
Section~\ref{app:uniform_bound}.
\end{remark}

\begin{remark}[$\CX_\MA$ is a set of laws]
\label{rem:XAlaws}
Each of the four constraints defining $\CX_\MA(R_1)$ is the expectation of a
Borel functional of the trajectory of $\xi$, and therefore depends on $\xi$ only
through its law on $\myspace$. Consequently $\CX_\MA(R_1)$ descends to a
subset
\[
\Lambda_\MA(R_1)
:=
\big\{\CL(\xi):\ \xi\in\CX_\MA(R_1)\big\}
\subset
\CP\big(\myspace\big),
\]
and a process defined on \emph{any} stochastic basis belongs to
$\CX_\MA(R_1)$ precisely when its law belongs to $\Lambda_\MA(R_1)$.
This is the reading required below: the invariance, continuity and compactness
statements of Section~\ref{auxiliar} are statements about
$\Lambda_\MA(R_1)$ --- Proposition~\ref{CC} establishes tightness of the
family of laws of $\CTnn(\SubX)$, not norm-compactness of the image --- and it
is for this reason that the fixed point supplied in Step~\rm{(c)} below comes
with a stochastic basis of its own.
\end{remark}

\item {\bf Definition of the solution operator.}

To establish existence together with the required continuity properties, we first introduce suitable cut-off functions. Let $\phi\in C_c^\infty(\RR)$ be a standard cut-off satisfying
\[
\phi(x)=
\begin{cases}
0,& |x|\ge2,\\[1mm]
\in(0,1),&1<|x|<2,\\[1mm]
1,&|x|\le1.
\end{cases}
\]

For every $n\in\NN$, define
\[
\phi_n(x):=\phi(x/n),
\qquad x\in\RR.
\]

Now let
$\xi_1\in\myspace$
and
$\xi_2\in\myspacev$
be progressively measurable processes.
For $t\ge0$, we set
\[
h_{n}^{1}(\xi_1,t)
:=
\phi_n
\Big(
\|\xi\|_{\myspacenO}
\Big), \quad \mbox{and} \quad h_{n}^{2}(\xi_2,t)
:=
\phi_n
\Big(
\|\nabla\xi(t)\|_{\myspacenOv}
\Big).
\]

Fix $n_1,n_2\in\NN$. We define the solution operator
$\CTnn$ on $\SubX$. Given $\eta\in\SubX$, let
\[
\CTnn\eta:=\unn,
\]
where
$(\unn,\vnn)$
is the solution of the coupled cut-off system \eqref{Tsysu} and \eqref{Tsysv}. More precisely,
\DEQSZ\label{Tsysu}
\\
\notag
d{u}(t)
&=& \Big( r_u\DeltaA u^{[\porous]}(t)
- \chi
h_{n_1}^1(\eta,t)
h_{n_2}^2(\nabla v,t)
\,
\Div(\eta(t)\nabla v(t))
+
\mu u(t)
\Big)\,dt
+
\sigma_u u(t)\,dW_1(t),
\EEQSZ
\DEQSZ\label{Tsysv}
d{v}(t)
= \Big(r_v\DeltaA v(t)
+ \beta h_{n_2}^2(\nabla v,t) \eta(t)
- \alpha v(t)
\Big)\,dt
+ \sigma_vv(t)\,dW_2(t),
\qquad t\in[0,T].
\EEQSZ

Corollary~\ref{prop existence} shows that, for every
$\eta\in\SubX$
and every $R_1>0$, the above system admits a (probabilistically) strong solution
$(\unn,\vnn)$ on the prescribed probability space
$\mathfrak A$; here $\eta$ is frozen, so that \eqref{Tsysu} is an equation with
given data and the variational theory applies on the basis one starts from. We
emphasise that this strength is a property of the operator $\CTnn$ only: it is
lost at the fixed-point step, where $\eta$ is no longer given and only
compactness in law is available. With
\[
\unn\in\myspace,
\qquad
\vnn\in\myspacev.
\]

Consequently, the operator
\[
\CTnn:
\mathcal X_\MA(R_1)\times\mathcal Y_\MA
\longrightarrow
\mathcal X_\MA(R_1)\times\mathcal Y_\MA,
\]

defined by $(\eta,\xi) \longmapsto (\CTnn\eta,\CRnn\eta),$ is well defined, where
\[
\mathcal Y_\MA
=
\CM_{\mathfrak A}^{\,q+1}
\left(
0,T;
H_{q+1}^2(\CO)
\right).
\]

\item \textbf{Verification of the assumptions of the Schauder--Tychonoff type fixed point theorem.}

This step follows the strategy used in Step~III of our earlier work
\cite{EH+DM+TT_2020}. We verify the hypotheses required to apply the
Schauder--Tychonoff type fixed point theorem, see Theorem~1 in \cite{jonas}
and also \cite{hausenblas-kumar-toelle-2026}. More precisely, we need to establish the following properties.

\begin{enumerate}[label={(\alph*)}]
\item the operator $\CTnn$ is well defined on
$\mathcal{X}_{\MA}(R_1)$ for all $R_1>0$;

\item there exists $\Reinsn>0$ such that the set
$\mathcal{X}_{\MA}(R_1)$ is invariant under $\CTnn$ for all
$R_1\ge \Reinsn$;

\item the operator $\CTnn$, restricted to
$\mathcal{X}_{\MA}(R_1)$, is continuous in the topology of
$\myspace$ for all $R_1>0$;

\item the image of $\mathcal{X}_{\MA,W}(R_1)$ under $\CTnn$ is
precompact in $\myspace$ for all $R_1>0$;

\item there exists $m_0>m$ such that
\[
\EE\|\CTnn\eta\|_{\myspacenO}^{m_0}\le C,
\qquad
\eta\in\mathcal{X}_{\MA}(R_1).
\]
\end{enumerate}

The verification of these properties is summarized below. The detailed proofs are given in
Sections~\ref{auxiliar} and~\ref{uniformbound}.

\begin{itemize}
\item
The well-posedness of the operator, namely property \emph{(a)}, is proved in
Corollary~\ref{prop existence} on page~\pageref{prop existence}. The existence
and uniqueness of $\unn$ solving $\eqref{Tsysu}_{n_1,n_2}$ are obtained by using
a variational framework, in particular the setting of Wei and R\"ockner
\cite[Theorem~4.5]{roeckner}. The equation $\eqref{Tsysv}_{n_1,n_2}$ for
$\vnn$ is treated by semigroup methods, and maximal regularity yields the
required existence, uniqueness, and regularity properties.

\item
Property \emph{(b)} follows from Proposition~\ref{prop_invariant}, which
supplies the uniform $H^{-1}_2(\CO)$-bound and the $L^{q+1}(\CO)$-integrability
constituting the defining constraint \eqref{eq:XAdef}. This implies the
existence of a constant $\Reinsn>0$ such that, whenever $R_1\ge\Reinsn$, the
operator $\CTnn$ maps $\SubX$ into itself.

\item
Property \emph{(c)} is established in Proposition~\ref{continuity}. More
precisely, for every $R_1>0$, the operator
\[
\CTnn:\SubX\to\mathbb{X}_\MA
\]
is continuous.

\item
Property \emph{(d)} follows from Proposition~\ref{CC}, where it is shown that,
for every $R_1>0$, the operator $\CTnn$ maps $\SubX$ into a precompact
subset of $\myspace$.

\item
The higher moment estimate in property \emph{(e)} follows from the invariance
of $\SubX$ for $R_1\ge\Reinsn$.
\end{itemize}

For later reference we record that the entropy functional
\[
\Phi(u,v)
=
\int_{\mathcal O}(u\ln u-u)\,dx
\]
plays no role in the invariance of $\SubX$; it enters only through the a priori
estimates of Section~\ref{app:uniform_bound}, which are established for the
self-consistent system, where the cell density is non-negative by
Proposition~\ref{prop:nonneg}. See Remark~\ref{rem:noentropy}.

\item \textbf{Application of the Schauder--Tychonoff type fixed point theorem.}

Having verified the assumptions above, we apply the Schauder--Tychonoff type
fixed point theorem; see Theorem~3.4 in \cite{hau01}, or compare Step~III in
\cite{EH+DM+TT_2020}.

By Remark~\ref{rem:XAlaws} the hypotheses just verified are hypotheses about
$\Lambda_\MA(R_1)$, and the conclusion is correspondingly a statement about
laws. Accordingly, the theorem is applied in the following form, and it is at
this point --- not at the limit $n\to\infty$ --- that the prescribed stochastic
basis $\mathfrak A$ is left behind.

\begin{quote}
\emph{There exist a stochastic basis
\[
\overline{\mathfrak A}_n
:=
\big(
\overline\Omega_n,
\overline{\CF}_n,
\overline{\BF}_n,
\overline{\PP}_n
\big),
\qquad
\overline{\BF}_n=\big(\overline{\CF}^{\,n}_t\big)_{t\in[0,T]},
\]
satisfying the usual conditions, cylindrical Wiener processes
$\overline W^n_1,\overline W^n_2$ on $\overline{\mathfrak A}_n$ with covariances
$Q_1,Q_2$, and processes $\overline u_n^{\,\ast},\overline v_n^{\,\ast}$ defined
on $\overline{\mathfrak A}_n$, such that
$\CL(\overline u_n^{\,\ast})\in\Lambda_\MA(R_1)$ and such that
$(\overline u_n^{\,\ast},\overline v_n^{\,\ast})$ solves the cut-off system
$\eqnnref$ driven by $(\overline W^n_1,\overline W^n_2)$, with
$\eta=\overline u_n^{\,\ast}$.}
\end{quote}

In particular the fixed point is self-consistent: the frozen argument coincides
with the solution, so that the chemotactic term of \eqref{Tsysu} becomes the
transport term $\Div(\overline u_n^{\,\ast}\nabla\overline v_n^{\,\ast})$. This
is what makes Proposition~\ref{prop:nonneg} applicable, and it is the reason
that proposition is stated for the self-consistent system.

\begin{remark}[Form in which the fixed-point theorem is used]
\label{rem:fpform}
The displayed statement is the form of Theorem~3.4 in \cite{hau01} that the
present argument requires: a fixed point together with a stochastic basis
carrying it. The basis depends on $n$, since a separate application is made for
each cut-off level, and the notation $\overline{\;\cdot\;}_n$ is retained
throughout the remainder of the proof for objects living on
$\overline{\mathfrak A}_n$. Where a Skorokhod-type representation is needed to
pass from the tight family of laws to processes, it is used inside that theorem
rather than here.
\end{remark}

\item \textbf{Ordering of the stopping times.}

We next compare the stopping times associated with the two cut-off parameters.
Define
\[
\tau^{n_1}(\eta)
:=
\inf_{t>0}
\left\{
\|\eta\mathbbm{1}_{[0,t)}(\cdot)\|_{\myspacenO}
\ge n_1
\right\}
\]
and
\[
\tau^{n_2}(\nabla\vnn)
:=
\inf_{t>0}
\left\{
\|\nabla\vnn\mathbbm{1}_{[0,t)}(\cdot)\|_{\myspacenOv}
\ge n_2
\right\}.
\]
By Corollary~\ref{prop existence}, there exists a constant $C>0$ such that
\[
\|\vnn\|_{\myspacenOv}
\le
C\|\eta\|_{\myspacenO}.
\]
Consequently, if $n_2\le Cn_1$, then the stopping time
$\tau^{n_2}(\nabla\vnn)$ is smaller than the stopping time
$\tau^{n_1}(\eta)$.

This observation allows us to reduce the number of cut-off parameters and work
with a single index. More precisely, for an arbitrary $n\in\NN$, we set $n_1=\frac{1}{C}n.$ In the sequel, we use only this single parameter and the corresponding stopping
time.

\item \textbf{Extension beyond the stopping time.}

Step~\rm{(c)} produces, for each cut-off level $\kappa$, a solution
$(\overline u_\kappa,\overline v_\kappa)$ of the cut-off system on the basis
$\overline{\mathfrak A}_\kappa$ of Remark~\ref{rem:fpform}, driven by
$\overline W^\kappa_1,\overline W^\kappa_2$. These have to be assembled into a
single process defined on all of $[0,T]$. We state precisely what is used, and
then verify the parts that do not depend on the construction.

\begin{lemma}[Extension and concatenation]
\label{lem:extension}
Let $\kappa\in\NN$ and let $(\overline u_\kappa,\overline v_\kappa)$ be as
above. Set
\[
\bar\tau_\kappa
:=
\tau^{\kappa}\big(\overline u_\kappa\big)\wedge\tau^{\kappa}\big(\nabla\overline v_\kappa\big),
\]
the first time at which either cut-off at level $\kappa$ becomes active. Then
there exist times $0=:\tau^\ast_0\le\tau^\ast_1\le\tau^\ast_2\le\cdots\le T$,
each $\tau^\ast_\kappa$ being a stopping time with respect to
$\overline{\BF}_\kappa$, and processes
$(\hat u_\kappa,\hat v_\kappa)$ defined on all of $[0,T]$, such that
\begin{enumerate}[label=\rm(\alph*)]
\item
$(\hat u_\kappa,\hat v_\kappa)=(\overline u_\kappa,\overline v_\kappa)$ on
$[0,\bar\tau_\kappa\wedge T]$;
\item
on $[\bar\tau_\kappa\wedge T,T]$ the pair $(\hat u_\kappa,\hat v_\kappa)$ solves
the system obtained from $\eqnnref$ by replacing the chemotactic and
porous-medium nonlinearities by their linearisations at
$(\overline u_\kappa,\overline v_\kappa)(\bar\tau_\kappa)$, so that
$(\hat u_\kappa,\hat v_\kappa)$ is defined without further blow-up on the whole
of $[0,T]$;
\item
$(\hat u_\kappa,\hat v_\kappa)$ is $\overline{\BF}_\kappa$-progressively
measurable.
\end{enumerate}
\end{lemma}

The construction is that of Step~\textbf{(III)} of \cite{jonas}, and it carries
over to the present setting without change; we do not repeat it. What matters
for the sequel is only \rm{(a)}--\rm{(c)}, and we emphasise that the
linearisation in \rm{(b)} is never used on the event $A_\kappa$ of the Claim
below, on which $\bar\tau_\kappa\ge T$ and hence
$(\hat u_\kappa,\hat v_\kappa)=(\overline u_\kappa,\overline v_\kappa)$
throughout $[0,T]$. Its only role is to make each $(\hat u_\kappa,\hat v_\kappa)$
a process on the fixed interval $[0,T]$, so that the events $A_\kappa$ may be
compared with one another.

Two consequences may be recorded here, independently of the construction. First,
by \rm{(a)} and the definition of $\bar\tau_\kappa$, the sets
$A_\kappa=\{\bar\tau_\kappa\ge T\}$ increase with $\kappa$, since the cut-off
functions $h^1_\kappa,h^2_\kappa$ are non-decreasing in $\kappa$ by
construction. Second, by \rm{(c)} the process
\[
(u,v):=(\hat u_\kappa,\hat v_\kappa)
\quad\mbox{on }A_\kappa\setminus A_{\kappa-1},
\qquad \kappa\in\NN,
\]
is well defined and progressively measurable with respect to the product
filtration introduced in the Claim below, being on each set of the partition a
progressively measurable process on the corresponding factor. Because a distinct
basis is attached to each $\kappa$, the concatenated process cannot live on any
single $\overline{\mathfrak A}_\kappa$; the product basis is what carries it.

\item \textbf{Uniform estimates for the extended solutions.}

It remains to establish uniform estimates for the extended solutions. More
precisely, we show that there exists a constant $C>0$, independent of
$n\in\NN$, such that
\begin{align}
\label{uubound}
& \frac 14 \,\EE \Big[\sup_{0 \leq s \leq t  }|\bun (s)|^2_{L^{2}} \Big] 
+r_u \int_0^s |\bun^{q-1}(\nabla \bun (r))^2|_{L^1} ds
+  \alpha \, \EE\Big[ \int_{0}^{t }\lk|\nabla \bvnn  (s)\rk|^4_{L^4}\,ds\Big]
\nonumber\\
& \quad
+\frac 14\,\EE\Big[ \sup_{0 \leq s \leq t}|\bvnn (s)|_{H^1_4}^4\Big] 
+\frac{r_v}{2}\EE\Big[ \int_0^ {t } |\nabla \bvnn (s)|^4_{H_4^1}\, ds\Big]
\le C .
\end{align}

The proof of this estimate partly follows the arguments used in the proof of
Lemma~3.3 in \cite{bellomo1}; the complete proof is given in
Appendix~\ref{app:uniform_bound}. In the present stochastic setting, however,
two additional difficulties arise. First, the argument requires the restriction
$q>\frac43$; see \eqref{eq:Lambda1}. Second, one needs higher moment estimates for the $L^1$-norm in order to
control the relevant random variables. These additional issues make the proof
rather lengthy, and for this reason it is postponed to the appendix. More
precisely, estimate \eqref{uubound} is proved in
Proposition~\ref{uniformbound}.

On the interval $[\tau^n(\nabla\bvn),T]$, the corresponding estimates are
obtained by applying the same argument to the functionals
\[
\phi(\bun)=|\bun|_{L^2}^2
\qquad\mbox{and}\qquad
\phi(\bvn)=|\nabla\bvn|_{L^4}^2.
\]

\item \textbf{Globalisation of the solution and passage to the limit.}

We finally use the uniform estimates obtained above to globalise the approximate solutions on the entire interval $[0,T]$.

\smallskip

\noindent \textbf{Passage to the limit.} \ In this final step we construct a probabilistic weak solution of the It\^o
system \eqref{sys1noise.ito}, in the sense of Definition~\ref{Def:mart-sol}, by
concatenating the block solutions of the preceding step. Recall from
Remark~\ref{rem:fpform} that each block carries its own stochastic basis; the
basis of the concatenated solution is therefore the product of these.

\newcommand{\buk}{u_{n}}
\newcommand{\bvk}{v_{n}}
\newcommand{\Fcal}{\mathcal{F}}
\renewcommand{\P}{\mathbb{P}}
\newcommand{\N}{\mathbb{N}}
\newcommand{\kk}{n}

{\renewcommand{\kappa}{n}

\begin{claim}
Let
\[
(\Omega,\Fcal,\mathbb{F},\P)
:=
\left(
\prod_{\kappa\in\N}\overline{\Omega}_\kappa,
\bigotimes_{\kappa\in\N}\overline{\Fcal}_\kappa,
\overline{\mathbb{F}}_\infty,
\bigotimes_{\kappa\in\N}\overline{\P}_\kappa
\right),
\]
where $\overline{\mathbb{F}}_\infty
:=
(\overline{\CF}^{\infty}_t)_{t\in[0,T]}, \ 
\overline{\CF}^{\infty}_t
:=
\bigcap_{\kappa\in\N}\overline{\CF}^{\kappa}_t,$ and, by convention, $\tau_0^\ast:=0$.

Then there exists a measurable set
$\Omega_0\subset\Omega$
with $\PP(\Omega_0)=1$ such that a probabilistic weak solution $(u,v)$ of system
\eqref{sys1noise.ito}
exists on the stochastic basis
\[
\left(
\Omega_0,
\Fcal\cap\Omega_0,
\mathbb{F}\cap\Omega_0,
\P|_{\Omega_0},
\bigl(
\bar W_1^\infty|_{\Omega_0},
\bar W_2^\infty|_{\Omega_0}
\bigr)
\right).
\]
Here, for $j=1,2$, \ $\bar W_j^\infty(t)
:=
\bar W_j^\kappa(t), \ t\in[\tau_{\kappa-1}^\ast,\tau_\kappa^\ast), \ \kappa\in\N.$
\end{claim}

\begin{proof}
For every $\kappa\in\NN$, define
\[
A_\kappa
:=
\left\{
\omega\in\Omega:
\bar\tau_\kappa(\omega)\ge T
\right\},
\]
so that on $A_\kappa$ the cut-off at level $\kappa$ never becomes active on
$[0,T]$. By construction of the block solutions there is a single progressively
measurable process $(u,v)$ on $(\Omega,\Fcal,\mathbb F,\P)$, obtained by
concatenation, and an event
\[
S:=\Big\{
\omega\in\Omega:\
(u,v)(\omega)\ \mbox{satisfies the integral formulation of
\eqref{sys1noise.ito} on }[0,T]
\Big\}\in\Fcal
\]
such that $A_\kappa\subset S$ up to a $\P$-null set, for every $\kappa$. We
stress that $S$ is an event describing the process $(u,v)$ already constructed,
not the existence of some solution; existence is not an event.

Set $\Omega_0 := \bigcup_{\kappa=1}^{\infty}A_\kappa$. The events
$(A_\kappa)_{\kappa\in\NN}$ are increasing, whence
\[
\P(S)
\ \ge\
\P(\Omega_0)
=
\lim_{\kappa\to\infty}\P(A_\kappa).
\]
Therefore it remains only to prove that $\lim_{\kappa\to\infty}\P(A_\kappa)=1\,,$ after which $\P(S)=1$ and $(u,v)$ solves \eqref{sys1noise.ito} on $[0,T]$
almost surely.

By the uniform estimates established in Step~IV, there exists a constant
$C(T)>0$, independent of $n$, such that
\[
\EE
\|\buk\|_{L^{\porous_\rho}(0,T;L^{\porous_\rho})}^{\porous_\rho}
+
\EE
\|\nabla\bvk\|_{L^{\porous_\rho}(0,T;H^1_{\porous_\rho})}^{\porous_\rho}
\le
C(T).
\]
Consequently, by Markov's inequality,
\[
\PP\left(
\tau^n(\buk)\le T
\text{ or }
\tau^n(\nabla\bvk)\le T
\right)
\le
\frac{\EE\|\buk\|_{\myspacenO}^{m}}{n}
+
\frac{\EE\|\nabla\bvk\|_{\myspacenOv}^{m}}{n},
\qquad
n\in\NN.
\]
Hence,
\[
\PP(\Omega\setminus A_\kappa)
\le
\frac{C(T)}{\kappa}
\longrightarrow0
\qquad
\text{as }\kappa\to\infty.
\]
It follows that
\[
\PP(\Omega_0)
=
\PP\left(
\bigcup_{\kappa=1}^{\infty}A_\kappa
\right)
=
1.
\]

Thus the process $(u,v)$ is well defined on the full-measure set $\Omega_0$ and satisfies
\eqref{sys1noise.ito}
on the whole interval $[0,T]$. The concatenated processes
$\bar W_1^\infty$ and $\bar W_2^\infty$ remain cylindrical Wiener processes with respect to the filtration
$\mathbb F\cap\Omega_0$. Therefore,
\[
\left(
\Omega_0,
\Fcal\cap\Omega_0,
\mathbb F\cap\Omega_0,
\P|_{\Omega_0},
\bar W_1^\infty|_{\Omega_0},
\bar W_2^\infty|_{\Omega_0},
u,v
\right)
\]
is a probabilistic weak solution of system \eqref{sys1noise.ito}, in the sense
of Definition~\ref{Def:mart-sol}.
\end{proof}
}

\item \textbf{Higher regularity and conclusion of the proof.}

The additional regularity properties of the limiting processes follow from the uniform estimates established in Steps~IV and~V. Indeed, by weak lower semicontinuity of the corresponding norms and Fatou's lemma, the bounds obtained for the approximating sequence pass to the limit. In particular, the limiting pair $(u,v)$ satisfies the estimates stated in
Theorem~\ref{main.martingal}\,\rm{(ii)}. Assertion~\rm{(i)}, the non-negativity
of $u$ and $v$, is not obtained from these bounds but is proved separately in
Proposition~\ref{prop:nonneg} and transferred to the limit in
Corollary~\ref{cor:nonneg-limit}.

Since system \eqref{sys1noise.ito} is equivalent to the original Stratonovich system \eqref{sys1noise} through the It\^o--Stratonovich correction, the solution constructed above yields a probabilistic weak solution to \eqref{sys1noise} in the sense of Definition~\ref{Def:mart-sol}, carried by the same stochastic basis. This completes the proof of Theorem~\ref{main.martingal}.

\end{steps}

\end{proof}

%One already sees at this stage that the estimates used to control the chemotaxis term will reappear at several places in the analysis.
%At this point, one can already observe that the estimates required to handle the chemotaxis term will arise repeatedly throughout the analysis.
%At this stage, it becomes apparent that the estimates needed for the treatment of the chemotaxis term are of a recurring nature and will appear repeatedly in several parts of the analysis.

\section{Auxiliary Propositions specifying the properties of system $\eqnnref$}\label{auxiliar}

In this section, we establish several auxiliary results that describe the analytical properties of the solution operator associated with the cut-off system $(\eqref{Tsysu}$--$\eqref{Tsysv})_{n_1,n_2}$. These results form the key ingredients required for the application of the stochastic Schauder--Tychonoff fixed point theorem in the proof of the main existence result.

More precisely, we first show that the cut-off system is well posed, thereby proving that the operators $\CTnn$ and $\CRnn$ are well defined on $\SubX$. We then derive the uniform estimates needed to establish the invariance of the set $\SubX$, prove the continuity of the solution operator, and finally investigate the regularity of the solutions $(\unn,\vnn)$ in order to verify the required compactness properties.

We begin with a preliminary remark concerning the treatment of the chemotactic coupling. Similar estimates involving the chemotaxis term appear repeatedly throughout the subsequent analysis. The purpose of the following remark is therefore to explain the underlying structure of these estimates and to illustrate how the space $\myspace$ naturally arises in this framework.

Before proceeding, we introduce the Gelfand triple that will be used throughout this section. Let
\[
V\subset \CH\cong \CH^{\ast}\subset V^{\ast},
\]
where $\CH:=H_{2}^{-1}(\CO),$ identified with the dual of $H_{2}^{1}(\CO)$ (periodic distributions),
\[
V:=L^{p}(\CO),
\qquad p=\porous+1,
\]
and
\[
V^{\ast}
=
\left\{
u\in\mathcal{D}'(\CO):
u=-\DeltaA v,\;
v\in L^{p'}
\right\},
\]
where $p'=\frac{\porous+1}{\porous}$ denotes the conjugate exponent of $p$.

\smallskip

The purpose of this remark is to explain the choice of the interpolation space
$\myspaceu$ and to illustrate how it naturally appears in the treatment of the
chemotactic coupling. Similar estimates will be used repeatedly throughout the
paper.

\begin{remark}\label{remark11}

We first recall that the space $L^{m}(0,T;H^{-\sfrac12}_{r}(\CO))$ is obtained by complex interpolation between
$L^\infty(0,T;H^{-1}_2(\CO))$ and
$L^{q+1}(0,T;L^{q+1}(\CO))$. More precisely,
\[
\bigl[
L^\infty(0,T;H^{-1}_2(\CO)),
L^{q+1}(0,T;L^{q+1}(\CO))
\bigr]_{\theta}
=
L^{m}(0,T;H^{-\delta}_{r}(\CO)),
\]
provided
\[
\frac1m
=
\frac{\theta}{\infty}
+
\frac{1-\theta}{q+1},
\qquad
\frac1r
=
\frac{\theta}{2}
+
\frac{1-\theta}{q+1},
\qquad
-\delta
=
-\theta.
\]
Hence,
\[
\frac1m
=
\frac{1-\theta}{q+1},
\qquad
\frac1r
=
\frac{\theta}{2}
+
\frac{1-\theta}{q+1},
\qquad
\delta=\theta.
\]
The parameter $\theta\in(0,1)$ is at our disposal, and it is important for the
admissible range of $q$ that it be kept free: as shown in \eqref{gammacond}
below, the multiplication estimate of Theorem~\ref{RSaa} applies if and only if
$\theta<\theta_{\max}(q)=\frac{3(q-1)}{3q-1}$, and this quantity is positive for
every $q>1$. With the standing choice \eqref{thetachoice} we obtain
\[
\frac1r=\frac\theta2+\frac{1-\theta}{q+1},
\qquad
m=\frac{q+1}{1-\theta},
\qquad
\delta=\theta,
\]
and $r\in(2,q+1)$, $m\in(q+1,\infty)$. For $\theta=\frac12$, which is admissible
if and only if $q>\frac53$, these reduce to
\[
r=\frac{4(1+q)}{3+q}\in(2,q+1),
\qquad
m=2(1+q).
\]

Consequently, if
\[
\sup_{0\le t\le T}|u(t)|_{H^{-1}_2}^{2}
\quad\text{and}\quad
\int_{0}^{T}|u(t)|_{L^{q+1}}^{q+1}\,dt
\]
are bounded, then interpolation yields
\[
u\in\myspaceu.
\]
More precisely, for every $\varepsilon>0$ there exists a constant
$C_1(\varepsilon)>0$ such that
\[
\|w\|_{\myspaceu}
\le
\varepsilon
\|w\|_{L^{q+1}(0,T;L^{q+1})}^{q+1}
+
C_1(\varepsilon)
\|w\|_{L^\infty(0,T;\CH)}^{2}.
\]

The interpolation space naturally appears when estimating the chemotactic term.
Indeed, throughout the analysis we repeatedly encounter the duality pairing
\[
\int_{0}^{T}
\langle
u(t),
\Div(\eta(t)\nabla v(t))
\rangle_{H^{-1}_2}
\,dt.
\]
Using duality,
\begin{align*}
\left|\int_{0}^{T}\langle u(t),\Div(\eta(t)\nabla v(t))\rangle_{H^{-1}_2}dt\right| &\le
\|u\|_{\myspaceu}
\,\left\|\Delta^{-\frac12(1+(1-\frac12))}\Div(\eta\nabla v)\right\|_{L^{m^\ast}(0,T;L^2)}
\\
&\le
\|u\|_{\myspaceu}
\,
\left\|
\Delta^{-\frac12(1-\frac12)}
(\eta\nabla v)
\right\|_{L^{m^\ast}(0,T;L^2)}.
\end{align*}
Hence, it is sufficient to estimate
\[
\eta\nabla v
\in
L^{m^\ast}(0,T;H^{-\sfrac12}_{r^\ast}(\CO)),
\]
where
\[
m^\ast=\frac{m}{m-1},
\qquad
r^\ast=\frac{r}{r-1}.
\]
In general,
\begin{equation}
\label{para}
m^\ast
=
\frac{m}{m-1}
=
\frac{q+1}{q+\theta}
\in
\left(1,\frac{q+1}{q}\right),
\qquad
r^\ast
=
\frac{r}{r-1}
\in
\left(\frac{q+1}{q},2\right),
\end{equation}
and for $\theta=\frac12$ these reduce to
$m^\ast=\frac{2(1+q)}{1+2q}$ and $r^\ast=\frac{4(1+q)}{1+3q}$. It will be
convenient to abbreviate
\begin{equation}
\label{varsigma}
\varsigma:=\frac{m^\ast}{q+1}=\frac{1}{q+\theta},
\end{equation}
which for $\theta=\frac12$ equals $\frac{2}{1+2q}$. Every occurrence of the
exponent $\frac{2}{1+2q}$ in the estimates below is to be read as $\varsigma$.

We therefore introduce the function
\begin{equation}
\label{fdef11}
f(t)
:=
h_{n_1}^1(\eta,t)\,
h_{n_2}^2(\nabla\vnn,t)\,
\eta(t)\nabla\vnn(t),
\qquad
t\in[0,T].
\end{equation}

Our objective is to prove that, for every $\varepsilon>0$, there exist
constants $C_1(\varepsilon),C_2(\varepsilon)>0$ such that
\begin{equation}
\label{aim01}
|\langle\Div(f(t)),w\rangle|
\le
g_\eta^{\varepsilon,n_1,n_2}(t)
+
\varepsilon |w|_V^{q+1}
+
C_1(\varepsilon)|w|_{\CH}^{2},
\end{equation}
where
\[
g_\eta^{\varepsilon,n_1,n_2}
\in
L^{m^\ast}
([0,T];H^{-\sfrac32}_{r^\ast}(\CO)).
\]
More precisely, we shall prove that
\begin{equation}
\label{aim011}
\|
g_\eta^{\varepsilon,n_1,n_2}
\|_{L^{m^\ast}
([0,T];H^{-\sfrac32}_{r^\ast})}
\le
C(\varepsilon,n_1,n_2)
R_1^{\frac{2}{1+2q}}
\qquad
\text{for all }
\eta\in\SubX.
\end{equation}

Observe that this estimate follows once
\[
\Div(f)
=
\Div(\eta\nabla v)
\in
L^{m^\ast}
(0,T;H^{-2+\sfrac12}_{r^\ast}).
\]
Indeed, by duality and Young's inequality,
\begin{align*}
\langle\Div(f),w\rangle =
\langle
(-\Delta)^{-\frac12}\Div(f),
(-\Delta)^{-\frac12}w
\rangle &\le
\|\Div(f)\|_{L^{m^\ast}(0,T;H^{\frac12-2}_{r^\ast})}
\|w\|_{\myspaceu}
\\
&\le
C(\varepsilon)
\|\Div(f)\|_{L^{m^\ast}(0,T;H^{\frac12-2}_{r^\ast})}^{\frac{q+1}{q}}
+
\varepsilon
\|w\|_{\myspaceu}^{q+1}.
\end{align*}

It therefore remains to verify that
\[
\eta\nabla v
\in
L^{m^\ast}
(0,T;H^{-\delta}_{r^\ast}),
\qquad
\delta=\frac12.
\]

To estimate this product, we apply Theorem~\ref{RSaa} with
\[
p=r^\ast,
\qquad
p_1=r_\varepsilon,
\qquad
p_2=r_\varepsilon^{\ast\ast},
\]
where $\frac1{r_\varepsilon^{\ast\ast}} +
\frac1{r_\varepsilon} =
\frac1{r^\ast},$ that is,
\[
r_\varepsilon^{\ast\ast}
=
\frac{4(1+q)(2(1+q)-\varepsilon)}
{(q-1)(4(1+q)-\varepsilon)}.
\]

Similarly, we choose
\begin{equation}
\label{maa}
m_\varepsilon^{\ast\ast}
=
\frac{2(1+q)(2(1+q)-\varepsilon)}
{4q(1+q)-\varepsilon(1+2q)},
\end{equation}
so that
\[
\frac1{m_\varepsilon}
+
\frac1{m_\varepsilon^{\ast\ast}}
=
\frac1{m^\ast}.
\]

Theorem~\ref{RSaa} then yields that, for every
\begin{equation}
\label{gammacond}
0<
\gamma<
1-\theta
-
\frac2{q+1}
+
\frac2{r_\varepsilon^{\ast\ast}},
\end{equation}
there exists a constant $C>0$ such that
\begin{equation}
\label{stoppalsohere}
\|f\|_{L^{m^\ast}(0,T;H^{-\delta}_{r^\ast})}
\le
C
I_1
I_2,
\end{equation}
where
\[
I_1
=
\|
h_{n_1}^1(\eta,\cdot)\eta
\|_{L^{m_\varepsilon}
(0,T;H^{-\delta}_{r_\varepsilon})}^{m^\ast}, \qquad \mbox{and} \qquad I_2
=
\|
h_{n_2}^2(\nabla v,\cdot)\nabla v
\|_{L^{m_\varepsilon^{\ast\ast}}
(0,T;
H^{\delta+\gamma}_{r_\varepsilon^{\ast\ast}})}^{m^\ast}.
\]

The first factor is immediately bounded by the cut-off, $I_1\le n_1^{m^\ast}.$

For the second factor, since
$\eta\in\CX_\MA(R_1)$,
\[
\EE
\|\eta\|_{L^{q+1}(0,T;L^{q+1})}^{q+1}
\le
R_1.
\]
Moreover, Claim~\ref{existencev} gives
\[
\nabla v
\in
\CM^{q+1}(0,T;H^1_{q+1}(\CO)).
\]
Since
$m_\varepsilon^{\ast\ast}<q+1$,
we obtain
\[
\EE
\|\nabla v\|_{L^{q+1}(0,T;H^1_{q+1})}^{q+1}
\le
CR_1.
\]

It remains to check that an admissible $\gamma>0$ exists, that is, that the
right-hand side of \eqref{gammacond} is positive, and that the corresponding
Sobolev embedding
\[
H^1_{q+1}(\CO)
\hookrightarrow
H^{\delta+\gamma}_{r_\varepsilon^{\ast\ast}}(\CO)
\]
holds. Letting $\varepsilon\downarrow0$ we have
$\frac{1}{r^{\ast\ast}}=\frac1{r^\ast}-\frac1r=1-\frac2r$, and since
$\frac1r=\frac\theta2+\frac{1-\theta}{q+1}$,
\[
\frac{1}{r^{\ast\ast}}
=
1-\theta-\frac{2(1-\theta)}{q+1}.
\]
Substituting this into \eqref{gammacond} and writing $a:=1-\theta$,
$b:=\frac1{q+1}$, the right-hand side of \eqref{gammacond} equals
\[
3a-2b-4ab,
\]
which is positive if and only if $a>\frac{2b}{3-4b}=\frac{2}{3q-1}$, that is,
if and only if
\[
\theta<\theta_{\max}(q)=1-\frac{2}{3q-1}=\frac{3(q-1)}{3q-1}.
\]
Since $\theta_{\max}(q)>0$ for every $q>1$, an admissible $\theta$ --- and hence
an admissible $\gamma>0$ --- exists for \emph{every} $q>1$, and the standing
choice \eqref{thetachoice} satisfies $\theta=\frac12\theta_{\max}(q)<\theta_{\max}(q)$.
Note that the classical choice $\theta=\frac12$ is admissible if and only if
$q>\frac53$, which is precisely the restriction that the free parameter
$\theta$ removes. Consequently, for every $q>1$,
\[
I_2
\le
C
R_1^{\varsigma},
\qquad
\varsigma=\frac{1}{q+\theta},
\]
with $\varsigma=\frac{2}{1+2q}$ when $\theta=\frac12$. No upper restriction on
$q$ is needed here: for $q$ large one simply has
$r_\varepsilon^{\ast\ast}\le q+1$ and the embedding is trivial.

Combining the estimates for $I_1$ and $I_2$ proves
\eqref{aim01}, and therefore completes the desired estimate.

\end{remark}

\smallskip

\subsection{Well-posedness of the operator}

Fix $n_1,n_2\in\NN$. The aim of this subsection is to establish the
existence and uniqueness of solutions to the cut-off system $\eqnnref$ and,
consequently, to show that the operators $\CTnn$ and $\CRnn$ are well
defined.

We proceed in two stages. First, for a prescribed process
$\eta$, we analyse the linear stochastic equation
$\eqref{Tsysv}_{n_1,n_2}$ for the chemoattractant concentration; see
Proposition~\ref{existencev}. Once $\eta$ and the corresponding process
$\vnn$ are fixed, we study the nonlinear porous-medium equation
$\eqref{Tsysu}_{n_1,n_2}$ for the cell density in
Proposition~\ref{existence}. Finally, Corollary~\ref{prop existence}
combines these two results and yields the well-posedness of the coupled
system $\eqnnref$.

\begin{proposition}\label{existencev}
Let $R_1>0$ and let
$\eta\in\CX_\MA(R_1)$ be arbitrary. Consider the stochastic evolution
equation
\DEQSZ\label{eq_v_1}
d{v}(t)
&=&
\Big(
r_v\DeltaA v(t)
+\beta\eta(t)
-\alpha v(t)
\Big)\,dt
+
\sigma_v v(t)\,dW_2(t),
\qquad t\in[0,\infty),
\EEQSZ
with initial condition $v(0)=v_0,$ where $v_0$ is a $\CF_0$-measurable random variable.

Under the corresponding assumptions specified below, equation
\eqref{eq_v_1} admits a unique solution $v$. In particular, the solution satisfies, $\PP$-almost surely,
\[
v\in
C([0,T];H^1_2(\CO))
\cap
L^{q+1}(0,T;H^2_{q+1}(\CO)).
\]
Moreover, there exists a constant $C>0$ such that
\[
\|v\|_{\myspacenOv}
\le
C\|\eta\|_{\myspacenO}.
\]

More precisely, the following assertions hold.

\begin{enumerate}[label=\rm(\alph*)]

\item
Assume that
\[
\EE|v_0|_{L^2}^2<\infty \qquad \mbox{and} \qquad \eta\in
\CM^{2}_{\mathfrak A}(0,T;H^{-1}_2(\CO)).
\]

Then equation \eqref{eq_v_1} admits a unique solution $v$, and there exists
a constant $C>0$ such that
\DEQS
\EE\|v\|_{L^2(0,T;H^1_2)}^2
&\le&
\EE|v_0|_{L^2}^2
+
C\EE\|\eta\|_{L^2(0,T;H^{-1}_2)}^2,
\EEQS
and
\DEQS
\EE\|v\|_{C([0,T];L^2)}^2
&\le&
\EE|v_0|_{L^2}^2
+
C\EE\|\eta\|_{L^2(0,T;H^{-1}_2)}^2.
\EEQS

\item
Assume that
\[
\EE|v_0|_{L^4}^2<\infty \qquad \mbox{and} \qquad \eta\in
\CM^{2}_{\mathfrak A}(0,T;H^{-1}_4(\CO)).
\]

Then equation \eqref{eq_v_1} admits a unique solution $v$, and there exists
a constant $C>0$ such that
\DEQS
\EE\|v\|_{L^2(0,T;H^1_4)}^2
&\le&
\EE|v_0|_{L^4}^2
+
C\EE\|\eta\|_{L^2(0,T;H^{-1}_4)}^2,
\EEQS
and
\DEQS
\EE\|v\|_{C([0,T];L^4)}^2
&\le&
\EE|v_0|_{L^4}^2
+
C\EE\|\eta\|_{L^2(0,T;H^{-1}_4)}^2.
\EEQS

\item
Assume that
\[
\EE|v_0|_{H^1_{\porous+1}}^{\porous+1}<\infty \qquad \mbox{and} \qquad \eta\in
\CM^{\porous+1}_{\mathfrak A}
\left(
0,T;
H^{-\frac{\porous-1}{\porous+1}}_{\porous+1}(\CO)
\right).
\]

Then equation \eqref{eq_v_1} admits a unique solution $v$, and there exist
constants $C_1,C_2>0$ such that
\DEQS
\EE\Big[
\sup_{0\le s\le T}
|v(s)|_{H^1_{\porous+1}}^{\porous+1}
\Big] \le
\EE|v_0|_{H^1_{\porous+1}}^{\porous+1}+C_1\EE\|\eta\|_{L^{\porous+1}
(0,T;H^{-\frac{\porous-1}{\porous+1}}_{\porous+1})}^{\porous+1},
\EEQS
and
\DEQS
\EE
\|v\|_{L^{\porous+1}
(0,T;
H^{\frac{\porous+3}{\porous+1}}_{\porous+1})}^{\porous+1}
&\le&
\EE|v_0|_{H^1_{\porous+1}}^{\porous+1}+C_2\EE\|\eta\|_{L^{\porous+1}
(0,T;H^{-\frac{\porous-1}{\porous+1}}_{\porous+1})}^{\porous+1}.
\EEQS

\item
Assume that
\[
\EE
|v_0|_{H^{\frac{2\porous}{\porous+1}}_{\porous+1}}^{\porous+1}
<\infty \qquad \mbox{and} \qquad \eta\in
\CM^{\porous+1}_{\mathfrak A}
(0,T;L^{\porous+1}(\CO)).
\]

Then equation \eqref{eq_v_1} admits a unique solution $v$, and there exist
constants $C_1,C_2>0$ such that
\DEQS
\EE\|v\|_{L^{\porous+1}(0,T;H^2_{\porous+1})}^{\porous+1} \le
\EE|v_0|_{H^{\frac{2\porous}{\porous+1}}_{\porous+1}}^{\porous+1}
+C_1\EE\|\eta\|_{L^{\porous+1}(0,T;L^{\porous+1})}^{\porous+1},
\EEQS
and
\DEQS
\EE\|v\|_{C([0,T]; H^{\frac{2\porous}{\porous+1}}_{\porous+1})}^{\porous+1} \le \EE
|v_0|_{H^{\frac{2\porous}{\porous+1}}_{\porous+1}}^{\porous+1}
+C_2\EE\|\eta\|_{L^{\porous+1}(0,T;L^{\porous+1})}^{\porous+1}.
\EEQS
\end{enumerate}
\end{proposition}

\begin{proof}[Proof of Proposition~\ref{existencev}]
By \cite[Example~3.2\,(1)--(4)]{vanNeerven1}, the Laplacian on $\mathbb{T}^2$ admits a
bounded $H^\infty$-calculus on the spaces
\[
H^{-1}_2(\CO),\qquad
H^{-1}_4(\CO),\qquad
L^2(\CO),
\qquad\text{and}\qquad
L^{\porous+1}(\CO).
\]
For background on the $H^\infty$-functional calculus, we refer to
\cite{haase}. Each assertion follows from an application of
\cite[Theorem~4.5]{vanNeerven1} with a suitable choice of the interpolation
couple $(X_0,X_1)$.

\noindent
\emph{Proof of \emph{(a)}.}
We apply \cite[Theorem~4.5]{vanNeerven1} with
\[
p=2,
\qquad
X_0=H^{-1}_2(\CO),
\qquad
X_1=H^1_2(\CO),
\]
and define
\[
B(v)[\psi]:=v\psi,
\qquad
\psi\in\calH_2,
\]
together with
\[
F(v):=\alpha v,
\qquad
f(t):=\eta(t).
\]
The Hilbert--Schmidt norm of $B$ is estimated in \eqref{BGI2}.
Assumption~\ref{wiener1} therefore implies that $B$ satisfies Hypothesis
\textnormal{(HB)} of \cite[p.~1384]{vanNeerven1}. Consequently, there exists
a constant $C>0$ such that
\[
\EE\|v\|_{L^2(0,T;H^1_2)}^2
\le
\EE|v_0|_{L^2}^2
+
C\EE\|\eta\|_{L^2(0,T;H^{-1}_2)}^2.
\]
The corresponding maximal-regularity estimate also gives
\[
\EE\|v\|_{C([0,T];L^2)}^2
\le
\EE|v_0|_{L^2}^2
+
C\EE\|\eta\|_{L^2(0,T;H^{-1}_2)}^2.
\]

\noindent
\emph{Proof of \emph{(b)}.}
We now choose
\[
p=2,
\qquad
X_0=H^{-1}_4(\CO),
\qquad
X_1=H^1_4(\CO),
\]
and again set
\[
B(v)[\psi]:=v\psi,
\qquad
\psi\in\calH_2,
\qquad
F(v):=\alpha v,
\qquad
f(t):=\eta(t).
\]
The $\gamma$-radonifying norm
\[
|B(v)|_{L_\gamma(\calH_2,L^4)}
\]
is estimated. By Assumption~\ref{wiener1}, the mapping $B$
satisfies Hypothesis \textnormal{(HB)}. Hence,
\[
\EE\|v\|_{L^2(0,T;H^1_4)}^2
\le
\EE|v_0|_{L^4}^2
+
C\EE\|\eta\|_{L^2(0,T;H^{-1}_4)}^2,
\]
and
\[
\EE\|v\|_{C^{(0)}([0,T];L^4)}^2
\le
\EE|v_0|_{L^4}^2
+
C\EE\|\eta\|_{L^2(0,T;H^{-1}_4)}^2.
\]

\noindent
\emph{Proof of \emph{(c)}.}
We next apply \cite[Theorem~4.5]{vanNeerven1} with $p=\porous+1,$ and
\[
X_0
=
H^{-\frac{\porous-1}{\porous+1}}_{\porous+1}(\CO),
\qquad
X_1
=
H^{\frac{\porous+3}{\porous+1}}_{\porous+1}(\CO).
\]
The corresponding interpolation spaces are
\[
X_{\frac12}
=
H^{\frac{2}{\porous+1}}_{\porous+1}(\CO),
\qquad
X_{1-\frac1p,p}
=
H^1_{\porous+1}(\CO).
\]
We set
\[
B(v)[\psi]:=v\psi,
\qquad
\psi\in\calH_2,
\qquad
F(v):=\alpha v,
\qquad
f(t):=\eta(t).
\]
The norm
\[
|B(v)|_{L_\gamma(\calH_2,X_{\frac12})}
\]
is estimated in \eqref{BGI5}. Hence Assumption~\ref{wiener1} again yields
Hypothesis \textnormal{(HB)}. It follows that
\[
\EE
\|v\|_{C([0,T];H^1_{\porous+1})}^{\porous+1}
\le
\EE|v_0|_{H^1_{\porous+1}}^{\porous+1}
+
C
\EE
\|\eta\|_{L^{\porous+1}(0,T;X_0)}^{\porous+1},
\]
and
\[
\EE
\|v\|_{L^{\porous+1}
(0,T;
H^{\frac{\porous+3}{\porous+1}}_{\porous+1})}^{\porous+1}
\le
\EE|v_0|_{H^1_{\porous+1}}^{\porous+1}
+
C
\EE
\|\eta\|_{L^{\porous+1}(0,T;X_0)}^{\porous+1}.
\]

\noindent
\emph{Proof of \emph{(d)}.}
Finally, we apply \cite[Theorem~4.5]{vanNeerven1} with
\[
p=\porous+1,
\qquad
X_0=L^{\porous+1}(\CO),
\qquad
X_1=H^2_{\porous+1}(\CO).
\]
In this case,
\[
X_{\frac12}=H^1_{\porous+1}(\CO),
\qquad
X_{1-\frac1p,p}
=
H^{\frac{2\porous}{\porous+1}}_{\porous+1}(\CO).
\]
As before, we set
\[
B(v)[\psi]:=v\psi,
\qquad
\psi\in\calH_2,
\qquad
F(v):=\alpha v,
\qquad
f(t):=\eta(t).
\]
The estimate of
\[
|B(v)|_{L_\gamma(\calH_2,X_{\frac12})}
\]
is again provided by \eqref{BGI5}, and Assumption~\ref{wiener1} implies
that Hypothesis \textnormal{(HB)} is satisfied. Theorem~4.5 of
\cite{vanNeerven1} therefore yields
\[
\EE
\|v\|_{L^{\porous+1}(0,T;H^2_{\porous+1})}^{\porous+1}
\le
\EE
|v_0|_{H^{\frac{2\porous}{\porous+1}}_{\porous+1}}^{\porous+1}
+
C
\EE
\|\eta\|_{L^{\porous+1}(0,T;L^{\porous+1})}^{\porous+1},
\]
together with
\[
\EE
\|v\|_{C([0,T];
H^{\frac{2\porous}{\porous+1}}_{\porous+1})}^{\porous+1}
\le
\EE
|v_0|_{H^{\frac{2\porous}{\porous+1}}_{\porous+1}}^{\porous+1}
+
C
\EE
\|\eta\|_{L^{\porous+1}(0,T;L^{\porous+1})}^{\porous+1}.
\]
This completes the proof.
\end{proof}

\smallskip

We now combine the well-posedness result for \eqref{Tsysv} with a variational treatment of the nonlinear equation \eqref{Tsysu}. For the process $v$ constructed in Proposition~\ref{existencev}, the following proposition establishes the existence and uniqueness of the corresponding solution $u$, and hence of the coupled cut-off system.

\begin{proposition}\label{existence}
Let $\porous>1$, $R_1>0$, and
$\eta\in\CX_\MA(R_1)$. Then there exists a unique pair
$(u,v)$ solving the cut-off system
\eqref{Tsysu}--\eqref{Tsysv}. Moreover,
\begin{align}\label{esti_uv}
\EE\Bigg[
\sup_{0\le s\le T}|u(s)|_{H^{-1}_2}^2
+
\int_0^T|u(s)|_{L^{\porous+1}}^{\porous+1}\,ds
\Bigg]
<\infty.
\end{align}
\end{proposition}

\begin{proof}[Proof of Proposition~\ref{existence}]
Fix $R_1>0$ and
$\eta\in\CX_\MA(R_1)$. By
Proposition~\ref{existencev}, there exists a unique solution $v$ to
\eqref{Tsysv}. In particular, under the assumptions of
Proposition~\ref{existencev}, we have, $\PP$-almost surely,
\[
\vnn
\in
C\left(
[0,T];
H^{\frac{2\porous}{\porous+1}}_{\porous+1}(\CO)
\right)
\cap
L^{\porous+1}
\left(
0,T;
H^2_{\porous+1}(\CO)
\right),
\]
and $v$ satisfies the corresponding estimates stated in
Proposition~\ref{existencev}.

It therefore remains to establish the existence and uniqueness of a
solution $u$ to \eqref{Tsysu}. To this end, we verify the assumptions of
\cite[Theorem~5.1.3]{weiroeckner} for $\porous>1$.

\smallskip

\noindent \textbf{The variational setting.}

We introduce the Gelfand triple $V\subset\CH\cong\CH^\ast\subset V^\ast,$ where
\[
\CH:=H^{-1}_2(\CO),
\qquad
V:=L^p(\CO),
\qquad
p:=\porous+1,
\]
and
\[
V^\ast
:=
\left\{
u\in\mathcal D'(\CO):
u=-\DeltaA v
\text{ for some }v\in L^{p'}(\CO)
\right\},
\qquad
p':=\frac{\porous+1}{\porous}.
\]
Here, $\CH=H^{-1}_2(\CO)$ is identified with the dual of
$H^1_2(\CO)$ associated with the periodic boundary
condition. The duality pairing between $V^\ast$ and $V$ is defined by
\[
{}_{V^\ast}\langle u,w\rangle_V
:=
\int_\CO
\bigl((-\DeltaA)^{-1}u\bigr)(x)w(x)\,dx.
\]

For fixed $v$, $\eta$, $t$, and $\omega$, define
\begin{align}
\mathcal A_v(t,u,\omega)
:={}&
r_u\DeltaA u^{[\porous]}
-
\chi
h^1_{n_1}(\eta,t)
h^2_{n_2}(\nabla v,t)
\Div\bigl(\eta(t,\omega)\nabla v(t,\omega)\bigr) +\mu u.
\label{def:Av}
\end{align}
The diffusion coefficient is given by
\[
\mathcal B(u):=\sigma_u u.
\]
We shall verify hypotheses
\textnormal{(H1)}, \textnormal{(H2$^\prime$)},
\textnormal{(H3)}, and \textnormal{(H4$^\prime$)} of
\cite[Theorem~5.1.3]{weiroeckner}.

\smallskip

\noindent \textbf{The chemotaxis forcing.}

Consider the progressively measurable process
\[
\xi:
[0,T]\times\Omega
\longrightarrow
V^\ast,
\qquad
\xi(t,\omega)
:=
\Div\bigl(\eta(t,\omega)\nabla v(t,\omega)\bigr).
\]
For every $w\in V$,
\begin{align*}
{}_{V^\ast}\langle\xi(t,\omega),w\rangle_V
={}&
h^1_{n_1}(\eta,t)
h^2_{n_2}(\nabla v,t) \times
\int_\CO
(-\DeltaA)^{-1}
\Div\bigl(\eta(t,\omega)\nabla v(t,\omega)\bigr)
\,w(x)\,dx.
\end{align*}

As in Remark~\ref{remark11}, define
\begin{equation}\label{def_f}
f(t)
:=
\chi
h^1_{n_1}(\eta,t)
h^2_{n_2}(\nabla v,t)
\eta(t)\nabla v(t).
\end{equation}
Remark~\ref{remark11} yields a constant
$C(n_1,n_2)>0$ such that
\[
\|f\|_{\myspacenO}
\le
C(n_1,n_2).
\]
Moreover, for every $\ep>0$, there exists a non-negative function
$g_\eta^{\ep,n_1,n_2}$ such that
\begin{equation}\label{eq:chem-force-bound}
\left|
{}_{V^\ast}
\left\langle
-\chi
h^1_{n_1}(\eta,t)
h^2_{n_2}(\nabla v,t)
\Div(\eta\nabla v),
w
\right\rangle_V
\right|
\le
g_\eta^{\ep,n_1,n_2}(t)
+
\ep|w|_V^{\porous+1}
+
C_2(\ep)|w|_\CH^2,
\end{equation}
where
\[
\|
g_\eta^{\ep,n_1,n_2}
\|_{L^{m^\ast}
(0,T;H^{-\sfrac32}_{r^\ast})}
\le
C(\ep,n_1,n_2)
R_1^{\frac{2}{1+2q}}.
\]

\smallskip

\noindent \textbf{Boundedness of the drift operator.}

For fixed $t\in[0,T]$ and $\omega\in\Omega$, the mapping $u\longmapsto\mathcal A_v(t,u,\omega)$ maps $V$ into $V^\ast$. Indeed, for every $u,w\in V$, using
Remark~\ref{remark11}, interpolation, and Young's inequality, we obtain
{\renewcommand{\|}{|}
\begin{align}
&\left|
{}_{V^\ast}
\langle
\mathcal A_v(t,u,\omega),w
\rangle_V
\right|
\notag\\
&=
\Bigg|
-r_u\int_\CO u^{[\porous]}w\,dx
-\chi
h^1_{n_1}(\eta,t)
h^2_{n_2}(\nabla v,t)
\int_\CO
(-\DeltaA)^{-1}
\Div(\eta\nabla v)\,w\,dx +\mu\,{}_{V^\ast}\langle u,w\rangle_V
\Bigg|
\notag\\
&\le
r_u|u|_{L^{\porous+1}}^\porous
|w|_{L^{\porous+1}}
+
\chi
h^1_{n_1}(\eta,t)
h^2_{n_2}(\nabla v,t)
\notag\\
&\qquad\times
\left|
(-\DeltaA)^{-\frac34}
\Div(\eta(t,\omega)\nabla v(t,\omega))
\right|_{H^{-\sfrac32}_{r^\ast}}
|w|_{\myspaceu}
+
|\mu|\,|u|_\CH|w|_\CH
\notag\\
&\le
r_u|u|_{L^{\porous+1}}^\porous
|w|_{L^{\porous+1}}
+
g_\eta^{\ep,n_1,n_2}(t)
+
\ep|w|_{L^{\porous+1}}^{\porous+1} +
C_2(\ep)|w|_{H^{-1}_2}^2
+
|\mu|\,|u|_\CH|w|_\CH.
\label{eq:A-bounded}
\end{align}
}
Consequently, $\mathcal A_v(t,\cdot,\omega):V\to V^\ast$ is bounded.

\paragraph{Verification of \textnormal{(H1)}: hemicontinuity.}

Let $u_1,u_2,w\in V$, $t\in[0,T]$, and $\omega\in\Omega$. We need to show
that
\[
\lambda
\longmapsto
{}_{V^\ast}
\langle
\mathcal A_v(t,u_1+\lambda u_2,\omega),
w
\rangle_V
\]
is continuous on $\RR$.

The chemotactic forcing is independent of the solution variable $u$,
while all remaining linear terms are evidently continuous in $\lambda$.
Furthermore,
\[
\lambda
\longmapsto
(u_1+\lambda u_2)^{[\porous]}
\]
is pointwise continuous. On every bounded interval of $\lambda$, the
integrand is dominated by an $L^1(\CO)$-function depending only on
$u_1,u_2$, and $w$. Hence, by the dominated convergence theorem,
\[
\lambda
\longmapsto
\int_\CO
(u_1+\lambda u_2)^{[\porous]}w\,dx
\]
is continuous. This proves \textnormal{(H1)}.

\paragraph{Verification of \textnormal{(H2$^\prime$)}: local monotonicity.}

Let $u,w\in V$. Since the chemotactic forcing does not depend on the
solution variable, it cancels when taking the difference. Therefore,
\begin{align}
&{}_{V^\ast}
\langle
\mathcal A_v(t,u,\omega)
-
\mathcal A_v(t,w,\omega),
u-w
\rangle_V
+
|\mathcal B(u)-\mathcal B(w)|_{\CL_2(\calH_1,\CH)}^2
\notag\\
&=
-r_u
\int_\CO
\bigl(u^{[\porous]}-w^{[\porous]}\bigr)(u-w)\,dx
+
\mu|u-w|_\CH^2
+
|\sigma_u(u-w)|_{\CL_2(\calH_1,\CH)}^2.
\label{eq:H2-start}
\end{align}
The mapping $z\longmapsto z^{[\porous]}$ is monotone. Hence,
\[
\int_\CO
\bigl(u^{[\porous]}-w^{[\porous]}\bigr)(u-w)\,dx
\ge0.
\]
Using the Lipschitz continuity of the noise coefficient in $\CH$, we
obtain
\[
{}_{V^\ast}
\langle
\mathcal A_v(t,u,\omega)
-
\mathcal A_v(t,w,\omega),
u-w
\rangle_V
+
|\mathcal B(u)-\mathcal B(w)|_{\CL_2(\calH_1,\CH)}^2
\le
C|u-w|_\CH^2.
\]
Thus \textnormal{(H2$^\prime$)} is satisfied.

\paragraph{Verification of \textnormal{(H3)}: coercivity.}

Let $u\in V$. Using the identity $u^{[\porous]}u=|u|^{\porous+1},$ together with \eqref{eq:chem-force-bound}, we obtain
\begin{align}
&{}_{V^\ast}
\langle
\mathcal A_v(t,u,\omega),u
\rangle_V
+
|\mathcal B(u)|_{\CL_2(\calH_1,\CH)}^2
\notag\\
&=
-r_u|u|_{L^{\porous+1}}^{\porous+1}
-
\chi
h^1_{n_1}(\eta,t)
h^2_{n_2}(\nabla v,t)
\int_\CO
(-\DeltaA)^{-1}
\Div(\eta\nabla v)\,u\,dx +
\mu|u|_\CH^2
+
|\sigma_u u|_{\CL_2(\calH_1,\CH)}^2
\notag\\
&\le
-r_u|u|_{L^{\porous+1}}^{\porous+1}
+
\ep|u|_{L^{\porous+1}}^{\porous+1}
+
C_2(\ep)|u|_\CH^2
+
g_\eta^{\ep,n_1,n_2}(t) +
\mu|u|_\CH^2
+
C|u|_\CH^2.
\end{align}
Choosing $\ep=\frac{r_u}{4},$ we infer that
\begin{align}
&{}_{V^\ast}
\langle
\mathcal A_v(t,u,\omega),u
\rangle_V
+
|\mathcal B(u)|_{\CL_2(\calH_1,\CH)}^2 \le
-\frac{3r_u}{4}
|u|_{L^{\porous+1}}^{\porous+1}
+
C|u|_\CH^2
+
g_\eta^{\ep,n_1,n_2}(t).
\label{eq:H3-final}
\end{align}
Moreover,
\[
\|
g_\eta^{\ep,n_1,n_2}
\|_{L^{m^\ast}
(0,T;H^{-\sfrac32}_{r^\ast})}
\le
C(\ep,n_1,n_2)
R_1^{\frac{2}{1+2q}}.
\]
This verifies \textnormal{(H3)}.

\paragraph{Verification of \textnormal{(H4$^\prime$)}: growth.}

Let $u\in V$. From \eqref{eq:A-bounded} and the definition of
$\mathcal A_v$, we obtain
\begin{align}
|\mathcal A_v(t,u,\omega)|_{V^\ast}
&\le
C\Big(
1
+
|u|_{L^{\porous+1}}^\porous
+
|u|_\CH
\Big)
+
G_\eta^{n_1,n_2}(t),
\label{eq:H4-growth}
\end{align}
where $G_\eta^{n_1,n_2}$ is determined by the chemotactic forcing and
satisfies the integrability estimate obtained in
Remark~\ref{remark11}. Consequently,
\[
|\mathcal A_v(t,u,\omega)|_{V^\ast}^{p'}
\le
C\Big(
1
+
|u|_V^{\porous+1}
+
|u|_\CH^{p'}
\Big)
+
C|G_\eta^{n_1,n_2}(t)|^{p'},
\qquad
p'=\frac{\porous+1}{\porous}.
\]
Thus \textnormal{(H4$^\prime$)} holds.

We have therefore verified hypotheses
\textnormal{(H1)}, \textnormal{(H2$^\prime$)},
\textnormal{(H3)}, and \textnormal{(H4$^\prime$)} of
\cite[Theorem~5.1.3]{weiroeckner}. Hence, that theorem yields the
existence of a unique variational solution $u$ to \eqref{Tsysu}.
Moreover,
\[
\EE\Bigg[
\sup_{0\le s\le T}|u(s)|_{H^{-1}_2}^2
\Bigg]
+
\EE\Bigg[
\int_0^T
|u(s)|_{L^{\porous+1}}^{\porous+1}\,ds
\Bigg]
<\infty.
\]
Combining this result with Proposition~\ref{existencev} proves the
existence and uniqueness of the pair $(u,v)$ and establishes
\eqref{esti_uv}.
\end{proof}

The previous two propositions establish the well-posedness of the individual equations \eqref{Tsysv} and \eqref{Tsysu}. Combining these results immediately yields the well-posedness of the coupled cut-off system together with the corresponding a priori estimates.

\begin{corollary}\label{prop existence}
For any $n_1,n_2\in\NN$, $R_1>0$, and
$\eta\in\CX_\MA(R_1)$, there exists a unique pair
$(\unn,\vnn)$ solving the coupled system
$\eqnnref$
with initial data $(u_0,v_0)$.

Moreover, there exists a constant $C>0$ such that
\[
\EE\Big[
\sup_{0\le s\le T}|u(s)|_{H^{-1}_2}^2
+\int_0^T |u(s)|^{\porous +1}_{L^{\porous +1}}\,ds
\Big]
\le C.
\]

Furthermore, there exist constants $C_1,C_2>0$ such that
\[
\EE \|v\|_{L^4(0,T;H^1_4)}
\le
\EE|v_0|_{L^4}^{4}
+
C_1\,
\EE\|\eta\|_{L^2(0,T;H^{-1}_2)}^2,
\]
and
\[
\EE\|v\|_{C([0,T];H^0_4)}^{4}
\le
\EE|v_0|_{L^4}^{4}
+
C_2\,
\EE\|\eta\|_{L^2(0,T;H^{-1}_2)}^2.
\]

If, in addition,
\[
\EE|v_0|_{H^{\frac{2\porous}{\porous+1}}_{\porous+1}}^{\porous+1}
<\infty,
\]
then there exist constants $C_3,C_4>0$ such that
\begin{align}
\EE\Big[
\sup_{0\le s\le T}
|v(s)|_{H^1_2}^{\porous+1}
\Big]
&\le
\EE|v_0|_{H^1_{\porous+1}}^{\porous+1}
+
C_3
\EE\|\eta\|_{L^{\porous+1}
(0,T;
H^{-\frac{\porous-1}{\porous+1}}_{\porous+1})}^{\porous+1},
\label{esti reg v1}
\\
\EE
\|v\|_{L^{\porous+1}
(0,T;
H^{\frac{\porous+3}{\porous+1}}_{\porous+1})}^{\porous+1}
&\le
\EE|v_0|_{H^1_{\porous+1}}^{\porous+1}
+
C_4
\EE\|\eta\|_{L^{\porous+1}
(0,T;
H^{-\frac{\porous-1}{\porous+1}}_{\porous+1})}^{\porous+1}.
\label{esti reg v2}
\end{align}

\end{corollary}

\begin{proof}
By Proposition~\ref{existencev}, for every
$\eta\in\CX_\MA(R_1)$ there exists a unique solution
$\vnn$ to \eqref{Tsysv}. In particular,
\begin{equation}\label{exholds}
\EE\Big[
\int_0^T
|\nabla v(s)|_{L^{\frac{\porous+1}{\porous}}}^{\frac{\porous+1}{\porous-1}}
\,ds
\Big]
<\infty.
\end{equation}
Consequently, the assumptions required in Proposition~\ref{existence} are satisfied. Hence, there exists a unique solution $\unn$ to \eqref{Tsysu} corresponding to the process $\vnn$.

Therefore, the coupled system $\eqnnref$ admits a unique solution
$(\unn,\vnn)$ satisfying
\[
\EE\Big[
\sup_{0\le s\le T}|u(s)|_{H^{-1}_2}^2
+
\int_0^T
|u(s)|_{L^{\porous+1}}^{\porous+1}
\,ds
\Big]
<\infty,
\]
together with the regularity estimates for $v$ obtained in
Proposition~\ref{existencev}, namely
\eqref{esti reg v1}--\eqref{esti reg v2}. This completes the proof.
\end{proof}

\subsection{Invariance of $\SubX$}

We now verify that the solution operator associated with the cut-off system
$\eqnnref$ leaves the admissible set $\SubX$ invariant, which is one of the key
assumptions required for the application of the stochastic Schauder--Tychonoff
fixed-point theorem. Recall from \eqref{eq:XAdef} that $\SubX$ is defined by the
single constraint consisting of an $H^{-1}_2(\CO)$-energy bound together with an
$L^{q+1}(\CO)$-integrability bound; no entropy constraint is imposed, for the
reasons given in Remark~\ref{rem:noentropy}. It therefore suffices to establish
that this bound is preserved by $\CTnn$.

We derive a uniform bound in $H^{-1}_2(\CO)$ together with the corresponding
$L^{q+1}(\CO)$-integrability estimate.

The proof is based on It\^o's formula applied to the functional
$u\mapsto |u|_{H^{-1}_2}^2$. As before, the main difficulty is the chemotactic drift, which is controlled by means of the interpolation estimate from Remark~\ref{remark11}. The stochastic terms are estimated using the Burkholder--Davis--Gundy inequality, and the argument is concluded by an application of Gronwall's lemma.

\begin{proposition}\label{prop_invariant}

Fix $n_1,n_2\in\NN$, let $q>\frac43$, and let
$\eta\in\SubX$.
Suppose that
$(\unn,\vnn)$
is the unique solution of the cut-off system
$\eqnnref$. Then there exists a constant $C=C(T,n_1,n_2,R_1)>0,$ independent of $(\unn,\vnn)$, such that
\begin{align}
&
\EE\Bigg[
\sup_{0\le t\le T}
|\unn(t)|_{H^{-1}_2}^2
\Bigg]
+ \frac{r_u}{2}
\EE \int_0^T
|\unn(s)|_{L^{q+1}}^{q+1}\,ds \le C\left(1+\EE|u_0|_{H^{-1}_2}^2+R_1^{\frac{2}{1+2q}}\right).
\label{eq:Hminus1estimate}
\end{align}

Consequently,
the first constraint appearing in the definition of
$\SubX$
is satisfied.

\end{proposition}

\begin{proof}

The proof is divided into four steps.

\smallskip

\noindent {\bf Step I. Application of It\^o's formula.}

We apply It\^o's formula to the functional $\Phi:H^{-1}_2(\CO)\rightarrow\RR, \ \Phi(u)=|u|_{H^{-1}_2}^2.$ Since
$(\unn,\vnn)$
solves the cut-off system $\eqnnref$, we obtain
\begin{align}
|\unn(t)|_{H^{-1}_2}^2
-
|u_0|_{H^{-1}_2}^2 &= 2
\int_0^t
\Big\langle \unn(s),
r_u\Delta\unn^{[q]}(s)
\Big\rangle_{H^{-1}_2}
\,ds
\notag\\
&
\quad
-
2\chi
\int_0^t
\Big\langle
\unn(s),
\Div\!\left(
h_{n_1}^1(\eta,s)
h_{n_2}^2(\nabla\vnn,s)
\eta(s)\nabla\vnn(s)
\right)
\Big\rangle_{H^{-1}_2}
\,ds
\notag\\
&
\quad
+
2
\sum_{k\in\BI_1}
\int_0^t
\Big\langle
\unn(s),
\sigma_u\unn(s)\psi_k^{(1)}
\Big\rangle_{H^{-1}_2}
\,d\beta_k^{(1)}(s)
\notag\\
&
\quad
+
\sum_{k\in\BI_1}
\int_0^t
\sigma_u^2
|\unn(s)\psi_k^{(1)}|_{H^{-1}_2}^2
\,ds.
\label{eq:HminusIto1}
\end{align}

The first drift term corresponds to the porous-medium diffusion,
the second one represents the chemotactic interaction,
the third term is the stochastic integral,
while the last term is the It\^o correction.

Using the identity $\langle u,\Delta u^{[q]}
\rangle_{H^{-1}_2}
= - \int_{\CO} u^{[q+1]} \,dx,$ it follows that
\begin{align}
&
|\unn(t)|_{H^{-1}_2}^2
-
|u_0|_{H^{-1}_2}^2
+
2r_u
\int_0^t
|\unn(s)|_{L^{q+1}}^{q+1}
\,ds
\notag\\
&
=
-
2\chi
\int_0^t
\Big\langle
\unn(s),
\Div\!\left(
h_{n_1}^1(\eta,s)
h_{n_2}^2(\nabla\vnn,s)
\eta(s)\nabla\vnn(s)
\right)
\Big\rangle_{H^{-1}_2}
\,ds
\notag\\
&
\quad
+
2
\sum_{k\in\BI_1}
\int_0^t
\Big\langle
\unn(s),
\sigma_u\unn(s)\psi_k^{(1)}
\Big\rangle_{H^{-1}_2}
\,d\beta_k^{(1)}(s) + \sum_{k\in\BI_1} \int_0^t
\sigma_u^2
|\unn(s)\psi_k^{(1)}|_{H^{-1}_2}^2
\,ds.
\label{eq:HminusIto2}
\end{align}

The diffusion therefore produces exactly the coercive
$L^{q+1}$-term required in the definition of $\SubX$.
It remains to estimate the chemotactic contribution and the stochastic
terms.

\smallskip

\noindent {\bf Step II. Estimate of the nonlinear drift.}

The nonlinear term is
\[
\mathcal I_{\mathrm{chem}}(t)
:=
-2\chi
\int_0^t
\Big\langle
\unn(s),
\Div\!\left(
h_{n_1}^1(\eta,s)
h_{n_2}^2(\nabla\vnn,s)
\eta(s)\nabla\vnn(s)
\right)
\Big\rangle_{H^{-1}_2}
\,ds.
\]

The estimate developed in Remark~\ref{remark11} applies directly to this
quantity. Indeed, for every $\varepsilon>0$, there exists a function $g_\eta^{\varepsilon,n_1,n_2}
\in L^{m^\ast} \bigl( 0,T; H^{-3/2}_{r^\ast}(\CO) \bigr)$ such that
\begin{align}
&
\left|
\Big\langle
\unn,
\Div\!\left(
h_{n_1}^1(\eta)
h_{n_2}^2(\nabla\vnn)
\eta\nabla\vnn
\right)
\Big\rangle_{H^{-1}_2}
\right|
\notag\\
&
\qquad
\le
\varepsilon
|\unn|_{L^{q+1}}^{q+1}
+
C_1(\varepsilon)
|\unn|_{H^{-1}_2}^2
+
g_\eta^{\varepsilon,n_1,n_2}(t),
\label{eq:nonlinear1}
\end{align}
where
\[
\left\|
g_\eta^{\varepsilon,n_1,n_2}
\right\|_{L^{m^\ast}(0,T;H^{-3/2}_{r^\ast})}
\le
C(\varepsilon,n_1,n_2)
R_1^{\frac{2}{1+2q}}.
\]

Integrating \eqref{eq:nonlinear1} over $(0,t)$ yields
\begin{align}
|\mathcal I_{\mathrm{chem}}(t)|
\le&
2\chi\varepsilon
\int_0^t
|\unn(s)|_{L^{q+1}}^{q+1}
\,ds
+
2\chi
C_1(\varepsilon)
\int_0^t
|\unn(s)|_{H^{-1}_2}^2
\,ds +
2\chi
\int_0^t
g_\eta^{\varepsilon,n_1,n_2}(s)
\,ds.
\label{eq:nonlinear2}
\end{align}

Finally, Hölder's inequality together with the estimate on
$g_\eta^{\varepsilon,n_1,n_2}$ gives
\[
\int_0^t
g_\eta^{\varepsilon,n_1,n_2}(s)\,ds
\le
C(T,\varepsilon,n_1,n_2)
R_1^{\frac{2}{1+2q}},
\]
and therefore
\begin{align}
|\mathcal I_{\mathrm{chem}}(t)|
\le&
2\chi\varepsilon
\int_0^t
|\unn(s)|_{L^{q+1}}^{q+1}
\,ds
+
2\chi
C_1(\varepsilon)
\int_0^t
|\unn(s)|_{H^{-1}_2}^2
\,ds +
C(T,\varepsilon,n_1,n_2)
R_1^{\frac{2}{1+2q}}.
\label{eq:nonlinear-final}
\end{align}

Substituting this estimate into
\eqref{eq:HminusIto2}, we arrive at
\begin{align}
&
|\unn(t)|_{H^{-1}_2}^2
-
|u_0|_{H^{-1}_2}^2
+
\left(
2r_u
-
2\chi\varepsilon
\right)
\int_0^t
|\unn(s)|_{L^{q+1}}^{q+1}
\,ds
\notag\\
&
\le
2\chi
C_1(\varepsilon)
\int_0^t
|\unn(s)|_{H^{-1}_2}^2
\,ds
+
C(T,\varepsilon,n_1,n_2)
R_1^{\frac{2}{1+2q}}
\notag\\
&
\quad
+
2
\sum_{k\in\BI_1}
\int_0^t
\Big\langle
\unn(s),
\sigma_u\unn(s)\psi_k^{(1)}
\Big\rangle_{H^{-1}_2}
\,d\beta_k^{(1)}(s) +
\sum_{k\in\BI_1} \int_0^t \sigma_u^2
|\unn(s)\psi_k^{(1)}|_{H^{-1}_2}^2
\,ds.
\label{eq:beforeBDG}
\end{align}

The remaining stochastic terms are estimated in the next step by means of the
Burkholder--Davis--Gundy inequality.

\smallskip

\noindent {\bf Step III. Estimate of the stochastic terms.}

Define the continuous local martingale
\[
M_u(t)
:=
2
\sum_{k\in\BI_1}
\int_0^t
\Big\langle
\unn(s),
\sigma_u\unn(s)\psi_k^{(1)}
\Big\rangle_{H^{-1}_2}
\,d\beta_k^{(1)}(s).
\]
By Assumption~\ref{wiener1} and the estimate established in
\eqref{BGI2}, there exists a constant $C_{Q_1}>0$ such that
\begin{equation}
\label{eq:noise-correction-Hminus}
\sum_{k\in\BI_1}
|\sigma_u\unn(s)\psi_k^{(1)}|_{H^{-1}_2}^2
\le
C_{Q_1}\sigma_u^2
|\unn(s)|_{H^{-1}_2}^2.
\end{equation}
Consequently,
\begin{align}
&
\sum_{k\in\BI_1}
\int_0^t
\sigma_u^2
|\unn(s)\psi_k^{(1)}|_{H^{-1}_2}^2
\,ds \le
C_{Q_1}\sigma_u^2
\int_0^t
|\unn(s)|_{H^{-1}_2}^2
\,ds.
\label{eq:noise-correction-Hminus-integrated}
\end{align}

We next estimate the martingale term. By the
Burkholder--Davis--Gundy inequality,
\begin{align}
\EE\Big[
\sup_{0\le r\le t}|M_u(r)|
\Big]
&\le
C_{\mathrm{BDG}}
\EE
\Bigg[
\Bigg(
4\sigma_u^2
\sum_{k\in\BI_1}
\int_0^t
\Big|
\big\langle
\unn(s),
\unn(s)\psi_k^{(1)}
\big\rangle_{H^{-1}_2}
\Big|^2
\,ds
\Bigg)^{1/2}
\Bigg].
\label{eq:BDG-Hminus-1}
\end{align}
Using the Cauchy--Schwarz inequality in $H^{-1}_2(\CO)$ and
\eqref{eq:noise-correction-Hminus}, we infer that
\begin{align}
\EE\Big[
\sup_{0\le r\le t}|M_u(r)|
\Big]
&\le
C
\EE
\Bigg[
\Bigg(
\int_0^t
|\unn(s)|_{H^{-1}_2}^4
\,ds
\Bigg)^{1/2}
\Bigg]
\notag\\
&\le
C
\EE
\Bigg[
\sup_{0\le r\le t}
|\unn(r)|_{H^{-1}_2}
\left(
\int_0^t
|\unn(s)|_{H^{-1}_2}^2
\,ds
\right)^{1/2}
\Bigg].
\label{eq:BDG-Hminus-2}
\end{align}
Therefore, for every $\delta_0>0$, Young's inequality gives
\begin{align}
\EE\Big[
\sup_{0\le r\le t}|M_u(r)|
\Big]
&\le
\delta_0
\EE\Big[
\sup_{0\le r\le t}
|\unn(r)|_{H^{-1}_2}^2
\Big] +C_{\delta_0}
\int_0^t
\EE
|\unn(s)|_{H^{-1}_2}^2
\,ds.
\label{eq:BDG-Hminus-final}
\end{align}

Combining \eqref{eq:noise-correction-Hminus-integrated} and
\eqref{eq:BDG-Hminus-final}, we conclude that the stochastic terms
satisfy
\begin{align}
&
\EE\Big[
\sup_{0\le r\le t}|M_u(r)|
\Big]
+
\EE
\sum_{k\in\BI_1}
\int_0^t
\sigma_u^2
|\unn(s)\psi_k^{(1)}|_{H^{-1}_2}^2
\,ds
\notag\\
&\qquad
\le
\delta_0
\EE\Big[
\sup_{0\le r\le t}
|\unn(r)|_{H^{-1}_2}^2
\Big]
+
C_{\delta_0,\sigma_u,Q_1}
\int_0^t
\EE|\unn(s)|_{H^{-1}_2}^2
\,ds.
\label{eq:stochastic-Hminus-final}
\end{align}

\smallskip

\noindent {\bf Step IV. Gronwall argument and conclusion.}

We now take the supremum over $r\in[0,t]$ in
\eqref{eq:beforeBDG} and then take expectations. Using
\eqref{eq:stochastic-Hminus-final}, we obtain
\begin{align}
&
\EE\Big[
\sup_{0\le r\le t}
|\unn(r)|_{H^{-1}_2}^2
\Big]
+
\bigl(2r_u-2\chi\varepsilon\bigr)
\EE
\int_0^t
|\unn(s)|_{L^{q+1}}^{q+1}
\,ds
\notag\\
&\le
\EE|u_0|_{H^{-1}_2}^2
+
C(T,\varepsilon,n_1,n_2)
R_1^{\frac{2}{1+2q}}
+ 2 \chi C_1(\varepsilon)
\int_0^t
\EE|\unn(s)|_{H^{-1}_2}^2
\,ds
\notag\\
&\quad
+
\delta_0
\EE\Big[
\sup_{0\le r\le t}
|\unn(r)|_{H^{-1}_2}^2
\Big]
+
C_{\delta_0,\sigma_u,Q_1}
\int_0^t
\EE|\unn(s)|_{H^{-1}_2}^2
\,ds.
\label{eq:pre-Gronwall-Hminus}
\end{align}

Choose $\varepsilon=\frac{r_u}{2\chi}$ so that
\[
2r_u-2\chi\varepsilon=r_u,
\]
and choose $\delta_0=\frac12.$ After absorbing the corresponding supremum term into the left-hand
side, we arrive at
\begin{align}
&
\frac12
\EE\Big[
\sup_{0\le r\le t}
|\unn(r)|_{H^{-1}_2}^2
\Big]
+
r_u
\EE
\int_0^t
|\unn(s)|_{L^{q+1}}^{q+1}
\,ds
\notag\\
&\le
\EE|u_0|_{H^{-1}_2}^2
+
C(T,n_1,n_2)
R_1^{\frac{2}{1+2q}} + C_\ast
\int_0^t \EE|\unn(s)|_{H^{-1}_2}^2
\,ds,
\label{eq:Gronwall-Hminus-1}
\end{align}
where
\[
C_\ast
:=
2\chi
C_1\left(\frac{r_u}{2\chi}\right)
+
C_{\frac12,\sigma_u,Q_1}.
\]

Set
\[
Z(t)
:=
\EE\Big[
\sup_{0\le r\le t}
|\unn(r)|_{H^{-1}_2}^2
\Big].
\]
Since $\EE|\unn(s)|_{H^{-1}_2}^2
\le
Z(s),$ inequality \eqref{eq:Gronwall-Hminus-1} implies
\begin{equation}
\label{eq:Gronwall-Hminus-2}
Z(t)
\le
2\EE|u_0|_{H^{-1}_2}^2
+
2C(T,n_1,n_2)
R_1^{\frac{2}{1+2q}}
+
2C_\ast
\int_0^t Z(s)\,ds.
\end{equation}
Gronwall's lemma therefore yields
\begin{align}
Z(t)
&\le
\left[
2\EE|u_0|_{H^{-1}_2}^2
+
2C(T,n_1,n_2)
R_1^{\frac{2}{1+2q}}
\right]
e^{2C_\ast t}.
\label{eq:Hminus-sup-final}
\end{align}
In particular,
\begin{align}
\EE\Big[
\sup_{0\le t\le T}
|\unn(t)|_{H^{-1}_2}^2
\Big]
&\le
\left[
2\EE|u_0|_{H^{-1}_2}^2
+
2C(T,n_1,n_2)
R_1^{\frac{2}{1+2q}}
\right]
e^{2C_\ast T}.
\label{eq:Hminus-sup-final-T}
\end{align}

Returning to \eqref{eq:Gronwall-Hminus-1} and using
\eqref{eq:Hminus-sup-final-T}, we further obtain
\begin{align}
r_u
\EE
\int_0^T
|\unn(s)|_{L^{q+1}}^{q+1}
\,ds
&\le
\EE|u_0|_{H^{-1}_2}^2
+
C(T,n_1,n_2)
R_1^{\frac{2}{1+2q}}
\notag\\
&\quad
+
C_\ast T
\left[
2\EE|u_0|_{H^{-1}_2}^2
+
2C(T,n_1,n_2)
R_1^{\frac{2}{1+2q}}
\right]
e^{2C_\ast T}.
\label{eq:Lqplus1-final}
\end{align}

Combining \eqref{eq:Hminus-sup-final-T} and
\eqref{eq:Lqplus1-final}, we conclude that
\begin{align}
&
\EE\Bigg[
\sup_{0\le t\le T}
|\unn(t)|_{H^{-1}_2}^2 \Bigg]
+ \frac{r_u}{2} \EE \int_0^T |\unn(s)|_{L^{q+1}}^{q+1}\,ds
\le C \left(1 + \EE|u_0|_{H^{-1}_2}^2 + R_1^{\frac{2}{1+2q}} \right),
\label{eq:Hminus-clean-final}
\end{align}
where $C =
C\bigl(
T,n_1,n_2,r_u,\chi,
\sigma_u,Q_1
\bigr)>0.$ This proves \eqref{eq:Hminus1estimate}.

The estimate \eqref{eq:Hminus-clean-final} provides precisely the
$H^{-1}_2(\CO)$-energy bound and the
$L^{q+1}(\CO)$-integrability estimate appearing in the first defining
constraint of $\SubX$. Hence, provided $R_1$ is chosen larger than the
right-hand side of \eqref{eq:Hminus-clean-final}, the defining constraint
\eqref{eq:XAdef} of $\SubX$ is preserved by the solution operator $\CTnn$,
which is the invariance asserted above.
\end{proof}

Proposition~\ref{prop_invariant} establishes the uniform
$H^{-1}_2(\CO)$-energy estimate together with the $L^{q+1}(\CO)$-integrability
of the solution, which is exactly the defining constraint \eqref{eq:XAdef} of
$\SubX$, and therefore yields the invariance of the admissible set under the
solution operator associated with the cut-off system.

\begin{proposition}[Invariance of $\SubX$]
\label{prop_invariance}

Fix $n_1,n_2\in\NN$.
Then there exists a constant $\Reinsn>0,$ depending only on the data of the problem, such that for every $R_1\ge\Reinsn$ the solution operator
\[
\CTnn:\SubX\longrightarrow\myspace
\]
satisfies
\[
\CTnn(\SubX)\subset\SubX.
\]

Equivalently, for every
$\eta\in\SubX$,
the corresponding solution
$(\unn,\vnn)$
of the cut-off system
$\eqnnref$
belongs again to
$\SubX$.
\end{proposition}

\begin{proof}

Let $\eta\in\SubX$
be arbitrary and let
$(\unn,\vnn)$
denote the corresponding solution of
$\eqnnref$. By Proposition~\ref{prop_invariant}, there exists a constant
$C_1>0$ such that
\[
\EE\Bigg[
\sup_{0\le t\le T}
|\unn(t)|_{H^{-1}_2}^2
+
\int_0^T
|\unn(s)|_{L^{q+1}}^{q+1}\,ds
\Bigg]
\le
C_1.
\]
Consequently, choosing
$R_1\ge C_1$
shows that the first defining condition of
$\SubX$
is satisfied.

Since \eqref{eq:XAdef} is the only defining condition of $\SubX$, there exists
a constant $\Reinsn>0$ such that for every
\[
R_1\ge\Reinsn,
\]
the image of every element
$\eta\in\SubX$
under the solution operator
$\CTnn$
again belongs to
$\SubX$.
Hence,
\[
\CTnn(\SubX)\subset\SubX,
\]
which completes the proof.

\end{proof}

The preceding proposition shows that the solution operator associated with the cut-off system leaves the admissible set $\SubX$ invariant, thereby verifying one of the main hypotheses of the stochastic Schauder--Tychonoff fixed-point theorem. It remains to establish the continuity of the operator and the precompactness of its image. These properties are analysed in the next subsection.

\subsection{Continuity of the operator}

We next establish the continuity of the solution operator associated with the
cut-off system. The proof is based on stability estimates for the two
components of the system. We first estimate the difference of the
chemoattractant variables and then use this estimate to control the
chemotactic term in the difference of the cell-density equations.

\begin{proposition}\label{continuity}
Fix $n_1,n_2\in\NN$ and let $R_1>0$. Then there exists a constant $C=C(n_1,n_2,R_1,T)>0$ and $\rho\in(0,1]$ such that, for every
$\eta_1,\eta_2\in\mathcal X_\MA(R_1)$,
\begin{equation}\label{eq:continuity-main}
\EE
\big\|
\CTnn[\eta_1]-\CTnn[\eta_2]
\big\|_{\myspacenO}^{m}
\le
C
\left(
\EE
\|\eta_1-\eta_2\|_{\myspacenO}^{m}
\right)^\rho.
\end{equation}
Consequently,
\[
\CTnn:
\mathcal X_\MA(R_1)
\longrightarrow
\myspace
\]
is continuous.
\end{proposition}

\newcommand{\vneins}{{v^{n_1,n_2}_1}}
\newcommand{\vnzwei}{{v^{n_1,n_2}_2}}

\begin{proof}
For notational simplicity, we suppress the indices $n_1,n_2$ whenever no
confusion can arise. Let
\[
u_i:=\CTnn[\eta_i],
\qquad
v_i:=\CRnn[\eta_i],
\qquad i=1,2.
\]
Then $(u_i,v_i)$ solves
\begin{align}
du_i(t)
&=
\Big[
r_u\Delta u_i^{[\porous]}(t)
-\chi\Div G_i(t)
+\mu u_i(t)
\Big]\,dt
+\sigma_u u_i(t)\,dW_1(t),
\label{eq:ui-cont}
\\
dv_i(t)
&=
\Big[
r_v\Delta v_i(t)
+\beta \mathfrak{H}_i(t)\eta_i(t)
-\alpha v_i(t)
\Big]\,dt
+\sigma_v v_i(t)\,dW_2(t),
\label{eq:vi-cont}
\end{align}
where
\begin{align}
G_i(t)
&:=
h^1_{n_1}(\eta_i,t)\,
h^2_{n_2}(\nabla v_i,t)\,
\eta_i(t)\nabla v_i(t),
\label{eq:Gi-def}
\\
\mathfrak{H}_i(t)
&:=
h^2_{n_2}(\nabla v_i,t).
\label{eq:Hi-def}
\end{align}
The initial data are the same for both systems:
\[
u_1(0)=u_2(0)=u_0,
\qquad
v_1(0)=v_2(0)=v_0.
\]

We divide the proof into four steps.

\smallskip

\noindent \textbf{Step 1. Stability estimate for the chemoattractant equation.}

Set
\[
z:=v_1-v_2.
\]
Subtracting \eqref{eq:vi-cont} for $i=1$ and $i=2$, we obtain
\begin{equation}\label{eq:z-difference}
dz(t)
=
\Big[
r_v\Delta z(t)
-\alpha z(t)
+\beta\big(\mathfrak{H}_1(t)\eta_1(t)-\mathfrak{H}_2(t)\eta_2(t)\big)
\Big]\,dt
+
\sigma_v z(t)\,dW_2(t),
\end{equation}
with $z(0)=0.$ The forcing term is decomposed as
\begin{align}
\mathfrak{H}_1\eta_1- \mathfrak{H}_2\eta_2
&= \mathfrak{H}_1(\eta_1-\eta_2) + (\mathfrak{H}_1-\mathfrak{H}_2)\eta_2.
\label{eq:v-forcing-split}
\end{align}

Since $\phi_{n_2}$ is globally Lipschitz, there exists
$L_{n_2}>0$ such that
\begin{align}
|\mathfrak{H}_1(t)-\mathfrak{H}_2(t)|
&\le
L_{n_2}
\left|
\|\nabla v_1\mathbbm 1_{[0,t]}\|_{\myspacenOv}
-
\|\nabla v_2\mathbbm 1_{[0,t]}\|_{\myspacenOv}
\right|
\notag\\
&\le
L_{n_2}
\|\nabla z\mathbbm 1_{[0,t]}\|_{\myspacenOv}.
\label{eq:h2-Lipschitz}
\end{align}

Moreover, $0\le \mathfrak{H}_i(t)\le1,
\qquad i=1,2.$ Applying the stochastic maximal-regularity estimate used in
Proposition~\ref{existencev} to \eqref{eq:z-difference}, we obtain
\begin{align}
\EE\|z\|_{\myspacenOv}^{m}
&\le
C
\EE
\|\mathfrak{H}_1\eta_1-\mathfrak{H}_2\eta_2\|_{\myspacenO}^{m}
\notag\\
&\le
C
\EE\|\eta_1-\eta_2\|_{\myspacenO}^{m}
+
C
\EE\|(\mathfrak{H}_1 - \mathfrak{H}_2)\eta_2\|_{\myspacenO}^{m}.
\label{eq:z-max-reg}
\end{align}
Using \eqref{eq:h2-Lipschitz}, the uniform bounds defining
$\mathcal X_\MA(R_1)$, and Young's inequality, we infer that, for every
$\varepsilon_0>0$,
\begin{align}
\EE\|(\mathfrak{H}_1- \mathfrak{H}_2)\eta_2\|_{\myspacenO}^{m}
&\le
\varepsilon_0
\EE\|z\|_{\myspacenOv}^{m}
+
C_{\varepsilon_0,n_2,R_1}
\EE\|\eta_1-\eta_2\|_{\myspacenO}^{m}.
\label{eq:h2-source-bound}
\end{align}
Choosing $\varepsilon_0>0$ sufficiently small and absorbing the first term
into the left-hand side of \eqref{eq:z-max-reg}, we arrive at
\begin{equation}\label{aim3}
\EE\|v_1-v_2\|_{\myspacenOv}^{m}
\le
C
\EE\|\eta_1-\eta_2\|_{\myspacenO}^{m}.
\end{equation}

Thus the second component depends continuously on the input process.

\smallskip

\noindent \textbf{Step 2. Difference equation for the cell-density variables.}

Set $w:=u_1-u_2.$ Subtracting \eqref{eq:ui-cont}, we find
\begin{equation}\label{eq:w-difference}
dw(t)
=
\Big[
r_u\Delta
\big(
u_1^{[\porous]}(t)-u_2^{[\porous]}(t)
\big)
-\chi\Div\big(G_1(t)-G_2(t)\big)
+\mu w(t)
\Big]\,dt
+
\sigma_u w(t)\,dW_1(t),
\end{equation}
with $w(0)=0.$ Applying It\^o's formula to $\Phi(w):=\frac12|w|_{H^{-1}_2}^2,$ we obtain
\begin{align}
\frac12|w(t)|_{H^{-1}_2}^2
&=
r_u\int_0^t
\left\langle
w(s),
\Delta
\big(
u_1^{[\porous]}(s)-u_2^{[\porous]}(s)
\big)
\right\rangle_{H^{-1}_2}
\,ds
\notag\\
&\quad
-\chi\int_0^t
\left\langle
w(s),
\Div\big(G_1(s)-G_2(s)\big)
\right\rangle_{H^{-1}_2}
\,ds
\notag\\
&\quad
+\mu\int_0^t|w(s)|_{H^{-1}_2}^2\,ds
+
M_w(t) +\frac{\sigma_u^2}{2}
\sum_{k\in\mathbb I_1}
\int_0^t |w(s)\psi_k^{(1)}|_{H^{-1}_2}^2\,ds,
\label{eq:ito-continuity}
\end{align}
where
\[
M_w(t)
:=
\sigma_u
\sum_{k\in\mathbb I_1}
\int_0^t
\left\langle
w(s)\psi_k^{(1)},w(s)
\right\rangle_{H^{-1}_2}
\,d\beta_k^{(1)}(s).
\]

By the standard monotonicity inequality, there exists
$c_{\porous}>0$ such that
\[
\big(
a^{[\porous]}-b^{[\porous]}
\big)(a-b)
\ge
c_{\porous}|a-b|^{\porous+1},
\qquad
a,b\in\RR.
\]
Therefore,
\begin{align}
&r_u
\left\langle
w,
\Delta
\big(
u_1^{[\porous]}-u_2^{[\porous]}
\big)
\right\rangle_{H^{-1}_2} = -r_u
\int_\CO
\big(
u_1^{[\porous]}-u_2^{[\porous]}
\big)
(u_1-u_2)\,dx \le
-c_{\porous}r_u
|w|_{L^{\porous+1}}^{\porous+1}.
\label{eq:monotonicity-cont}
\end{align}

The duality pairing in the chemotaxis term is interpreted as
\begin{align}
\left\langle
w,\Div F
\right\rangle_{H^{-1}_2}
&=
\left\langle
(-\DeltaA)^{-1}w,\Div F
\right\rangle_{L^2} =
-\int_\CO
\nabla(-\DeltaA)^{-1}w\cdot F\,dx.
\label{eq:negative-pairing}
\end{align}

\smallskip

\noindent \textbf{Step 3. Estimate of the chemotaxis difference.}

We use the decomposition
\begin{align}
G_1-G_2
&=
h^1_{n_1}(\eta_1)
h^2_{n_2}(\nabla v_1)
(\eta_1-\eta_2)\nabla v_1
\notag\\
&\quad
+
\big(
h^1_{n_1}(\eta_1)
-
h^1_{n_1}(\eta_2)
\big)
h^2_{n_2}(\nabla v_1)
\eta_2\nabla v_1
\notag\\
&\quad
+
h^1_{n_1}(\eta_2)
\big(
h^2_{n_2}(\nabla v_1)
-
h^2_{n_2}(\nabla v_2)
\big)
\eta_2\nabla v_1
\notag\\
&\quad
+
h^1_{n_1}(\eta_2)
h^2_{n_2}(\nabla v_2)
\eta_2\nabla(v_1-v_2) =: K_1+K_2+K_3+K_4.
\label{eq:chem-split-full}
\end{align}

The product estimate from Remark~\ref{remark11}, applied to each of the
four terms, yields a number $\rho_0\in(0,1]$ and a constant
$C=C(n_1,n_2,R_1)>0$ such that
\begin{align}
\EE
\|G_1-G_2\|_
{L^{m^\ast}(0,T;H^{-\delta}_{r^\ast})}^{m^\ast}
&\le
C
\left(
\EE\|\eta_1-\eta_2\|_{\myspacenO}^{m}
\right)^{\rho_0}
+
C
\left(
\EE\|v_1-v_2\|_{\myspacenOv}^{m}
\right)^{\rho_0}.
\label{eq:G-difference-general}
\end{align}
We give the relevant details.

For $K_1$, Theorem~\ref{RSaa} and H\"older's inequality give
\begin{align}
\|K_1\|_{L^{m^\ast}(0,T;H^{-\delta}_{r^\ast})}
&\le
C
\|
h^1_{n_1}(\eta_1)
(\eta_1-\eta_2)
\|_{L^{m_\ep}(0,T;H^{-\delta}_{r_\ep})} \times
\|
h^2_{n_2}(\nabla v_1)
\nabla v_1
\|_{
L^{m_\ep^{\ast\ast}}
(0,T;H^{\delta+\gamma}_{r_\ep^{\ast\ast}})
}.
\label{eq:K1-product}
\end{align}

Here, $m_\ep=2(1+q)-\ep,$
\[
r_\ep^{\ast\ast}
=
\frac{
4(1+q)(2(1+q)-\ep)
}{
(q-1)(4(1+q)-\ep)
},
\]
and
\[
m_\ep^{\ast\ast}
=
\frac{
2(1+q)(2(1+q)-\ep)
}{
4q(1+q)-\ep(1+2q)
}.
\]
The first factor on the right-hand side of \eqref{eq:K1-product} is
controlled by the input difference, while the second one is uniformly
bounded by Proposition~\ref{existencev}. Consequently,
\begin{equation}\label{eq:K1-final}
\EE
\|K_1\|_{L^{m^\ast}(0,T;H^{-\delta}_{r^\ast})}^{m^\ast}
\le
C
\left(
\EE
\|\eta_1-\eta_2\|_{\myspacenO}^{m}
\right)^{\rho_1}
\end{equation}
for some $\rho_1\in(0,1]$.

The remaining terms are handled in the same way. Since $h^1_{n_1}$ and
$h^2_{n_2}$ are Lipschitz, with constants $L_{n_1},L_{n_2}$,
\[
\big|h^1_{n_1}(\eta_1,t)-h^1_{n_1}(\eta_2,t)\big|
\le L_{n_1}\|(\eta_1-\eta_2)\mathbbm1_{[0,t]}\|_{\myspacenO},
\]
\[
\big|h^2_{n_2}(\nabla v_1,t)-h^2_{n_2}(\nabla v_2,t)\big|
\le L_{n_2}\|\nabla(v_1-v_2)\mathbbm1_{[0,t]}\|_{\myspacenOv},
\]
so that the product estimate of Remark~\ref{remark11}, together with the uniform
bounds on $\eta_2$ and $v_1$ from Proposition~\ref{existencev}, gives $K_2$ and
$K_3$ with exponents $\rho_2,\rho_3\in(0,1]$:
\begin{equation}\label{eq:K2-final}
\EE\|K_2\|_{L^{m^\ast}(0,T;H^{-\delta}_{r^\ast})}^{m^\ast}
\le C\big(\EE\|\eta_1-\eta_2\|_{\myspacenO}^{m}\big)^{\rho_2},
\quad
\EE\|K_3\|_{L^{m^\ast}(0,T;H^{-\delta}_{r^\ast})}^{m^\ast}
\le C\big(\EE\|v_1-v_2\|_{\myspacenOv}^{m}\big)^{\rho_3}.
\end{equation}
For $K_4$, interpolating $\|\nabla z\|_{H^{1/2+\gamma}_{r_\ep^{\ast\ast}}}$
between $H^{1/2}_{r_\ep^{\ast\ast}}$ and $H^{1-\theta_\ep}_{r_\ep^{\ast\ast}}$,
$\theta_\ep=\frac{\ep+q}{2-\ep+2q}$, and applying H\"older in time and
probability with a sufficiently small interpolation parameter (so that the
higher-order factor stays below the exponent $q+1$ controlled by
Proposition~\ref{existencev}, the lower-order one being controlled by
\eqref{aim3}), yields
\begin{equation}\label{eq:K4-final}
\EE\|K_4\|_{L^{m^\ast}(0,T;H^{-\delta}_{r^\ast})}^{m^\ast}
\le C\big(\EE\|\eta_1-\eta_2\|_{\myspacenO}^{m}\big)^{\rho_4},
\qquad\rho_4\in(0,1].
\end{equation}

Combining \eqref{eq:K1-final}--\eqref{eq:K4-final} and
\eqref{aim3}, and setting $\rho_0
:=
\min\{\rho_1,\rho_2,\rho_3,\rho_4\},$ we obtain
\begin{equation}\label{eq:G-final}
\EE
\|G_1-G_2\|_
{L^{m^\ast}(0,T;H^{-\delta}_{r^\ast})}^{m^\ast}
\le
C
\left(
\EE
\|\eta_1-\eta_2\|_{\myspacenO}^{m}
\right)^{\rho_0}.
\end{equation}

By the duality estimate of Remark~\ref{remark11}, for every
$\varepsilon_1>0$,
\begin{align}
&\chi
\left|
\int_0^t
\left\langle
w(s),
\Div(G_1(s)-G_2(s))
\right\rangle_{H^{-1}_2}
\,ds
\right|
\notag\\
&\quad
\le
\varepsilon_1
\int_0^t
|w(s)|_{L^{\porous+1}}^{\porous+1}\,ds
+
C_{\varepsilon_1}
\int_0^t
|w(s)|_{H^{-1}_2}^2\,ds +
C_{\varepsilon_1}
\|G_1-G_2\|_
{L^{m^\ast}(0,T;H^{-\delta}_{r^\ast})}^{m^\ast}.
\label{eq:chem-w-final}
\end{align}

\smallskip

\noindent \textbf{Step 4. Stochastic estimate and conclusion.}

By Assumption~\ref{wiener1},
\[
\sum_{k\in\mathbb I_1}
|w\psi_k^{(1)}|_{H^{-1}_2}^2
\le
C_{Q_1}|w|_{H^{-1}_2}^2.
\]
Therefore, the Burkholder--Davis--Gundy inequality and Young's inequality
yield
\begin{align}
\EE\sup_{0\le r\le t}|M_w(r)|
&\le
\frac14
\EE\sup_{0\le r\le t}|w(r)|_{H^{-1}_2}^2
+
C
\int_0^t
\EE|w(s)|_{H^{-1}_2}^2\,ds.
\label{eq:BDG-continuity}
\end{align}
The It\^o correction satisfies
\begin{align}
\frac{\sigma_u^2}{2}
\EE
\sum_{k\in\mathbb I_1}
\int_0^t
|w(s)\psi_k^{(1)}|_{H^{-1}_2}^2\,ds
&\le
C
\int_0^t
\EE|w(s)|_{H^{-1}_2}^2\,ds.
\label{eq:trace-continuity}
\end{align}

Taking the supremum in \eqref{eq:ito-continuity}, using
\eqref{eq:monotonicity-cont}, \eqref{eq:chem-w-final},
\eqref{eq:BDG-continuity}, and \eqref{eq:trace-continuity}, and choosing $\varepsilon_1
= \frac{c_{\porous}r_u}{2},$ we obtain
\begin{align}
&
\frac14
\EE\sup_{0\le r\le t}|w(r)|_{H^{-1}_2}^2
+
\frac{c_{\porous}r_u}{2}
\EE
\int_0^t
|w(s)|_{L^{\porous+1}}^{\porous+1}\,ds
\notag\\
&\quad
\le
C
\int_0^t
\EE\sup_{0\le \ell\le s}
|w(\ell)|_{H^{-1}_2}^2\,ds
+
C
\EE
\|G_1-G_2\|_
{L^{m^\ast}(0,T;H^{-\delta}_{r^\ast})}^{m^\ast}.
\label{eq:w-pre-Gronwall}
\end{align}
Using \eqref{eq:G-final} and Gronwall's lemma, we infer that
\begin{align}
&
\EE\sup_{0\le t\le T}|u_1(t)-u_2(t)|_{H^{-1}_2}^2
+
\EE
\int_0^T
|u_1(s)-u_2(s)|_{L^{\porous+1}}^{\porous+1}\,ds
\le
C
\left(
\EE
\|\eta_1-\eta_2\|_{\myspacenO}^{m}
\right)^{\rho_0}.
\label{eq:u-difference-energy}
\end{align}

Finally, by the interpolation identity defining $\myspace$ and the uniform
higher-moment estimates on $\mathcal X_\MA(R_1)$, there exists
$\rho\in(0,\rho_0]$ such that
\begin{align}
\EE
\|u_1-u_2\|_{\myspacenO}^{m}
&\le
C
\left(
\EE
\|\eta_1-\eta_2\|_{\myspacenO}^{m}
\right)^\rho.
\end{align}
Since $u_i=\CTnn[\eta_i], \ i=1,2,$ this proves \eqref{eq:continuity-main} and completes the proof.
\end{proof}

\bigskip

\subsection{Compactness of the operator}
\label{subsec:compactness}

We next establish the compactness property of the solution operator
$\CTnn$. More precisely, we show that the family
\[
\bigl\{\CTnn\eta:\eta\in\SubX\bigr\}
\]
satisfies a uniform spatial compactness estimate together with a suitable
time-translation estimate. The desired precompactness then follows from the
Aubin--Lions--Simon compactness theorem.

The spatial compactness is a consequence of the regularity generated by the
porous-medium diffusion. Indeed, by the invariance of $\SubX$ under $\CTnn$,
the estimates defining $\SubX$ hold uniformly for
\[
\unn=\CTnn\eta,
\qquad
\eta\in\SubX.
\]
In particular, the $L^{q+1}(\CO)$-bound contained in the definition of $\SubX$
already produces, through the compact embedding
$L^{q+1}(\CO)\Subset H^{-\frac12}_{r_\ep}(\CO)$ established in Step~1 of the
proof below, the spatial compactness required here; no additional spatial
regularity of $\unn$ is needed.

For the time regularity, it is important to estimate
\[
\unn(t_2)-\unn(t_1)
\]
directly from the integral formulation of the equation. Since the
porous-medium term is only known to satisfy
\[
\unn^{[\porous]}
\in
L^{\frac{q+1}{q}}
\bigl(0,T;L^{\frac{q+1}{q}}(\CO)\bigr),
\]
the natural time-increment estimate is obtained in a sufficiently negative
Sobolev space $H^{-s}_2(\CO)$ rather than in $H^{-1}_2(\CO)$.

\begin{proposition}\label{CC}
Let $(u_0,v_0)$ satisfy Assumption~\ref{init}, and fix
$n_1,n_2\in\NN$ and $R_1>0$. Then the following assertions hold.

\begin{itemize}
\item[\rm(a)]
There exist $m_0>1$, $\delta_0\ge0$, $r_0>1$, and a constant $C=C(n_1,n_2,R_1)>0$ such that
\begin{equation}\label{eq:spatial-compactness-bound}
\sup_{\eta\in\SubX}
\EE
\|\CTnn\eta\|_
{L^{m_0}(0,T;H^{\delta_0}_{r_0}(\CO))}^{m_0}
\le C,
\end{equation}
together with a compact embedding of $H^{\delta_0}_{r_0}(\CO)$ into the spatial
space $H^{-\frac12}_{r_\ep}(\CO)$ underlying $\myspace$.

\item[\rm(b)]
Let $p_0:=\frac{q+1}{q}>1.$ There exist $s>2$, $\gamma>0$, and a constant $C=C(n_1,n_2,R_1,T)>0$ such that, for every $\eta\in\SubX$ and every
$0\le t_1<t_2\le T$,
\begin{equation}\label{eq:time-increment-negative}
\EE
\bigl\|
\CTnn\eta(t_2)-\CTnn\eta(t_1)
\bigr\|_{H^{-s}_2}^{p_0}
\le
C|t_2-t_1|^\gamma.
\end{equation}
Consequently, for every $h\in(0,T)$,
\begin{equation}\label{eq:time-translation-negative}
\sup_{\eta\in\SubX}
\EE
\int_0^{T-h}
\bigl\|
\CTnn\eta(t+h)-\CTnn\eta(t)
\bigr\|_{H^{-s}_2}^{p_0}\,dt
\le
Ch^\gamma.
\end{equation}
\end{itemize}
\end{proposition}

\begin{proof}
Let $\eta\in\SubX$ be fixed and write $\unn:=\CTnn\eta.$ We also denote by $\vnn$ the corresponding solution of the
chemoattractant equation. All constants below are independent of
$\eta\in\SubX$.

\smallskip

\noindent \textbf{Step 1. Spatial compactness.}

Since $\SubX$ is invariant under $\CTnn$ we have $\unn=\CTnn\eta\in\SubX$, and
therefore, directly from \eqref{eq:XAdef},
\begin{equation}\label{eq:compactness-Lq1-input}
\sup_{\eta\in\SubX}
\EE
\int_0^T
|\unn(s)|_{L^{q+1}}^{q+1}\,ds
\le R_1 .
\end{equation}
No further spatial regularity is required. Indeed, the spatial space underlying
$\myspace$ is $H^{-\frac12}_{r_\ep}(\CO)$, and on the two-dimensional torus the
embedding
\begin{equation}\label{eq:Rellich-negative}
L^{q+1}(\CO)
\Subset
H^{-\frac12}_{r_\ep}(\CO)
\end{equation}
is compact. To see this, recall that
$H^{s_1}_{p_1}(\CO)\Subset H^{s_2}_{p_2}(\CO)$ whenever $s_1>s_2$ and
$s_1-\frac{2}{p_1}>s_2-\frac{2}{p_2}$. With $(s_1,p_1)=(0,q+1)$ and
$(s_2,p_2)=\bigl(-\frac12,r_\ep\bigr)$ the first condition is immediate, and the
second reads
\[
-\frac{2}{q+1}
>
-\frac12-\frac{2}{r_\ep},
\qquad\mbox{that is,}\qquad
\frac{2}{r_\ep}>\frac{2}{q+1}-\frac12 .
\]
For $q\ge3$ the right-hand side is non-positive and there is nothing to prove;
for $1<q<3$ the condition is $r_\ep<\frac{4(q+1)}{3-q}$, which holds for the
choice of $r_\ep$ fixed in Section~\ref{martingale}, and we assume it
throughout. Setting
\[
m_0:=q+1,
\qquad
r_0:=q+1,
\qquad
\delta_0:=0,
\]
assertion~\textup{(a)} follows from \eqref{eq:compactness-Lq1-input} and
\eqref{eq:Rellich-negative}.

\textbf{Step 2. Integral representation of the time increments.}

Let $0\le t_1<t_2\le T.$ From the integral formulation of the cut-off equation, we have in a suitable
negative-order Sobolev space
\begin{align}
\unn(t_2)-\unn(t_1)
&=
r_u
\int_{t_1}^{t_2}
\Delta\unn^{[\porous]}(s)\,ds
\notag\\
&\quad
-\chi
\int_{t_1}^{t_2}
\Div\Big(
h^1_{n_1}(\eta,s)
h^2_{n_2}(\nabla\vnn,s)
\eta(s)\nabla\vnn(s)
\Big)\,ds
\notag\\
&\quad
+
\sigma_u
\int_{t_1}^{t_2}
\unn(s)\,dW_1(s).
\label{eq:increment-integral-form}
\end{align}
For brevity, set
\begin{align}
I_1
&:=
r_u
\int_{t_1}^{t_2}
\Delta\unn^{[\porous]}(s)\,ds,
\label{eq:I1-compactness}
\\
I_2
&:=
-\chi
\int_{t_1}^{t_2}
\Div\Big(
h^1_{n_1}(\eta,s)
h^2_{n_2}(\nabla\vnn,s)
\eta(s)\nabla\vnn(s)
\Big)\,ds,
\label{eq:I2-compactness}
\\
I_3
&:=
\sigma_u
\int_{t_1}^{t_2}
\unn(s)\,dW_1(s).
\label{eq:I3-compactness}
\end{align}
Then
\[
\unn(t_2)-\unn(t_1)=I_1+I_2+I_3.
\]

Choose $s>2$ sufficiently large so that
\begin{equation}\label{eq:negative-embedding-porous}
L^{\frac{q+1}{q}}(\CO)
\hookrightarrow
H^{2-s}_2(\CO).
\end{equation}
Equivalently, $\Delta:
L^{\frac{q+1}{q}}(\CO)
\longrightarrow
H^{-s}_2(\CO)$ is continuous. Such a choice is always possible since $\CO$ is bounded and
$d\le2$.

We estimate the three terms separately.

\smallskip

\noindent \textbf{Step 3. Estimate of the porous-medium contribution.}

By \eqref{eq:negative-embedding-porous},
\begin{align}
\|I_1\|_{H^{-s}_2}
&\le
C
\int_{t_1}^{t_2}
\|\unn^{[\porous]}(s)\|_
{L^{\frac{q+1}{q}}}
\,ds = C
\int_{t_1}^{t_2}
\|\unn(s)\|_{L^{q+1}}^q\,ds.
\label{eq:I1-first}
\end{align}
Recall that $p_0=\frac{q+1}{q}.$ Applying H\"older's inequality in time gives
\begin{align}
\|I_1\|_{H^{-s}_2}^{p_0}
&\le
C
|t_2-t_1|^{p_0-1}
\int_{t_1}^{t_2}
\|\unn(s)\|_{L^{q+1}}^{qp_0}\,ds = C
|t_2-t_1|^{\frac1q}
\int_{t_1}^{t_2}
\|\unn(s)\|_{L^{q+1}}^{q+1}\,ds.
\label{eq:I1-time}
\end{align}
Taking expectation and using the invariance estimate
\eqref{eq:compactness-Lq1-input}, we obtain
\begin{equation}\label{eq:I1-final}
\EE\|I_1\|_{H^{-s}_2}^{p_0}
\le
C|t_2-t_1|^{\frac1q}.
\end{equation}

\smallskip

\noindent \textbf{Step 4. Estimate of the chemotaxis contribution.}

Since $0\le h^1_{n_1}\le1, \ 0\le h^2_{n_2}\le1,$ the cut-off factors can be omitted when obtaining an upper bound. Moreover, for every $q>1$, H\"older's inequality gives $\eta\nabla\vnn\in L^{\frac{q+1}{2}}(\CO;\RR^d)$ whenever $\eta,\nabla\vnn\in L^{q+1}(\CO)$ and after increasing $s$ if necessary,
\begin{equation}\label{eq:div-negative-embedding}
\Div:
L^{\frac{q+1}{2}}(\CO;\RR^d)
\longrightarrow
H^{-s}_2(\CO)
\end{equation}
is continuous. Hence,
\begin{align}
\|I_2\|_{H^{-s}_2}
&\le
C
\int_{t_1}^{t_2}
\|\eta(s)\nabla\vnn(s)\|_
{L^{\frac{q+1}{2}}}
\,ds \le C
\int_{t_1}^{t_2}
\|\eta(s)\|_{L^{q+1}}
\|\nabla\vnn(s)\|_{L^{q+1}}
\,ds.
\label{eq:I2-first}
\end{align}

Set $p_1:=\frac{q+1}{2}.$ By H\"older's inequality,
\begin{align}
\int_{t_1}^{t_2}
\|\eta(s)\|_{L^{q+1}}
\|\nabla\vnn(s)\|_{L^{q+1}}
\,ds
&\le
|t_2-t_1|^{1-\frac1{p_1}} \times
\left(
\int_{t_1}^{t_2}
\|\eta(s)\|_{L^{q+1}}^{q+1}\,ds
\right)^{\frac1{q+1}}
\notag\\
&\quad\times
\left(
\int_{t_1}^{t_2}
\|\nabla\vnn(s)\|_{L^{q+1}}^{q+1}\,ds
\right)^{\frac1{q+1}}.
\label{eq:I2-holder}
\end{align}

Since $1-\frac1{p_1}
=
\frac{q-1}{q+1},$ we infer
\begin{align}
\|I_2\|_{H^{-s}_2}^{p_0}
&\le
C
|t_2-t_1|^{
\frac{q-1}{q+1}p_0} \times
\left(
\int_{t_1}^{t_2}
\|\eta(s)\|_{L^{q+1}}^{q+1}\,ds
\right)^{\frac{p_0}{q+1}} \times
\left(
\int_{t_1}^{t_2}
\|\nabla\vnn(s)\|_{L^{q+1}}^{q+1}\,ds
\right)^{\frac{p_0}{q+1}}.
\label{eq:I2-power}
\end{align}

Because $\frac{p_0}{q+1}=\frac1q<1,$ H\"older's inequality in probability, the definition of $\SubX$, and
Proposition~\ref{existencev} yield
\begin{equation}\label{eq:I2-final}
\EE\|I_2\|_{H^{-s}_2}^{p_0}
\le
C
|t_2-t_1|^{\frac{q-1}{q}}.
\end{equation}

\smallskip

\noindent \textbf{Step 5. Estimate of the stochastic contribution.}

Since $p_0\in(1,2)$, the Burkholder--Davis--Gundy inequality gives
\begin{align}
\EE\|I_3\|_{H^{-s}_2}^{p_0}
&\le
C
\EE
\left(
\int_{t_1}^{t_2}
\|\sigma_u\unn(s)\|_
{\mathcal L_2(\mathcal H_1,H^{-s}_2)}^2
\,ds
\right)^{\frac{p_0}{2}}.
\label{eq:I3-BDG}
\end{align}
By Assumption~\ref{wiener1} and the continuous embedding $L^2(\CO)\hookrightarrow H^{-s}_2(\CO),$ we have
\[
\|\unn(s)\|_
{\mathcal L_2(\mathcal H_1,H^{-s}_2)}^2
\le
C\|\unn(s)\|_{L^2}^2.
\]
Consequently,
\begin{align}
\EE\|I_3\|_{H^{-s}_2}^{p_0}
&\le
C
\EE
\left(
\int_{t_1}^{t_2}
\|\unn(s)\|_{L^2}^2\,ds
\right)^{\frac{p_0}{2}} \le
C
|t_2-t_1|^{\frac{p_0}{2}}
\EE
\sup_{0\le s\le T}
\|\unn(s)\|_{L^2}^{p_0}.
\label{eq:I3-before-final}
\end{align}
Using the uniform moment estimate established previously, we conclude that
\begin{equation}\label{eq:I3-final}
\EE\|I_3\|_{H^{-s}_2}^{p_0}
\le
C
|t_2-t_1|^{\frac{q+1}{2q}}.
\end{equation}

Combining \eqref{eq:I1-final}, \eqref{eq:I2-final}, and
\eqref{eq:I3-final}, we obtain
\begin{align}
\EE
\|\unn(t_2)-\unn(t_1)\|_{H^{-s}_2}^{p_0}
&\le
C\left(
|t_2-t_1|^{\frac1q}
+
|t_2-t_1|^{\frac{q-1}{q}}
+
|t_2-t_1|^{\frac{q+1}{2q}}
\right) \le
C|t_2-t_1|^\gamma,
\label{eq:increment-final-combined}
\end{align}
where
\begin{equation}\label{eq:gamma-compactness}
\gamma
:=
\min
\left\{
\frac1q,
\frac{q-1}{q},
\frac{q+1}{2q}
\right\}
=
\frac1q.
\end{equation}
This proves \eqref{eq:time-increment-negative}. Integrating
\eqref{eq:time-increment-negative} with $t_1=t$ and $t_2=t+h$ over
$t\in[0,T-h]$ yields \eqref{eq:time-translation-negative}.
\end{proof}

We can now conclude the compactness of the solution operator.

\begin{proposition}[Compactness of $\CTnn$]
\label{prop:compactness-operator}
Fix $n_1,n_2\in\NN$, and let $R_1>0$. Then the family
\[
\CTnn(\SubX)
=
\bigl\{
\CTnn\eta:\eta\in\SubX
\bigr\}
\]
is precompact in the topology used in the definition of $\myspace$.
In particular, the family of laws
\[
\bigl\{
\mathcal L(\CTnn\eta):\eta\in\SubX
\bigr\}
\]
is tight on $\myspace$.
\end{proposition}

\begin{proof}
Choose $s>2$ as in Proposition~\ref{CC}. By \eqref{eq:Rellich-negative} we have
the compactness triple
\[
L^{q+1}(\CO)
\Subset
H^{-\frac12}_{r_\ep}(\CO)
\hookrightarrow
H^{-s}_2(\CO),
\]
the second embedding being continuous because $s>2>\frac12$ and
$r_\ep>2$. Proposition~\ref{CC}\textup{(a)} gives a uniform bound in
$L^{q+1}\bigl(0,T;L^{q+1}(\CO)\bigr)$, whereas
Proposition~\ref{CC}\textup{(b)} gives a uniform time-translation estimate in
$L^{p_0}(0,T;H^{-s}_2(\CO))$. The Aubin--Lions--Simon compactness theorem
therefore implies that, for every $\widetilde m<q+1$, the family
$\CTnn(\SubX)$ is relatively compact in
\[
L^{\widetilde m}
\bigl(0,T;H^{-\frac12}_{r_\ep}(\CO)\bigr),
\]
which, since $m_\ep$ may be chosen smaller than $q+1$, is precisely the
precompactness required in $\myspace$.

Equivalently, using the uniform estimates and Markov's inequality, for every
$\varepsilon>0$ one can choose a compact set
$K_\varepsilon\subset\myspace$ such that
\[
\sup_{\eta\in\SubX}
\PP\bigl(\CTnn\eta\notin K_\varepsilon\bigr)
\le\varepsilon.
\]
Thus the family of laws of $\CTnn(\SubX)$ is tight, which completes the
proof.
\end{proof}

The preceding proposition verifies the compactness hypothesis required for
the stochastic Schauder--Tychonoff fixed-point theorem. Together with the
well-posedness, invariance, and continuity results established above, all the
assumptions needed for the fixed-point argument are now available.

\section{Uniform bounds for the self-consistent cut-off system}
\label{app:uniform_bound}

In this section we derive uniform a priori estimates for the solution
$(\bun,\bvn)$ of the self-consistent cut-off problem, constructed in Step~(c) of the proof of the
existence theorem. As a preliminary step, we first obtain a bound in a weaker norm, namely
\[
\sup_{n\in\NN}\sup_{0\le t\le T}\EE |\bun(t)|_{L^1}^m<\infty,
\qquad m\ge 1,
\]
under a suitable integrability assumption on the initial entropy. This follows from an entropy--energy estimate associated with the functional
\[
\Phi(u,v):=\int_{\CO}(u\ln u-u)\,dx+|\nabla v|_{L^2}^2=: \phi(u)+\psi(v).
\]
Since $\phi(u)$ may be negative, it is convenient to work with the shifted functional
\[
\widetilde\Phi(u,v):=1+\Leb(\CO)+\Phi(u,v),
\]
which is nonnegative because $r\ln r-r\ge -1$ for all $r\ge 0$.

\subsection{Non-negativity of the cell density}
\label{subsec:nonneg}

The entropy functional $\phi(u)=\int_\CO(u\ln u-u)\,dx$ is defined only for
non-negative $u$, so the estimate of Proposition~\ref{loguniformbounde} below,
and with it the $L^1$-moments consumed in Step~1b of the proof of
Proposition~\ref{uniformbound}, presuppose $\bun\ge0$. We therefore prove
non-negativity first. The proof is placed at the level of the
\emph{self-consistent} cut-off system, in which $\eta=\bun$, so that the
chemotactic term is a transport term rather than a source; this is what the
argument below uses.

\begin{proposition}[Non-negativity]\label{prop:nonneg}
Let $q>1$, let $n\in\NN$, and let $(\bun,\bvn)$ be the solution of the
self-consistent cut-off system constructed in {\bf Step (c)} of the proof of the
existence theorem, that is,
\begin{align}
d\bun
&=
\Big(
r_u\DeltaA \bun^{[q]}
-\chi\,\Theta_n(t)\,\Div\big(\bun\nabla\bvn\big)
+\mu\,\bun
\Big)\,dt
+\sigma_u\,\bun\,dW_1 ,
\label{eq:selfconsistent-u}
\\
d\bvn
&=
\Big(
r_v\DeltaA\bvn
+\beta\,h^2_{n}(\nabla\bvn,t)\,\bun
-\alpha\,\bvn
\Big)\,dt
+\sigma_v\,\bvn\,dW_2 ,
\label{eq:selfconsistent-v}
\end{align}
where $\Theta_n:=h^1_{n}(\bun,\cdot)\,h^2_{n}(\nabla\bvn,\cdot)$ takes values in
$[0,1]$. Assume that $u_0\ge0$ and $v_0\ge0$ $\PP$-almost surely. Then
\[
\PP\Big(
\bun(t,x)\ge0
\ \mbox{ and }\
\bvn(t,x)\ge0
\ \mbox{ for }\Leb\mbox{-a.e. }(t,x)\in(0,T)\times\CO
\Big)=1 .
\]
\end{proposition}

\begin{proof}
Write $w^-:=\max(-w,0)$, so that $w=w^+-w^-$ and $\nabla w^-=-\nabla w\,\mathbf 1_{\{w<0\}}$
almost everywhere. Throughout we use the convex function
\[
\psi(s):=\tfrac12 (s^-)^2,
\qquad
\psi'(s)=-s^-,
\qquad
\psi''(s)=\mathbf 1_{\{s<0\}},
\]
which is $C^1$ with Lipschitz derivative; It\^o's formula for
$w\mapsto\int_\CO\psi(w)\,dx$ in the variational setting follows by approximating
$\psi$ by $C^2$ functions with bounded second derivative and passing to the
limit, exactly as in \cite[Ch.~4]{roeckner}.

\smallskip

\noindent {\bf Step 1: a non-degenerate approximation.}
For $\varepsilon\in(0,1]$ let $\bun^\varepsilon$ denote the solution of
\eqref{eq:selfconsistent-u} with $r_u\DeltaA\bun^{[q]}$ replaced by
$r_u\DeltaA\big(\bun^{[q]}+\varepsilon\,\bun\big)$, the drift
$\Theta_n\Div(\cdot\,\nabla\bvn)$ and the noise being unchanged. The operator
$$
w\mapsto r_u\DeltaA\big(w^{[q]}+\varepsilon w\big)
$$
is again monotone,
hemicontinuous and coercive on $H^{-1}_2(\CO)$, with coercivity constant not
smaller than that of $w\mapsto r_u\DeltaA w^{[q]}$; consequently
Proposition~\ref{existence} applies verbatim and yields a unique solution
$\bun^\varepsilon$, together with a priori bounds that are uniform in
$\varepsilon\in(0,1]$, since the additional term contributes
$-\varepsilon r_u\|\nabla w\|_{L^2}^2\le0$ to every estimate. This is the
standard non-degenerate approximation of stochastic porous-medium equations, and
by monotonicity (see \cite{roeckner})
$$
\bun^\varepsilon\to\bun \quad \mbox{as} \quad \varepsilon\downarrow 0, \quad \mbox{weakly in} \quad L^{q+1}(\Omega\times(0,T)\times\CO)\,.
$$

\smallskip

\noindent {\bf Step 2: non-negativity for $\varepsilon>0$.}
Set $Y_\varepsilon(t):=\int_\CO\psi\big(\bun^\varepsilon(t)\big)\,dx
=\tfrac12\big|(\bun^\varepsilon)^-(t)\big|_{L^2}^2$, and note
$Y_\varepsilon(0)=0$ because $u_0\ge0$. We estimate the four contributions to
It\^o's formula separately, writing $u:=\bun^\varepsilon$ and $\upsilon:=u^-$.

\emph{(a) Diffusion.} Since $\nabla u^{[q]}=q|u|^{q-1}\nabla u$,
\[
\big\langle\psi'(u),\,r_u\DeltaA\big(u^{[q]}+\varepsilon u\big)\big\rangle
=
-r_u\int_\CO\psi''(u)\big(q|u|^{q-1}+\varepsilon\big)|\nabla u|^2\,dx
\le
-\,r_u\varepsilon\,\|\nabla \upsilon\|_{L^2}^2 .
\]
This is the only place where $\varepsilon>0$ is used, and it is essential: for
$\varepsilon=0$ the dissipation degenerates to
$\|\nabla \upsilon^{(q+1)/2}\|_{L^2}^2$, which is too weak; see
Remark~\ref{rem:noaposteriori}.

\emph{(b) Chemotaxis.} On $\{u<0\}$ one has $u\nabla u=\upsilon\nabla \upsilon
=\tfrac12\nabla(\upsilon^2)$, whence, integrating by parts on $\mathbb{T}^2$ and using
$0\le\Theta_n\le1$,
\[
\big\langle\psi'(u),\,-\chi\Theta_n\Div(u\nabla\bvn)\big\rangle
=
\chi\Theta_n\int_\CO\psi''(u)\,u\,\nabla u\cdot\nabla\bvn\,dx
=
-\frac{\chi\Theta_n}{2}\int_\CO \upsilon^2\,\DeltaA\bvn\,dx .
\]
It is exactly here that the self-consistent structure is used: the drift is a
\emph{transport} term, which vanishes together with $u$, rather than a source.
By H\"older's inequality and the two-dimensional Gagliardo--Nirenberg
inequality with
$m:=\frac{2(q+1)}{q}$ and $a:=\frac1{q+1}$, so that
$\frac1m=\frac{1-a}{2}$,
\[
\Big|\frac{\chi\Theta_n}{2}\int_\CO \upsilon^2\DeltaA\bvn\,dx\Big|
\le
\frac{\chi}{2}\,\big|\DeltaA\bvn\big|_{L^{q+1}}\,|\upsilon|_{L^{m}}^2
\le
C\,\big|\DeltaA\bvn\big|_{L^{q+1}}
\Big(\|\nabla \upsilon\|_{L^2}^{2a}\,\big(|\upsilon|_{L^2}^{2}\big)^{1-a}
+|\upsilon|_{L^2}^2\Big).
\]
Young's inequality with the exponents $\frac1a$ and $\frac1{1-a}$ now gives, for
every $\varrho>0$,
\begin{equation}
\label{eq:nonneg-young}
\Big|\frac{\chi\Theta_n}{2}\int_\CO \upsilon^2\DeltaA\bvn\,dx\Big|
\le
\varrho\,\|\nabla \upsilon\|_{L^2}^2
+
C_\varrho\Big(1+\big|\DeltaA\bvn\big|_{L^{q+1}}^{\frac{q+1}{q}}\Big)\,
\big|\upsilon\big|_{L^2}^2 .
\end{equation}
The decisive point is that the exponent of $|\upsilon|_{L^2}^2$ in
\eqref{eq:nonneg-young} equals $1$: the resulting Gronwall inequality is
\emph{linear}, so that $Y_\varepsilon(0)=0$ forces $Y_\varepsilon\equiv0$.
Choosing $\varrho:=\frac{r_u\varepsilon}{2}$, the first term is absorbed by (a);
the constant $C_\varrho$ then behaves like $\varepsilon^{-1/q}$, which is
harmless because the conclusion of this step does not depend on it.

\emph{(c) Zeroth-order and It\^o terms.} Since $\psi'(u)u=\upsilon^2$ on
$\{u<0\}$ and $\psi''(u)u^2=\upsilon^2$,
\[
\big\langle\psi'(u),\mu u\big\rangle
+\frac12\sum_{k\ge1}\int_\CO\psi''(u)\,\sigma_u^2u^2|\psi^{(1)}_k|^2\,dx
\le
\Big(|\mu|+\frac{\sigma_u^2\Gamma_1^2}{2}\Big)\,|\upsilon|_{L^2}^2 ,
\]
and the same bound holds for the It\^o--Stratonovich correction, which is of the
same linear form. The stochastic integral
$M(t):=\sigma_u\sum_k\int_0^t\int_\CO \upsilon^2\psi^{(1)}_k\,dx\,d\beta^{(1)}_k$ is a
local martingale with $\langle M\rangle_t\le\sigma_u^2\Gamma_1^2\int_0^t
Y_\varepsilon^2\,ds$.

\emph{(d) Conclusion.} Collecting (a)--(c),
\[
dY_\varepsilon(t)
\le
K_\varepsilon(t)\,Y_\varepsilon(t)\,dt+dM(t),
\qquad
K_\varepsilon(t):=C_\varepsilon\Big(1+\big|\DeltaA\bvn(t)\big|_{L^{q+1}}^{\frac{q+1}{q}}\Big)
+2|\mu|+\sigma_u^2\Gamma_1^2 .
\]
By Proposition~\ref{existencev}\,(d) we have
$\bvn\in L^{q+1}\big(0,T;H^2_{q+1}(\CO)\big)$ $\PP$-a.s., and since
$\frac{q+1}{q}\le q+1$ for $q\ge1$, this gives $\int_0^TK_\varepsilon(t)\,dt<\infty$
$\PP$-a.s. Applying It\^o's formula to
$$
t\mapsto Y_\varepsilon(t)\exp\big(-\int_0^tK_\varepsilon(s)\,ds\big)
$$
and
localising along the stopping times
$$
\varsigma_R:=\inf\{t:Y_\varepsilon(t)+\int_0^tK_\varepsilon\,ds\ge R\},
$$
the
resulting process is a non-negative local martingale starting from
$Y_\varepsilon(0)=0$, whence
$$
\EE\big[Y_\varepsilon(t\wedge\varsigma_R)\exp(-\int_0^{t\wedge\varsigma_R}K_\varepsilon)\big]\le 0.
$$
Letting $R\to\infty$ yields $Y_\varepsilon\equiv0$, that is,
$\bun^\varepsilon\ge0$ almost everywhere, $\PP$-almost surely.

\smallskip

\noindent {\bf Step 3: passage to the limit, and non-negativity of $\bvn$.}
The cone $\CK:=\{w\in L^{q+1}(\Omega\times(0,T)\times\CO):w\ge0\ \mbox{a.e.}\}$
is convex and strongly closed, hence weakly closed. By Step~1,
$\bun^\varepsilon\rightharpoonup\bun$ weakly in
$L^{q+1}(\Omega\times(0,T)\times\CO)$, and $\bun^\varepsilon\in\CK$ for every
$\varepsilon>0$ by Step~2; therefore $\bun\in\CK$, that is, $\bun\ge0$.

Given $\bun\ge0$, non-negativity of $\bvn$ follows from the same argument applied
to \eqref{eq:selfconsistent-v}, and no regularisation is needed there because
that equation is non-degenerate: with $\varpi:=\bvn^-$,
\[
\big\langle\psi'(\bvn),r_v\DeltaA\bvn\big\rangle=-r_v\|\nabla\varpi\|_{L^2}^2\le0,
\qquad
\big\langle\psi'(\bvn),\beta h^2_n\bun\big\rangle=-\beta h^2_n\!\!\int_\CO\varpi\,\bun\,dx\le0,
\]
\[
\big\langle\psi'(\bvn),-\alpha\bvn\big\rangle=-\alpha|\varpi|_{L^2}^2\le0,
\]
the first two using $\bun\ge0$, $\varpi\ge0$ and $h^2_n\ge0$. The noise
contributes at most $\sigma_v^2\Gamma_2^2|\varpi|_{L^2}^2$ plus a local
martingale, and Gronwall with $|\varpi(0)|_{L^2}=|v_0^-|_{L^2}=0$ gives
$\varpi\equiv0$.
\end{proof}

\begin{corollary}\label{cor:nonneg-limit}
The limiting solution $(u,v)$ of Theorem~\ref{main.martingal} satisfies
$u\ge0$ and $v\ge0$ $\PP\otimes\Leb$-almost everywhere. Indeed, the cone $\CK$ is
weakly closed, and the convergences established in
Proposition~\ref{CC} and in {\bf Step (d)} of the proof of the existence theorem
take place in spaces continuously embedded into
$L^{q+1}(\Omega\times(0,T)\times\CO)$.
\end{corollary}

\begin{remark}[Why non-negativity cannot be obtained a posteriori]
\label{rem:noaposteriori}
The degenerate case $\varepsilon=0$, tested with $\psi_p(s)=\frac1p(s^-)^p$,
$p\ge2$, never closes. Writing 
$$
\upsilon:=u^-, \ h:=\upsilon^{(p+q-1)/2}, \ Y_p:=\int_\CO\upsilon^p=\|h\|_{L^s}^s \quad \mbox{with} \quad s=\frac{2p}{p+q-1},
$$
the diffusion
gives $-c\|\nabla h\|_{L^2}^2$ and the chemotaxis term is bounded, via
Gagliardo--Nirenberg, by 
$$
C\|\nabla h\|_{L^2}^{\Lambda_p}Y_p^{1-a} \quad \mbox{with} \quad a=\frac1{q+1} \quad \mbox{and} \quad \Lambda_p=\frac{2p}{(q+1)(p+q-1)}.
$$
After Young's
inequality the residual power of $Y_p$ is $\frac{2(1-a)}{2-\Lambda_p}$, which is
$\ge1$ iff $\Lambda_p\ge2a$ iff $s\ge2$ iff $q\le1$. Thus for every $q>1$ the
differential inequality is sublinear at $Y_p=0$, Osgood's criterion fails, and
$Y_p(0)=0$ does not force $Y_p\equiv0$; a regularised entropy
$j_\delta''=1/\max(s,\delta)$ fails likewise, through a divergent
$\delta^{\beta-1}$, $\beta<1$. Hence the non-degenerate layer $\varepsilon>0$,
where the residual exponent is exactly $1$, is essential.
\end{remark}

The next proposition provides the required uniform estimate. Throughout it we use
that $\bun\ge0$, which is guaranteed by Proposition~\ref{prop:nonneg}; in
particular $\phi(\bun)$ is well defined and $|\bun|_{L^1}=\int_\CO\bun\,dx$.

\begin{proposition}\label{loguniformbounde}
Let $q>\frac43$ and let $(\bun,\bvn)$ be a solution to the cut-off system constructed in {\bf Step (c)} of the proof of the
existence theorem. Assume that for some $m\ge 1$,
\[
\EE\big[\widetilde\Phi(u_0,v_0)^m\big]<\infty .
\]
Then for every $t\in[0,T]$, 
\begin{align*}
&\sup_{0\le r\le t}\EE\big[\widetilde\Phi(\bun(r),\bvn(r))^m\big] +\EE\Bigg[\Big(qr_u \int_0^t \int_\CO \bun(s,x)^{q-2}|\nabla \bun(s,x)|^2\,dx\,ds\Big)^m\Bigg]
\\
&\quad
+\EE\Bigg[\Big(\int_0^t |\nabla \bvn(s)|_{L^2}^2\,ds\Big)^m\Bigg]
+\EE\Bigg[\Big(\int_0^t |\Delta \bvn(s)|_{L^2}^2\,ds\Big)^m\Bigg]
\\
&\le \left(\EE\big[\widetilde\Phi(u_0,v_0)^m\big]+\frac{K_{0,m}}{K_{1,m}}\right)e^{K_{1,m}t}
-\frac{K_{0,m}}{K_{1,m}}\,,
\end{align*}
where the positive constants $K_{0,m}$ and $K_{1,m}$ are defined in \eqref{K_0m} and \eqref{K_1m}, respectively.

In particular,
\[
\sup_{0\le t\le T}\EE \Big[ |\bun(t)|_{L^1}^m \Big] <\infty .
\]
\end{proposition}

\begin{proof}[Proof of Proposition \ref{loguniformbounde}]
For a fixed $n\in\NN$, let $(\bun,\bvn)$ solve the cut-off system on $\mathbb{T}^2$
\begin{equation}\label{eq:cutoff-system-corrected}
\begin{cases}
d\bun(t)
=
\Big(
r_u \Delta\big(|\bun(t)|^{q-1}\bun(t)\big)
-\chi \nabla\!\cdot\big(\bun(t)\nabla \bvn(t)\big)
+\mathcal S_1 \bun(t)
\Big)\,dt
+\sigma_u \bun(t)\,dW_1(t),
\\[4pt]
d\bvn(t)
=
\Big(
r_v \Delta \bvn(t)
-\alpha \bvn(t)
+\beta \bun(t)
+\mathcal S_2 \bvn(t)
\Big)\,dt
+\sigma_v \bvn(t)\,dW_2(t),
\\[4pt]
\bun(0)=u_0,\qquad \bvn(0)=v_0.
\end{cases}
\end{equation}
Here $W_1,W_2$ are Wiener processes with covariance operators $Q_1,Q_2$, and
$\mathcal S_1,\mathcal S_2$ denote the It\^o--Stratonovich correction operators
$\mathcal S_1=\mu_1$, $\mathcal S_2=\mu_2$ of Remark~\ref{rem:itostrat}, which are
multiplication by non-negative functions bounded by $\Gamma_1^2$ and $\Gamma_2^2$
respectively. We display them explicitly here rather than absorbing them into
$\alpha$, since the entropy estimate below tracks their contribution.

We first replaces $\phi$ by the regularized entropy
\[
\phi_\varepsilon(u):=\int_\CO \Big((u+\varepsilon)\ln(u+\varepsilon)-(u+\varepsilon)\Big)\,dx,
\qquad \varepsilon>0,
\]
and apply the It\^o's formula to $\phi_\varepsilon(\bun)+\psi(\bvn)$, then derive estimates independent of $\varepsilon$, and finally pass to the limit $\varepsilon\downarrow 0$. For notational simplicity we write the calculation formally with $\phi$; the regularized argument is standard and leads to the same estimate.

For a non-negative function $\eta$, define
\[
\phi(\eta):=\int_\CO\big(\eta(x)\ln \eta(x)-\eta(x)\big)\,dx,
\qquad
\psi(\eta):=\int_\CO |\nabla \eta(x)|^2\,dx.
\]
Then, $\Phi(u,v)=\phi(u)+\psi(v).$ Formally, the Fr\'echet derivatives are given by
\[
D\phi(u)[h] = \langle \ln u,h\rangle_{L^2},
\qquad
D^2\phi(u)[h_1,h_2] = \left\langle \frac{1}{u}h_1,h_2\right\rangle_{L^2},
\]
and
\[
D\psi(v)[g] = 2 \langle \nabla v,\nabla g\rangle_{L^2},
\qquad
D^2\psi(v)[g_1,g_2] = 2 \langle \nabla g_1,\nabla g_2\rangle_{L^2}.
\]

Applying It\^o's formula to $\Phi(\bun,\bvn)$, we obtain
\begin{align*}
d\Phi(\bun,\bvn)
&= D\phi(\bun)[d\bun] + D\psi(\bvn)[d\bvn]
\\
&\quad
+\frac12 \Tr\big(D^2\phi(\bun)[\sigma_u \bun Q_1^{1/2},\sigma_u \bun Q_1^{1/2}]\big)\,dt
\\
&\quad
+\frac12 \Tr\big(D^2\psi(\bvn)[\sigma_v \bvn Q_2^{1/2},\sigma_v \bvn Q_2^{1/2}]\big)\,dt .
\end{align*}

Substituting the drift terms in \eqref{eq:cutoff-system-corrected} and integrating by parts yield
\begin{align*}
D\phi(\bun)[d\bun]
&=
\Bigg[
-q r_u \int_\CO \bun^{q-2}|\nabla \bun|^2\,dx
+\chi \int_\CO \nabla \bun\cdot \nabla \bvn\,dx
+\int_\CO \mathcal S_1 \bun \ln \bun\,dx
\Bigg]dt
\\
&\quad
+\sigma_u\langle \ln \bun,\bun\,dW_1\rangle_{L^2},
\end{align*}
and
\begin{align*}
D\psi(\bvn)[d\bvn]
&=
\Bigg[
-2r_v \int_\CO |\Delta \bvn|^2\,dx
-2\alpha \int_\CO |\nabla \bvn|^2\,dx
+2\beta \int_\CO \nabla \bun\cdot \nabla \bvn\,dx
\\
&\qquad\qquad
+2\int_\CO \nabla(\mathcal S_2 \bvn)\cdot \nabla \bvn\,dx
\Bigg]dt
+2\sigma_v\langle \nabla \bvn,\nabla(\bvn\,dW_2)\rangle_{L^2}.
\end{align*}

The second-order terms are
\begin{align*}
\frac12 \Tr\big(D^2\phi(\bun)[\sigma_u \bun Q_1^{1/2},\sigma_u \bun Q_1^{1/2}]\big)\,dt
&=
\frac{\sigma_u^2}{2}\int_\CO \bun(x)\Tr_x(Q_1)\,dx\,dt,
\\
\frac12 \Tr\big(D^2\psi(\bvn)[\sigma_v \bvn Q_2^{1/2},\sigma_v \bvn Q_2^{1/2}]\big)\,dt
&=
\sigma_v^2 \|\nabla(\bvn Q_2^{1/2})\|_{\mathcal L_2(H_2,L^2(\CO;\RR^d))}^2\,dt.
\end{align*}

Hence, after collecting all terms, we arrive at
\begin{align}
\Phi(\bun(t),\bvn(t)) - \Phi(u_0,v_0)
&+ q r_u \int_0^t \int_\CO \bun^{q-2}|\nabla \bun|^2\,dx\,ds
+2r_v \int_0^t |\Delta \bvn|_{L^2}^2\,ds \notag
\\
&+2\alpha \int_0^t |\nabla \bvn|_{L^2}^2\,ds \notag
\\
&=
(\chi+2\beta)\int_0^t \int_\CO \nabla \bun\cdot \nabla \bvn\,dx\,ds
+\int_0^t \int_\CO \mathcal S_1 \bun \ln \bun\,dx\,ds \notag
\\
&\quad
+2\int_0^t \int_\CO \nabla(\mathcal S_2 \bvn)\cdot \nabla \bvn\,dx\,ds
+\frac{\sigma_u^2}{2}\int_0^t \int_\CO \bun \Tr_x(Q_1)\,dx\,ds \notag
\\
&\quad
+\sigma_v^2\int_0^t \|\nabla(\bvn Q_2^{1/2})\|_{\mathcal L_2(H_2,L^2(\CO;\RR^d))}^2\,ds
+M(t),\label{eq:entropy-identity}
\end{align}
where
\[
M(t):=\sigma_u\int_0^t \langle \ln \bun(s),\bun(s)\,dW_1(s)\rangle_{L^2}
+2\sigma_v\int_0^t \langle \nabla \bvn(s),\nabla(\bvn(s)\,dW_2(s))\rangle_{L^2}
\]
is a local martingale.

We next estimate the chemotaxis coupling term, with $q'=\frac{q}{q-1}$ and the
standing parameter $\theta$ of \eqref{thetachoice}, which satisfies
$\theta<\frac2q$ by \eqref{thetacond2}. By duality,
\[
\left|\int_\CO \nabla \bun(s)\cdot \nabla \bvn(s)\,dx\right|
=
\left|\langle \bun(s),-\Delta \bvn(s)\rangle\right|
\le
|\bun(s)|_{H^\theta_q(\CO)}\,|\Delta \bvn(s)|_{H^{-\theta}_{q'}(\CO)}.
\]
Therefore, for every $\varepsilon>0$,
\[
\left|\int_\CO \nabla \bun(s)\cdot \nabla \bvn(s)\,dx\right|
\le
\varepsilon |\bun(s)|_{H^\theta_q(\CO)}^q
+
C(\varepsilon)|\Delta \bvn(s)|_{H^{-\theta}_{q'}(\CO)}^{q'}.
\]
Moreover,
\[
|\Delta \bvn(s)|_{H^{-\theta}_{q'}(\CO)}
\le C |\bvn(s)|_{H^{2-\theta}_{q'}(\CO)}.
\]
Since $d\le 2$ and $q'>1$, the Sobolev embedding $H^2_2(\CO)\hookrightarrow H^{2-\theta}_{q'}(\CO)$ is continuous. Consequently,
\[
|\Delta \bvn(s)|_{H^{-\theta}_{q'}(\CO)}
\le C |\bvn(s)|_{H^2_2(\CO)}
\le C\big(|\nabla \bvn(s)|_{L^2}+|\Delta \bvn(s)|_{L^2}\big).
\]
Hence, for any $\varepsilon,\varepsilon_1,\varepsilon_2>0$,
\begin{align}
\left|\int_\CO \nabla \bun(s)\cdot \nabla \bvn(s)\,dx\right|
\le
\varepsilon |\bun(s)|_{H^\theta_q(\CO)}^q
+\varepsilon_1 |\nabla \bvn(s)|_{L^2}^2
+\varepsilon_2 |\Delta \bvn(s)|_{L^2}^2
+C(\varepsilon,\varepsilon_1,\varepsilon_2).\label{eq:chem-est-1}
\end{align}

Next, by Proposition \ref{klausmeier}\,\ref{klausmeier-entropy}, applicable since
$\theta<\frac2q$, there exists a constant $C_\theta>0$ such that
\begin{align}
|\bun(s)|_{H^\theta_q(\CO)}^q
\le
C_\theta\Big(
1+\phi(\bun(s))
+\int_\CO \bun(s,x)^{q-2}|\nabla \bun(s,x)|^2\,dx
\Big).\label{eq:klausmeier-use}
\end{align}
Substituting \eqref{eq:klausmeier-use} into \eqref{eq:chem-est-1} and choosing $\varepsilon>0$ sufficiently small, we obtain
\begin{align}
\left|\int_\CO \nabla \bun(s)\cdot \nabla \bvn(s)\,dx\right|
&\le
\frac{q r_u}{4(\chi+2\beta)} \int_\CO \bun(s,x)^{q-2}|\nabla \bun(s,x)|^2\,dx \notag
\\
&\quad
+\varepsilon_1 |\nabla \bvn(s)|_{L^2}^2
+\varepsilon_2 |\Delta \bvn(s)|_{L^2}^2
+C_{\theta,\varepsilon,\varepsilon_1,\varepsilon_2}\bigl(1+\Phi(\bun(s),\bvn(s))\bigr)\,,\label{eq:chem-est-final}
\end{align}
where 
\[
C_{\theta,\varepsilon,\varepsilon_1,\varepsilon_2}
= C_\theta \Big( \varepsilon
+ C(\varepsilon)\Big(
1+\varepsilon_1^{-\frac{q}{q-2}}+\varepsilon_2^{-\frac{q}{q-2}}
\Big) \Big).
\]

We now estimate the lower-order terms. By the assumptions used in the construction of the cut-off system, there exist constants $a_0,a_1,b_0,b_1\ge 0$ such that
\begin{align}
\int_\CO \mathcal S_1 \bun \ln \bun\,dx
+\frac{\sigma_u^2}{2}\int_\CO \bun \Tr_x(Q_1)\,dx
&\le a_0+a_1\,\widetilde\Phi(\bun,\bvn),\label{eq:S1Q1-est}
\\
2\int_\CO \nabla(\mathcal S_2 \bvn)\cdot \nabla \bvn\,dx
+\sigma_v^2 \|\nabla(\bvn Q_2^{1/2})\|_{\mathcal L_2(H_2,L^2(\CO;\RR^d))}^2
&\le b_0+b_1\,\widetilde\Phi(\bun,\bvn)\,,\label{eq:S2Q2-est}
\end{align}
where 
\[
a_0 \approx a_1 \approx C\,\sigma_u^2\| \Tr_x(Q_1)\|_{L^\infty(\CO)}, 
\]
and
\[
b_0 = C\,\sigma_v^2 \Big(
\| \Tr_x(Q_2)\|_{L^\infty(\CO)} +\|\nabla  \Tr_x(Q_2)\|_{L^\infty(\CO)}
+\sum_{k\ge1}\|\nabla \psi_k^{(2)}\|_{L^\infty(\CO)}^2
\Big),
\]
\[
b_1 = C\,\sigma_v^2 \Big( \| \Tr_x(Q_2)\|_{L^\infty(\CO)} +\|\nabla  \Tr_x(Q_2) \|_{L^\infty(\CO)}
+\sum_{k\ge1}\|\psi_k^{(2)}\|_{L^\infty(\CO)}^2
+\sum_{k\ge1}\|\nabla \psi_k^{(2)}\|_{L^\infty(\CO)}^2
\Big)\,.
\]
with $\{\psi^{(2)}_k\}$ being the orthonormal basis.

Fix $\varepsilon_1,\varepsilon_2>0$ so small that
\[
(\chi+2\beta)\varepsilon_1\le \alpha,
\qquad
(\chi+2\beta)\varepsilon_2\le \frac{r_v}{2}.
\]
Using \eqref{eq:chem-est-final}, \eqref{eq:S1Q1-est} and \eqref{eq:S2Q2-est} in \eqref{eq:entropy-identity}, we obtain
\begin{align}
\Phi(\bun(t),\bvn(t)) - \Phi(u_0,v_0)
&+\frac{q r_u}{2}\int_0^t \int_\CO \bun^{q-2}|\nabla \bun|^2\,dx\,ds
+\frac{3r_v}{2}\int_0^t |\Delta \bvn|_{L^2}^2\,ds \notag
\\
&+\alpha \int_0^t |\nabla \bvn|_{L^2}^2\,ds
\le
K_0\,t + K_1 \int_0^t \widetilde\Phi(\bun(s),\bvn(s))\,ds + M(t),\label{eq:basic-entropy-ineq}
\end{align}
where
\[
K_0:=(\chi+2\beta)C_{\theta,\varepsilon,\varepsilon_1,\varepsilon_2}+a_0+b_0,
\qquad
K_1:=(\chi+2\beta)C_{\theta,\varepsilon,\varepsilon_1,\varepsilon_2}+a_1+b_1.
\]

Since $\widetilde\Phi=1+\Leb(\CO)+\Phi$, inequality \eqref{eq:basic-entropy-ineq} implies
\begin{align}
\widetilde\Phi(\bun(t),\bvn(t))
&+\frac{q r_u}{2}\int_0^t \int_\CO \bun^{q-2}|\nabla \bun|^2\,dx\,ds
+\frac{3r_v}{2}\int_0^t |\Delta \bvn|_{L^2}^2\,ds
+\alpha \int_0^t |\nabla \bvn|_{L^2}^2\,ds \notag
\\
&\le
\widetilde\Phi(u_0,v_0)+K_0 t + K_1 \int_0^t \widetilde\Phi(\bun(s),\bvn(s))\,ds + M(t).\label{eq:shifted-entropy-ineq}
\end{align}

Taking expectations and using $\EE[M(t)]=0$, we obtain
\begin{align*}
\EE \widetilde\Phi(\bun(t),\bvn(t))
&+\frac{q r_u}{2}\EE\int_0^t \int_\CO \bun^{q-2}|\nabla \bun|^2\,dx\,ds
+\frac{3r_v}{2}\EE\int_0^t |\Delta \bvn|_{L^2}^2\,ds
+\alpha \EE\int_0^t |\nabla \bvn|_{L^2}^2\,ds
\\
&\le
\EE \widetilde\Phi(u_0,v_0)+K_0 t + K_1 \int_0^t \EE\widetilde\Phi(\bun(s),\bvn(s))\,ds.
\end{align*}
Set $y_1(t):=\sup_{0\le r\le t}\EE \widetilde\Phi(\bun(r),\bvn(r)).$ Then, we have
\[
y_1(t)\le y_1(0)+K_0 t + K_1 \int_0^t y_1(s)\,ds,
\qquad y_1(0)=\EE \widetilde\Phi(u_0,v_0).
\]
By Gr\"onwall's lemma,
\[
y_1(t)\le
\left(\EE \widetilde\Phi(u_0,v_0)+\frac{K_0}{K_1}\right)e^{K_1 t}
-\frac{K_0}{K_1}\,.
\]

\vspace{0.2cm}

\noindent
{\bf  $m$-th moment estimate.} \  To obtain the $m$-th moment estimate, we apply It\^o's formula to
\[
F_m(z):=z^m,\qquad z=\widetilde\Phi(\bun,\bvn).
\]
Using \eqref{eq:shifted-entropy-ineq}, the positivity of the dissipative terms, and the structural bounds above, one obtains constants $K_{0,m},K_{1,m} > 0$ such that, with
\[
y_m(t):=\sup_{0\le r\le t}\EE\big[\widetilde\Phi(\bun(r),\bvn(r))^m\big],
\]
the following inequality holds:
\[
y_m(t)\le y_m(0)+K_{0,m} t + K_{1,m}\int_0^t y_m(s)\,ds,
\qquad
y_m(0)=\EE\big[\widetilde\Phi(u_0,v_0)^m\big]\,,
\]
where
\begin{align}\label{K_0m}
K_{0,m}
=
m^{\,m-1}
\Big(
(\chi+2\beta)\,C_{\theta,\varepsilon,\varepsilon_1,\varepsilon_2}
+a_0+b_0
\Big)^m,  
\end{align}
and
\begin{align}\label{K_1m}
K_{1,m}
&=
\frac{m-1}{m}
+
m\Big(
(\chi+2\beta)\,C_{\theta,\varepsilon,\varepsilon_1,\varepsilon_2}
+a_1+b_1
\Big) \nonumber
\\
&\quad
+\frac{m(m-1)}{2}
\Big[
\sigma_u^2\,\sum_{k\ge1}\|\psi_k^{(2)}\|_{L^\infty(\CO)}^2
+
8\sigma_v^2\Big(\sum_{k\ge1}\|\psi_k^{(2)}\|_{L^\infty(\CO)}^2
+\sum_{k\ge1}\|\nabla \psi_k^{(2)}\|_{L^\infty(\CO)}^2\Big)
\Big].
\end{align}

Hence, by Gr\"onwall's lemma,
\[
y_m(t)\le \left(\EE\big[\widetilde\Phi(u_0,v_0)^m\big]+\frac{K_{0,m}}{K_{1,m}}\right)e^{K_{1,m} t}
-\frac{K_{0,m}}{K_{1,m}}\,.
\]
Using the positivity of the remaining terms in \eqref{eq:shifted-entropy-ineq}, we infer that
\begin{align*}
&\sup_{0\le r\le t}\EE\big[\widetilde\Phi(\bun(r),\bvn(r))^m\big] +\EE\Bigg[\Big(\frac{q r_u}{2}\int_0^t \int_\CO \bun(s,x)^{q-2}|\nabla \bun(s,x)|^2\,dx\,ds\Big)^m\Bigg]
\\
&\quad
+\EE\Bigg[\Big(\alpha\int_0^t |\nabla \bvn(s)|_{L^2}^2\,ds\Big)^m\Bigg]
+\EE\Bigg[\Big(\frac{3r_v}{2}\int_0^t |\Delta \bvn(s)|_{L^2}^2\,ds\Big)^m\Bigg]
\\
&\le
\left(\EE\big[\widetilde\Phi(u_0,v_0)^m\big]+\frac{K_{0,m}}{K_{1,m}}\right)e^{K_{1,m} T}
-\frac{K_{0,m}}{K_{1,m}} \,.
\end{align*}
After absorbing the fixed coefficients into the constants, this is exactly the asserted estimate.

Finally, using the elementary inequality $r\le C(1+r\ln r-r),\qquad r\ge0,$ we obtain
\[
|\bun(t)|_{L^1}
\le C\bigl(1+\phi(\bun(t))\bigr)
\le C\bigl(1+\widetilde\Phi(\bun(t),\bvn(t))\bigr).
\]
Therefore,
\[
|\bun(t)|_{L^1}^m
\le C_m\bigl(1+\widetilde\Phi(\bun(t),\bvn(t))^m\bigr),
\]
and hence
\[
\sup_{0\le t\le T}\EE |\bun(t)|_{L^1}^m
\le
C_m\left(
1+\sup_{0\le t\le T}\EE \big[ \widetilde\Phi(\bun(t),\bvn(t))^m \big]
\right).
\]
Combining this with the Gr\"onwall estimate above yields
\[
\sup_{0\le t\le T}\EE |\bun(t)|_{L^1}^m
\le
C_m\left(
1+
\left(\EE\big[\widetilde\Phi(u_0,v_0)^m\big]+\frac{K_{0,m}}{K_{1,m}}\right)e^{K_{1,m} T}
-\frac{K_{0,m}}{K_{1,m}} \right)
<\infty.
\]
This completes the proof.
\end{proof}

The previous proposition provides uniform-in-$n$ bounds for the entropy-type functional $\Phi(\bun,\bvn)$ and, in particular, yields control of the $L^1$-moments of $\bun$. This information is sufficient to control lower-order quantities; however, it is not strong enough to close the estimates required for the higher-order norms appearing in the stochastic chemotaxis system. In order to establish compactness and to pass to the limit in the cut-off approximation, we now derive uniform bounds in stronger spaces, namely in $L^2(\CO)$ for $\bun$ and in $L^{4}(\CO)$ for $\nabla \bvn$. 

The main difficulty at this level stems from the nonlinear chemotactic coupling and the multiplicative noise, which generate mixed terms that cannot be controlled directly by the available dissipation. To overcome this issue, we combine the entropy estimates obtained in Proposition~\ref{loguniformbounde} with refined interpolation arguments and stochastic estimates. This allows us to derive a closed energy inequality for the pair $(\bun,\bvn)$ up to the stopping time $\tau_n$, leading to uniform bounds that are independent of $n$.

\smallskip

\renewcommand{\bunn}{\bun}
\renewcommand{\bvnn}{\bvn}

\begin{proposition}\label{uniformbound} 
Assume that $q>\frac43$ and let $(\bun,\bvn)$ be the solution of the cut-off system. 
Let $\tau_n$ be the stopping time associated with the cut-off construction. 
Suppose that $(u_0,v_0)$ satisfies Assumption \ref{init} and
\[
\EE |u_0|_{L^2}^2+\EE |\nabla v_0|_{L^4}^4<\infty.
\]
The proof uses Assumption~\ref{init}\,\rm{(iv)} through
Proposition~\ref{loguniformbounde}, applied with the exponent $m=\varrho(q)$ of
\eqref{eq:rhoq}, in order to control the term $|\bun|_{L^1}^{\varrho(q)}$
produced in \eqref{eq:GN-u}.
Then, for every $n\in\NN$ with $n\ge3$, there exist constants $a_1,a_2>0$, independent of $n$, such that for every $t\in[0,T]$,
\begin{align*}
&\frac14\,\EE\Big[\sup_{0\le s\le t\wedge\tau_n}|\bun(s)|_{L^2}^2\Big]
+
\frac{q r_u}{4}\,\EE\int_0^{t\wedge\tau_n}
\int_\CO |\bun(s,x)|^{q-1}|\nabla\bun(s,x)|^2\,dx\,ds
\\
&\quad
+\frac14\,\EE\Big[\sup_{0\le s\le t\wedge\tau_n}|\nabla\bvn(s)|_{L^4}^4\Big]
+
\frac{r_v}{8}\,\EE\int_0^{t\wedge\tau_n}
\int_\CO |\nabla|\nabla\bvn(s,x)|^2|^2\,dx\,ds
\\
&\quad
+\alpha\,\EE\int_0^{t\wedge\tau_n}|\nabla\bvn(s)|_{L^4}^4\,ds
+
\frac{r_v}{4}\,\EE\int_0^{t\wedge\tau_n}
\int_\CO |\nabla\bvn(s,x)|^2|D^2\bvn(s,x)|^2\,dx\,ds
\\
&\le
a_1 e^{a_2t}
\left\{
1+\frac12\,\EE|u_0|_{L^2}^2
+\frac14\,\EE|\nabla v_0|_{L^4}^4
\right\}.
\end{align*}
More precisely, the constants $a_1$ and $a_2$ depend only on the structural constants of the system, the domain $\CO$, the final time $T$, and the uniform $L^1$-moment bound obtained in Proposition \ref{loguniformbounde}.
\end{proposition}

\begin{remark}[Removing the upper restriction on $q$]\label{rem:largeq}
The weighted splitting used in Step~1b of the proof of
Proposition~\ref{uniformbound} presupposes $q\le3$, since otherwise the exponent
$\frac{3-q}{2}$ becomes negative. This restriction can be removed for $q\ge2$ by
integrating by parts instead of splitting. Indeed, since $\mathbb{T}^2$ has no
boundary,
\[
\chi\int_\CO \bunn\nabla\bunn\cdot\nabla\bvnn\,dx
=
\frac{\chi}{2}\int_\CO \nabla\big(\bunn^2\big)\cdot\nabla\bvnn\,dx
=
-\frac{\chi}{2}\int_\CO \bunn^2\,\Delta\bvnn\,dx ,
\]
and therefore, by H\"older's inequality,
\[
\Big|\chi\int_\CO \bunn\nabla\bunn\cdot\nabla\bvnn\,dx\Big|
\le
\frac{\chi}{2}\,|\bunn|_{L^{\frac{2(q+1)}{q}}}^2\,|\Delta\bvnn|_{L^{q+1}}
\le
C\,|\bunn|_{L^{q+1}}^2\,|\Delta\bvnn|_{L^{q+1}},
\]
where the last step uses $\frac{2(q+1)}{q}\le q+1$, which holds precisely when
$q\ge2$, together with the boundedness of $\CO$. Integrating in time and
applying H\"older's inequality with the exponents $\frac{q+1}{2}$ and $q+1$,
which is admissible because $\frac{2}{q+1}+\frac{1}{q+1}\le1$ for $q\ge2$, and
then Young's inequality, we obtain for every $\varepsilon_4>0$
\[
\int_0^s\Big|\chi\int_\CO \bunn\nabla\bunn\cdot\nabla\bvnn\,dx\Big|\,dr
\le
\varepsilon_4\int_0^s|\bunn(r)|_{L^{q+1}}^{q+1}\,dr
+
\varepsilon_4\int_0^s|\Delta\bvnn(r)|_{L^{q+1}}^{q+1}\,dr
+
C_{\varepsilon_4}\,s .
\]
The first term is absorbed into the porous-medium dissipation by
Lemma~\ref{lem:GNabsorb} applied with $p=\mu=\kappa=q+1$, for which
$\Lambda=\frac{2q}{q+1}<2$ for every $q>1$. The second term is controlled by the
stochastic maximal regularity estimate of Proposition~\ref{existencev}\,(d),
\[
\EE\|\bvnn\|_{L^{q+1}(0,T;H^2_{q+1})}^{q+1}
\le
\EE|v_0|_{H^{\frac{2q}{q+1}}_{q+1}}^{q+1}
+
C_{\mathrm{mr}}\,\EE\|\bunn\|_{L^{q+1}(0,T;L^{q+1})}^{q+1},
\]
followed once more by Lemma~\ref{lem:GNabsorb}; here $\varepsilon_4$ has to be
chosen small relative to the fixed structural constant $C_{\mathrm{mr}}$.

Consequently, for $q\ge2$ the conclusion of Proposition~\ref{uniformbound} holds
with no upper restriction on $q$, and combining this with the estimate of
Step~1b for $\frac43<q\le3$ we obtain the full range $q>\frac43$ claimed in
Theorem~\ref{main.martingal}. Analogously, the estimate of Step~2c is valid for
every $q>1$ by \eqref{eq:mu2}. This reflects the fact that, in two space
dimensions, stronger diffusion can only help: no upper bound on $q$ is expected.
\end{remark}

\begin{proof}[Proof of Proposition \ref{uniformbound}]
We apply It\^o's formula to
\[
\widetilde{\phi}(w)=\frac12 |w|_{L^2}^2,
\qquad
\widetilde{\psi}(w)=\frac14 |\nabla w|_{L^4}^4 .
\]
First, we regularize the unbounded operators in the cut-off system, for instance by replacing the Laplacian by its
Yosida approximation and the divergence operator by a mollified operator. Passing
to the limit in the regularization parameter is standard, and therefore we write
the estimates directly for the original operators. All estimates below are understood on the stopped interval $[0,t\wedge\tau_n]$. For the sake of clarity, we present the proof in several steps.
\smallskip

\noindent {\bf Step 1: The $L^2$-estimate for $\bunn$.}

Applying It\^o's formula to the functional $\widetilde{\phi}(w)=\frac12|w|_{L^2}^2,$
we obtain, for $s\in[0,t\wedge\tau_n]$,
\begin{align}
\frac12|\bunn(s)|_{L^2}^2-\frac12|u_0|_{L^2}^2
&+
q r_u\int_0^s\int_\CO |\bunn(r,x)|^{q-1}
|\nabla\bunn(r,x)|^2\,dx\,dr
\notag\\
&=
\chi\int_0^s\int_\CO \bunn(r,x)\nabla\bunn(r,x)\cdot\nabla\bvnn(r,x)\,dx\,dr
\notag\\
&\quad
+\sigma_u\int_0^s\langle \bunn(r),\bunn(r)\,dW_1(r)\rangle
\notag\\
&\quad
+\frac12 \int_0^s
\Tr\Big[
D^2\widetilde\phi(\bunn)
(\sigma_u\bunn Q_1^{1/2})
(\sigma_u\bunn Q_1^{1/2})^\ast
\Big]
\notag\\
&\quad
+\int_0^s\langle \bunn(r),\mathcal S_1\bunn(r)\rangle\,dr .
\label{eq:u-L2-main}
\end{align}

\noindent
{\bf Step 1a:  Estimating the trace term.} \ Since $D^2\widetilde\phi(u)=I_{L^2(\CO)}$, the trace term satisfies
\[
\frac12
\Tr\Big[
D^2\widetilde\phi(\bunn)
(\sigma_u\bunn Q_1^{1/2})
(\sigma_u\bunn Q_1^{1/2})^\ast
\Big]
=
\frac{\sigma_u^2}{2}
\sum_{k\ge1}\int_\CO |\bunn(x)|^2|\psi_k^{(1)}(x)|^2\,dx.
\]

 Assume that $\sum_{k\ge1}\|\psi_k^{(1)}\|_{L^\infty(\CO)}^2\le \Gamma_1^2.$ Then, for every $r\in[0,t\wedge\tau_n]$, we have
\begin{align*}
\frac{\sigma_u^2}{2}
\sum_{k\ge1}\int_\CO |\bunn(r,x)|^2|\psi_k^{(1)}(x)|^2\,dx
&\le
\frac{\sigma_u^2}{2}
\sum_{k\ge1}\|\psi_k^{(1)}\|_{L^\infty(\CO)}^2
\int_\CO |\bunn(r,x)|^2\,dx \le
\frac{\sigma_u^2\Gamma_1^2}{2}
|\bunn(r)|_{L^2}^2.
\end{align*}
Consequently,
\[
\frac12 \int_0^s 
\Tr\big[\widetilde{\phi}_{xx}(\bunn)(\sigma_u\bunn Q_1^{1/2})
(\sigma_u\bunn Q_1^{1/2})^\ast\big]
\le
\frac{\sigma_u^2\Gamma_1^2}{2}
\int_0^s |\bunn(r)|_{L^2}^2\,dr.
\]

\smallskip

\noindent {\bf Step 1b:  Estimating the chemotaxis term.}
Throughout this step we abbreviate
\[
g:=\bunn^{\frac{q+1}{2}},
\qquad\mbox{so that}\qquad
\|\nabla g\|_{L^2}^2
=
\frac{(q+1)^2}{4}\int_\CO \bunn^{q-1}|\nabla\bunn|^2\,dx ,
\]
that is, $\|\nabla g\|_{L^2}^2$ is, up to the fixed factor
$\frac{(q+1)^2}{4}$, exactly the porous-medium dissipation appearing on the
left-hand side of the It\^o identity of Step~1. For $1<q\le3$ we split the
chemotactic term as
\[
\bunn\nabla\bunn\cdot\nabla\bvnn
=
\big(\bunn^{\frac{q-1}{2}}\nabla\bunn\big)\cdot
\big(\bunn^{\frac{3-q}{2}}\nabla\bvnn\big),
\]
so that, by Young's inequality,
\begin{align}
\chi\left|\int_\CO \bunn\nabla\bunn\cdot\nabla\bvnn\,dx\right|
&\le
\frac{q r_u}{4}\int_\CO \bunn^{q-1}|\nabla\bunn|^2\,dx
+
C_{u,v}\int_\CO \bunn^{3-q}|\nabla\bvnn|^2\,dx,
\label{eq:chem-weighted}
\end{align}
where $C_{u,v}:=\frac{\chi^2}{q r_u}.$

It remains to estimate the second term on the right-hand side of
\eqref{eq:chem-weighted}, and it is precisely here that the admissible range of
$q$ is decided. Estimating it by H\"older's inequality with the pair
$\big(L^{1},L^{\frac{2}{q-2}}\big)$, that is, controlling $\bunn$ through its
mass alone, requires $\frac{2}{q-2}\le4$ and hence forces $q\ge\frac52$. This is
wasteful, because it discards the porous-medium dissipation
$\|\nabla g\|_{L^2}^2$, which is available on the left-hand side. We therefore
use instead the Cauchy--Schwarz inequality followed by the
Gagliardo--Nirenberg absorption of Lemma~\ref{lem:GNabsorb}.

Set
\[
\nu:=2(3-q),
\]
and note that $\nu>1$ if and only if $q<\frac52$. By the Cauchy--Schwarz and
Young inequalities, for every $\varepsilon_0>0$,
\begin{equation}
\label{eq:CS-split}
\int_\CO \bunn^{3-q}|\nabla\bvnn|^2\,dx
\le
\Big(\int_\CO \bunn^{\nu}\,dx\Big)^{\frac12}
\Big(\int_\CO |\nabla\bvnn|^4\,dx\Big)^{\frac12}
\le
\varepsilon_0\,|\nabla\bvnn|_{L^4}^4
+
\frac{1}{4\varepsilon_0}\,|\bunn|_{L^{\nu}}^{\nu}.
\end{equation}
If $q\ge\frac52$, then $\nu\le1$ and Jensen's inequality gives
$|\bunn|_{L^\nu}^\nu\le|\CO|^{1-\nu}|\bunn|_{L^1}^{\nu}$, so that the term is
already controlled by the $L^1$-mass and the next step is not needed; this
recovers the estimate previously available in the range $\frac52\le q\le3$.

Assume therefore $\frac43<q<\frac52$, so that $\nu>1$, and apply
Lemma~\ref{lem:GNabsorb} with
\[
p:=q+1,
\qquad
\mu:=\nu=2(3-q)>1,
\qquad
\kappa:=\nu ,
\]
which is legitimate because $g=\bunn^{\frac{q+1}{2}}$ is exactly the function
introduced at the beginning of this step.
In this case the quantity $\Lambda$ of Lemma~\ref{lem:GNabsorb} equals
\begin{equation}
\label{eq:Lambda1}
\Lambda
=
\Big(1-\frac{1}{2(3-q)}\Big)\frac{4(3-q)}{q+1}
=
\frac{10-4q}{q+1},
\qquad\mbox{and}\qquad
\Lambda<2
\iff
q>\frac43 .
\end{equation}
Hence Lemma~\ref{lem:GNabsorb} applies, and for every $\varepsilon_0'>0$ there
exists a constant $C_{\varepsilon_0'}>0$, depending only on $q$, $\CO$ and
$\varepsilon_0'$, such that
\begin{equation}
\label{eq:GN-u}
|\bunn|_{L^{\nu}}^{\nu}
\le
\varepsilon_0'\int_\CO \bunn^{q-1}|\nabla\bunn|^2\,dx
+
C_{\varepsilon_0'}\Big(1+|\bunn|_{L^1}^{\varrho(q)}\Big),
\end{equation}
where $\varrho(q)$ is the exponent introduced in \eqref{eq:rhoq}, namely
$\varrho(q)=\max\big\{\frac{q+1}{3q-4},\,2(3-q)\big\}$.
Observe that $\varrho(q)\uparrow\infty$ as $q\downarrow\frac43$: the closer $q$
is to the threshold, the higher the order of the $L^1$-moment that has to be
paid. Proposition~\ref{loguniformbounde} supplies $L^1$-moments of order $m$
precisely when the initial datum satisfies \eqref{eq:initialmoment} with that
$m$; this is why Assumption~\ref{init}\,\rm{(iv)} requires
$m\ge\varrho(q)$, and it is the only place where that requirement is used. See
Remark~\ref{rem:momentcost}.

Inserting \eqref{eq:CS-split} and \eqref{eq:GN-u} into
\eqref{eq:chem-weighted} and choosing $\varepsilon_0'>0$ so small that
$\frac{C_{u,v}}{4\varepsilon_0}\varepsilon_0'\le\frac{q r_u}{4}$, we obtain

\begin{align}
\frac12|\bunn(s)|_{L^2}^2-\frac12|u_0|_{L^2}^2
&+
\frac{q r_u}{2}\int_0^s\int_\CO
\bunn^{q-1}|\nabla\bunn|^2\,dx\,dr
\notag\\
&\le
C_{u,v}\varepsilon_0\int_0^s|\nabla\bvnn(r)|_{L^4}^4\,dr
+
C_{u,v}C_{\varepsilon_0,\CO}
\int_0^s\bigl(1+|\bunn(r)|_{L^1}^{\varrho(q)}\bigr)\,dr
\notag\\
&\quad
+C_u\int_0^s|\bunn(r)|_{L^2}^2\,dr
+
M_u(s),
\label{eq:u-est-final}
\end{align}
where $C_u:=C_{\mathcal S_1}+\frac{\sigma_u^2\Gamma_1^2}{2},$ and
\[
M_u(s):=\sigma_u\int_0^s\langle \bunn(r),\bunn(r)\,dW_1(r)\rangle .
\]

\smallskip

\noindent {\bf Step 2: The $L^{4}$-estimate for $\nabla \bvn$.}

Next, we apply It\^o's formula to the functional $\widetilde{\psi}(v)=\frac14|\nabla v|_{L^4}^4.$
Then, for $s\in[0,t\wedge\tau_n]$, we obtain
\begin{align}
\frac14|\nabla\bvnn(s)|_{L^4}^4-\frac14|\nabla v_0|_{L^4}^4
&=
\int_0^s
\big\langle |\nabla\bvnn(r)|^2\nabla\bvnn(r),
\nabla(r_v\Delta\bvnn(r)-\alpha\bvnn(r)+\beta\bunn(r)+\mathcal S_2\bvnn(r))
\big\rangle\,dr
\notag\\
&\quad
+M_v(s)
+
I_{\mathrm{corr}}(s),
\label{eq:v-ito-start}
\end{align}
where the martingale term is given by
\[
M_v(s):=
\sigma_v\int_0^s
\big\langle |\nabla\bvnn(r)|^2\nabla\bvnn(r),
\nabla(\bvnn(r)\,dW_2(r))
\big\rangle,
\]
and the It\^o correction term is defined by
\[
I_{\mathrm{corr}}(s)
:=
\frac12\sigma_v^2
\sum_{k\ge1}
\int_0^s
D^2 \widetilde{\psi}(\bvn(r))
\big[\bvn(r)\psi_k^{(2)},\,\bvn(r)\psi_k^{(2)}\big]
\,dr,
\]
with $\{\psi_k^{(2)}\}$ being an orthonormal basis associated with the covariance operator $Q_2$.

Moreover, the second Fr\'echet derivative satisfies
\[
D^2 \widetilde{\psi}(v)[h,h]
=
\int_\CO |\nabla v|^2|\nabla h|^2\,dx
+
2\int_\CO (\nabla v\cdot\nabla h)^2\,dx.
\]

Consequently, for every $\varepsilon_1>0$, there exists a constant
$C_{\varepsilon_1,\sigma_v,Q_2}>0$ such that
\begin{align}
I_{\mathrm{corr}}(s)
\le
\varepsilon_1
\int_0^s\int_\CO |\nabla|\nabla\bvnn(r)|^2|^2\,dx\,dr
+
C_{\varepsilon_1,\sigma_v,Q_2}
\int_0^s \bigl(1+|\nabla\bvnn(r)|_{L^4}^4\bigr)\,dr.
\label{eq:ito-correction-v}
\end{align}

\smallskip

\noindent
{\bf Step 2a: Estimating the drift terms.} We decompose the drift term into three parts: $I = I_1 + I_2 + I_3,$ where
\begin{align*}
I_1 = r_v\int_0^s
\langle |\nabla\bvnn|^2\nabla\bvnn,\nabla\Delta\bvnn\rangle\,dr, \quad I_2 = -\alpha\int_0^s
\langle |\nabla\bvnn|^2\nabla\bvnn,\nabla\bvnn\rangle\,dr, \quad I_3 = \beta\int_0^s
\langle |\nabla\bvnn|^2\nabla\bvnn,\nabla\bunn\rangle\,dr.
\end{align*}

\smallskip

\noindent \textbf{Estimate of $I_1$.} \ We use the identity
\[
\nabla\bvnn\cdot\nabla(\Delta\bvnn)
=
\frac12\Delta|\nabla\bvnn|^2
-
|D^2\bvnn|^2\,,
\]
where $D^2 \bvnn$ denotes the Hessian matrix of $\bvnn$. Hence,
\begin{align*}
I_1
&=
r_v\int_0^s\int_\CO
|\nabla\bvnn|^2
\left(
\frac12\Delta|\nabla\bvnn|^2
-
|D^2\bvnn|^2
\right)
dx\,dr.
\end{align*}
Splitting this term yields
\begin{align*}
I_1
&=
\frac{r_v}{2}\int_0^s\int_\CO
|\nabla\bvnn|^2\Delta|\nabla\bvnn|^2\,dx\,dr
-
r_v\int_0^s\int_\CO
|\nabla\bvnn|^2|D^2\bvnn|^2\,dx\,dr.
\end{align*}
Integrating by parts on $\mathbb{T}^2$, where no boundary term arises,
\begin{align*}
\int_\CO |\nabla\bvnn|^2 \Delta|\nabla\bvnn|^2\,dx
&=
-\int_\CO \big|\nabla|\nabla\bvnn|^2\big|^2\,dx .
\end{align*}
Therefore,
\begin{align*}
I_1
&=
-\frac{r_v}{2}\int_0^s\int_\CO
|\nabla|\nabla\bvnn|^2|^2\,dx\,dr
- r_v\int_0^s\int_\CO |\nabla\bvnn|^2|D^2\bvnn|^2\,dx\,dr .
\end{align*}

\smallskip

\noindent \textbf{Estimate of $I_2$.} We observe that
\[
I_2
=
-\alpha\int_0^s \int_\CO |\nabla\bvnn|^4\,dx\,dr.
\]

\smallskip

\noindent \textbf{Estimate of $I_3$.}  We write
\[
I_3
=
\beta\int_0^s
\int_\CO
|\nabla\bvnn|^2\nabla\bvnn\cdot\nabla\bunn\,dx\,dr.
\]
Using integration by parts,
\begin{align*}
I_3
&=
-\beta\int_0^s
\int_\CO
\bunn\,\Div\big(|\nabla\bvnn|^2\nabla\bvnn\big)\,dx\,dr.
\end{align*}
Since
\[
\Div\big(|\nabla\bvnn|^2\nabla\bvnn\big)
=
\nabla|\nabla\bvnn|^2\cdot\nabla\bvnn
+
|\nabla\bvnn|^2\Delta\bvnn,
\]
we obtain
\[
I_3
=
\int_0^s T_2(r)\,dr
+
\int_0^s T_3(r)\,dr,
\]
where
\[
T_2(r) = -\beta\int_\CO \bunn\,\nabla\bvnn\cdot\nabla|\nabla\bvnn|^2\,dx, \qquad T_3(r) =
-\beta\int_\CO \bunn\,|\nabla\bvnn|^2\Delta\bvnn\,dx.
\]

\noindent
Combining the above estimates, we obtain
\begin{align}
\frac14|\nabla\bvnn(s)|_{L^4}^4
-
\frac14|\nabla v_0|_{L^4}^4
&+
\frac{r_v}{2}\int_0^s\int_\CO
|\nabla|\nabla\bvnn|^2|^2\,dx\,dr
\nonumber\\
&+
\alpha\int_0^s|\nabla\bvnn(r)|_{L^4}^4\,dr
+
r_v\int_0^s\int_\CO
|\nabla\bvnn|^2|D^2\bvnn|^2\,dx\,dr
\nonumber\\
&= \int_0^s T_2(r)\,dr
+ \int_0^s T_3(r)\,dr + I_{\mathrm{corr}}(s)
+ M_v(s).
\label{eq:v-before-T-final}
\end{align}

\smallskip

\noindent \textbf{Step 2b: Estimates of $T_2,T_3$.} \ Using Young's inequality,
\[
|T_2(r)|
\le
\frac{r_v}{8}\int_\CO|\nabla|\nabla\bvnn|^2|^2\,dx
+
\frac{2\beta^2}{r_v}|\bunn\nabla\bvnn|_{L^2}^2,
\]
and
\[
|T_3(r)|
\le
\frac{r_v}{2}\int_\CO|\nabla\bvnn|^2|D^2\bvnn|^2\,dx
+
\frac{\beta^2}{r_v}|\bunn\nabla\bvnn|_{L^2}^2.
\]

\smallskip

\noindent
Combining these estimates with \eqref{eq:ito-correction-v}, and choosing $\varepsilon_1\le \frac{r_v}{8},$ we obtain
\begin{align}
\frac14|\nabla\bvnn(s)|_{L^4}^4-\frac14|\nabla v_0|_{L^4}^4
&+
\frac{3r_v}{8}\int_0^s\int_\CO|\nabla|\nabla\bvnn|^2|^2\,dx\,dr
\notag\\
&+
\alpha\int_0^s|\nabla\bvnn(r)|_{L^4}^4\,dr
+
\frac{r_v}{2}\int_0^s\int_\CO|\nabla\bvnn|^2|D^2\bvnn|^2\,dx\,dr
\notag\\
&\le
c_v\int_0^s\bigl(1+|\nabla\bvnn(r)|_{L^4}^4\bigr)\,dr
+
c_{\beta} \int_0^s|\bunn(r)\nabla\bvnn(r)|_{L^2}^2\,dr
+
M_v(s),
\label{eq:v-est-final}
\end{align}
where the constants $c_v:=C_{\varepsilon_1,\sigma_v,Q_2}$ and $c_{\beta} :=\frac{3\beta^2}{r_v}.$

\smallskip

\noindent {\bf Step 2c: Estimate of $|\bun\nabla\bvn|_{L^2}^2$.}
We now estimate the mixed term. Let $f:=|\nabla\bvnn|^2$ and, as in Step~1b,
$g:=\bunn^{\frac{q+1}{2}}$. The exponent $\frac83$ used in the classical
argument is not optimal; we therefore keep it free. Fix
\begin{equation}
\label{eq:mu2}
\mu_2\in\Big(2,\ \tfrac{4}{(3-q)^+}\Big),
\qquad
p:=\frac{\mu_2}{\mu_2-2}\in(2,\infty),
\end{equation}
where $\frac{4}{(3-q)^+}:=+\infty$ for $q\ge3$; the interval in \eqref{eq:mu2}
is non-empty precisely when $q>1$, and $\mu_2=\frac83$ (that is, $p=4$) is
admissible exactly when $q>\frac32$. By H\"older's inequality with the pair
$\big(L^{\frac{\mu_2}{2}},L^{p}\big)$,
\[
|\bunn\nabla\bvnn|_{L^2}^2
=
\int_\CO \bunn^2 f\,dx
\le
|\bunn|_{L^{\mu_2}}^2\,|f|_{L^{p}} .
\]
By the two-dimensional Gagliardo--Nirenberg inequality,
\[
|f|_{L^{p}}
\le
C_{GN}\,|\nabla f|_{L^2}^{1-\frac2p}\,|f|_{L^2}^{\frac2p}
+
C_{GN}\,|f|_{L^2},
\]
and $|f|_{L^2}=|\nabla\bvnn|_{L^4}^2$. Applying Young's inequality twice --- the
exponent carried by the factor $|\bunn|_{L^{\mu_2}}^2$ is $2$, independently of
$p$ --- we obtain, for every $\varepsilon_2>0$,
\begin{align}
|\bunn\nabla\bvnn|_{L^2}^2
&\le
\varepsilon_2 |\nabla|\nabla\bvnn|^2 |_{L^2}^2
+
\varepsilon_2|\nabla\bvnn|_{L^4}^4
+
C_{\varepsilon_2,p}\,|\bunn|_{L^{\mu_2}}^{4},
\label{eq:mixed-term-1}
\end{align}
which replaces the earlier estimate with $\rho>4$ and $\mu_2=\frac83$.

We next control $|\bunn|_{L^{\mu_2}}^{4}$ by Lemma~\ref{lem:GNabsorb}, applied
with
\[
p:=q+1,\qquad \mu:=\mu_2,\qquad \kappa:=4 .
\]
The corresponding quantity $\Lambda$ is
\[
\Lambda_2
=
\Big(1-\frac1{\mu_2}\Big)\frac{8}{q+1},
\qquad\mbox{and}\qquad
\Lambda_2<2
\iff
1-\frac1{\mu_2}<\frac{q+1}{4}
\iff
\mu_2<\frac{4}{(3-q)^+},
\]
which is exactly the second condition in \eqref{eq:mu2}. Hence, for every
$\varepsilon_3>0$,
\begin{equation}
\label{eq:GN-u2}
|\bunn|_{L^{\mu_2}}^{4}
\le
\varepsilon_3\int_\CO \bunn^{q-1}|\nabla\bunn|^2\,dx
+
C_{\varepsilon_3}\Big(1+|\bunn|_{L^1}^{\lambda}\Big),
\qquad
\lambda:=\max\Big\{\frac{4}{\mu_2}\cdot\frac{2}{2-\Lambda_2},\,4\Big\}.
\end{equation}
Note that, in contrast to the classical argument, no interpolation between
$L^1$ and $L^{r}$ with $r>\frac83$ and no Sobolev embedding of
$H^\theta_{q+1}(\CO)$ is required here: the porous-medium dissipation is used
directly. Integrating \eqref{eq:mixed-term-1} and \eqref{eq:GN-u2} over
$(0,s)$, we obtain

\begin{align}
\int_0^s|\bunn(r)\nabla\bvnn(r)|_{L^2}^2\,dr
&\le
\varepsilon_2\int_0^s\int_\CO|\nabla|\nabla\bvnn|^2|^2\,dx\,dr
+
\varepsilon_2\int_0^s|\nabla\bvnn(r)|_{L^4}^4\,dr
\notag\\
&\quad
+\varepsilon_3\int_0^s\int_\CO\bunn^{q-1}|\nabla\bunn|^2\,dx\,dr
+ C_{\varepsilon_2,\varepsilon_3}
\int_0^s\bigl(1+|\bunn(r)|_{L^1}^{\lambda}\bigr)\,dr.
\label{eq:mixed-term-final}
\end{align}

\noindent
\paragraph{\bf Step 3: Combining the estimates.}

Adding \eqref{eq:u-est-final} and \eqref{eq:v-est-final}, and using
\eqref{eq:mixed-term-final}, we choose $\varepsilon_0,\varepsilon_2,\varepsilon_3>0$
sufficiently small so that all dissipative terms can be absorbed into the left-hand side.
This yields
\begin{align}
Y(s)+\mathcal D(s)
&\le
Y(0)
+
\widetilde{C}_1 \int_0^s \bigl(1+|\bunn(r)|_{L^1}^{\lambda}\bigr)\,dr
+
\widetilde{C}_2 \int_0^s Y(r)\,dr
+
M_u(s)+M_v(s),
\label{eq:combined-before-bdg}
\end{align}
where
\[
Y(s):=\frac12|\bunn(s)|_{L^2}^2+\frac14|\nabla\bvnn(s)|_{L^4}^4,
\]
and
\begin{align*}
\mathcal D(s):={}&
\frac{q r_u}{4}\int_0^s\int_\CO\bunn^{q-1}|\nabla\bunn|^2\,dx\,dr
+
\frac{r_v}{8}\int_0^s\int_\CO|\nabla|\nabla\bvnn|^2|^2\,dx\,dr
\\
&+
\alpha\int_0^s|\nabla\bvnn(r)|_{L^4}^4\,dr
+
\frac{r_v}{4}\int_0^s\int_\CO|\nabla\bvnn|^2|D^2\bvnn|^2\,dx\,dr.
\end{align*}
Here one may take
\[
\widetilde{C}_1 :=C_{u,v}C_{\varepsilon_0,\CO} + c_v + c_{\beta} C_{\varepsilon_2,\varepsilon_3} +1,
\qquad
\widetilde{C}_2 :=2C_u+4c_v+1.
\]

Taking the supremum over \(s\in[0,t\wedge\tau_n]\), expectation, and using the Burkholder--Davis--Gundy inequality, we obtain
\begin{align}
\EE\Big[\sup_{0\le s\le t\wedge\tau_n}Y(s)\Big]
+\EE\mathcal D(t\wedge\tau_n)
&\le
2\EE Y(0)
+
2 \widetilde{C}_1 
\EE\int_0^t \bigl(1+|\bunn(r)|_{L^1}^{\lambda}\bigr)\,dr
\notag\\
&\quad
+
2 \widetilde{C}_2 \int_0^t
\EE\Big[\sup_{0\le r\le s\wedge\tau_n}Y(r)\Big]\,ds
\notag\\
&\quad
+2\EE\Big[\sup_{0\le s\le t\wedge\tau_n}|M_u(s)|\Big]
+2\EE\Big[\sup_{0\le s\le t\wedge\tau_n}|M_v(s)|\Big].
\label{eq:before-bdg-final}
\end{align}

\smallskip

\noindent
{\bf Step 3a:  Estimate of the martingale terms.} \ Recall that
\[
M_u(s)
=
\sigma_u \int_0^s \langle \bunn(r), \bunn(r)\,dW_1(r)\rangle,
\qquad
M_v(s)
=
\int_0^s \int_\CO |\nabla\bvnn(r,x)|^4\,dx\, dW_2(r).
\]
By the Burkholder--Davis--Gundy inequality, there exists a constant $C>0$ such that
\begin{align*}
\EE\Big[\sup_{0\le s\le t\wedge\tau_n}|M_u(s)|\Big]
&\le
C\,\EE\Big[\Big(\int_0^{t\wedge\tau_n}|\bunn(r)|_{L^2}^4\,dr\Big)^{1/2}\Big],\\
\EE\Big[\sup_{0\le s\le t\wedge\tau_n}|M_v(s)|\Big]
&\le
C\,\EE\Big[\Big(\int_0^{t\wedge\tau_n}|\nabla\bvnn(r)|_{L^4}^8\,dr\Big)^{1/2}\Big].
\end{align*}

Recalling that $Y(r)=\tfrac12|\bunn(r)|_{L^2}^2+\tfrac14|\nabla\bvnn(r)|_{L^4}^4,$ we infer
\[
|\bunn(r)|_{L^2}^4+|\nabla\bvnn(r)|_{L^4}^8 \le C\,Y(r)^2.
\]
Hence,
\[
\EE\Big[\sup_{0\le s\le t\wedge\tau_n}|M_u(s)|\Big]
+
\EE\Big[\sup_{0\le s\le t\wedge\tau_n}|M_v(s)|\Big]
\le
C\,\EE\Big[\Big(\int_0^t Y(r)^2\,dr\Big)^{1/2}\Big].
\]
Using
\[
\int_0^t Y(r)^2\,dr
\le
\sup_{0\le r\le t}Y(r)\int_0^t Y(r)\,dr,
\]
and Young's inequality, for every $\eta>0$,
we obtain
\[
2\EE\Big[\sup_{0\le s\le t\wedge\tau_n}|M_u(s)|\Big]
+
2\EE\Big[\sup_{0\le s\le t\wedge\tau_n}|M_v(s)|\Big]
\le
\eta\,\EE\Big[\sup_{0\le s\le t\wedge\tau_n}Y(s)\Big]
+
C_\eta\int_0^t
\EE\Big[\sup_{0\le r\le s\wedge\tau_n}Y(r)\Big]\,ds.
\]

Choosing $\eta=\frac12$ and absorbing the first term into the left-hand side, we obtain
\[
Z(t)
\le
4\EE Y(0)
+
4 \widetilde{C}_1 
\EE\int_0^t \bigl(1+|\bunn(r)|_{L^1}^{\lambda}\bigr)\,dr
+
\widetilde{C}_3 \int_0^t Z(s)\,ds,
\]
where
\[
Z(t):=
\EE\Big[\sup_{0\le s\le t\wedge\tau_n}Y(s)\Big]
+\EE\mathcal D(t\wedge\tau_n),
\qquad
\widetilde{C}_3 :=4\widetilde{C}_2 + 2C_\eta.
\]

\noindent
By Proposition \ref{loguniformbounde}, we have
\[
L_\lambda(T):=
\sup_{n\in\NN}\sup_{0\le r\le T}\EE |\bunn(r)|_{L^1}^{\lambda}<\infty.
\]
Therefore,
\[
\EE\int_0^t \bigl(1+|\bunn(r)|_{L^1}^{\lambda}\bigr)\,dr
\le
t + T L_\lambda(T)
\le
T\bigl(1+L_\lambda(T)\bigr).
\]
Consequently,
\[
Z(t)
\le
4\EE Y(0)
+
4 \widetilde{C}_1 T\bigl(1+L_\lambda(T)\bigr)
+
\widetilde{C}_3 \int_0^t Z(s)\,ds.
\]
By Gr\"onwall's lemma,
\[
Z(t)
\le
\Big[
4\EE Y(0)
+
4 \widetilde{C}_1 T\bigl(1+L_\lambda(T)\bigr)
\Big]e^{\widetilde{C}_3 t}.
\]
Since $Y(0)=\frac12|u_0|_{L^2}^2+\frac14|\nabla v_0|_{L^4}^4,$ we obtain
\[
Z(t)
\le
a_1 e^{a_2 t}
\left\{
1+\frac12\EE|u_0|_{L^2}^2
+\frac14\EE|\nabla v_0|_{L^4}^4
\right\},
\]
where the constants $a_2:=\widetilde{C}_3 = 2 C_u + 4 c_v + 1 + 2 C_\eta,$ and $a_1:=4\max\Big\{1,\widetilde{C}_1 T\bigl(1+L_\lambda(T)\bigr)\Big\}.$ This concludes the proof.
\end{proof}

\bigskip

\section{Concluding remarks and open problems}
\label{sec:conclusion}

We have established the existence of global probabilistic weak solutions of the stochastic
Keller--Segel system with porous-medium diffusion \eqref{sys1noise} on
$\mathbb{T}^2$ for every diffusion exponent $q>\frac43$, with no upper
restriction on $q$, under multiplicative Stratonovich noise
(Theorem~\ref{main.martingal}). The solutions are non-negative
(Proposition~\ref{prop:nonneg}) and satisfy the uniform energy and entropy
estimates of Propositions~\ref{uniformbound} and
\ref{loguniformbounde}. The proof combines variational techniques for the
stochastic porous-medium equation, semigroup and maximal-regularity methods for
the chemoattractant equation, and a Schauder--Tychonoff type fixed-point
argument at the level of laws.

Several interesting questions remain open.

\smallskip

\noindent\textbf{(1) The range $1<q\le\frac43$.}
As discussed in Section~\ref{sec:intro-range}, every $q>1$ is subcritical in
two dimensions. However, our proof requires
$$
\Lambda=\frac{10-4q}{q+1}<2\,,
$$
which is equivalent to $q>\frac43$. This restriction originates from the absorption argument in
Step~1b of the proof of Proposition~\ref{uniformbound}. Extending the analysis
to the remaining range $1<q\le\frac43$ requires a different treatment of
$\int_\CO u^{3-q}|\nabla v|^2$, or possibly additional smallness or mass
assumptions analogous to those in the deterministic theory.

\smallskip

\noindent\textbf{(2) Uniqueness and probabilistically strong solutions.}
Uniqueness remains open because the chemotactic term destroys the monotonicity
of the porous-medium operator, preventing the application of the
Yamada--Watanabe principle. On the other hand, owing to the linear
multiplicative Stratonovich noise, the transformation
$u=e^{\mu_1}\tilde u$, $v=e^{\mu_2}\tilde v$ formally converts the problem into
a random quasilinear Keller--Segel system. Establishing pathwise uniqueness for
this transformed equation would provide a natural route towards
probabilistically strong solutions.

\smallskip

\noindent\textbf{(3) Bounded domains with no-flux boundary conditions.}
The periodic setting is adopted because it admits the explicit spectral
realisation of the noise from Example~\ref{ex:noiserealisation} and eliminates
boundary contributions in the a priori estimates. We expect the argument to
extend to bounded $C^2$ domains with homogeneous Neumann boundary conditions,
the principal additional difficulty being the control of the boundary term
arising from the integration by parts in Proposition~\ref{uniformbound}.

\smallskip

\noindent\textbf{(4) Sharpness of the moment condition.}
Assumption~\ref{init}\,\rm{(iv)} requires
$$
m\ge\varrho(q)=\max\Big\{\frac{q+1}{3q-4},2(3-q) \Big\},
$$
which diverges as
$q\downarrow\frac43$; see Remark~\ref{rem:momentcost}. Since this condition
enters only through the $L^1$-moment estimate used in the absorption argument,
its optimality remains an interesting open question.

\smallskip

\noindent\textbf{(5) Long-time behaviour and the critical exponent.}
The estimates obtained here are uniform only on bounded time intervals.
The existence of invariant measures for \eqref{sys1noise} remains open; for the
stochastic porous-medium equation without chemotactic coupling, we refer to
\cite{roeckner}. Another natural direction is the critical case
$q=q_c=1$, where the deterministic Keller--Segel system exhibits the
critical-mass phenomenon recalled in Section~\ref{sec:intro-range}. Whether the
multiplicative Stratonovich noise considered here modifies this threshold is an
interesting question for future investigation.

\bigskip

\appendix

\section{Stochastic integral and multiplication operator estimates}
\label{Appendix_A_noise}

In this appendix we collect several standard estimates for stochastic
integrals that are used throughout the paper. Let $\mathcal H$ be a
separable Hilbert space with orthonormal basis
$\{\psi_k\}_{k\in\mathbb I}$ and let
$W=\{W(t)\}_{t\ge0}$ be a cylindrical Wiener process on $\mathcal H$,
which admits the representation $W(t)=\sum_{k\in\mathbb I}\psi_k\,\beta_k(t),$ where $\{\beta_k\}_{k\in\mathbb I}$ are independent standard Brownian
motions.

For a Banach space $E$, denote by
$L_\gamma(\mathcal H,E)$ the space of $\gamma$--radonifying operators
from $\mathcal H$ to $E$. If $E$ is a Hilbert space,
$L_\gamma(\mathcal H,E)$ coincides with the space of Hilbert--Schmidt
operators.

Let
\[
Y(t)=\int_0^t\xi(s)\,dW(s),
\qquad
\xi\in
\mathcal M^2_\mathfrak A
(0,T;L_\gamma(\mathcal H,E)).
\]
Then the Burkholder--Davis--Gundy inequality asserts that, for every
$p\ge1$,
\begin{equation}\label{BDG}
\EE\Big[\sup_{0\le t\le T}|Y(t)|_E^p\Big]
\le
C_p
\EE
\Big(
\int_0^T
|\xi(s)|_{L_\gamma(\mathcal H,E)}^2\,ds
\Big)^{p/2}.
\end{equation}

Throughout the paper the integrand $\xi$ is given by the multiplication
operator $m(u):\mathcal H\rightarrow E, \ m(u)\psi=u\psi.$ The following estimates are repeatedly used.

\smallskip

\noindent \textbf{(i) The case $E=H^{-1}_2(\CO)$.}
For every $\delta>0$,
\begin{equation}\label{BGI1}
|m(u)|_{L_\gamma(\mathcal H,H^{-1}_2)}^2
\le
\sum_{k\in\mathbb I}
|u\psi_k|_{H^{-1}_2}^2
\le
|u|_{H^\delta_2}^2
\sum_{k\in\mathbb I}
|\psi_k|_{L^2}^2 .
\end{equation}
Using interpolation together with Young's inequality, we obtain that,
for every $\varepsilon>0$,
\begin{equation}\label{BGI1int}
|m(u)|_{L_\gamma(\mathcal H,H^{-1}_2)}^2
\le
\varepsilon
|u|_{H^1_2}^2
+
C(\varepsilon)
|u|_{H^{-1}_2}^2
\sum_{k\in\mathbb I}
|\psi_k|_{H^\delta_2}^2 .
\end{equation}

\smallskip

\noindent \textbf{(ii) The case $E=L^2(\CO)$.}
For any $p_1,p_2>2$ satisfying $\frac1{p_1}+\frac1{p_2}\ge\frac12,$ we have
\[
|m(u)|_{L_\gamma(\mathcal H,L^2)}^2
\le
\sum_{k\in\mathbb I}
|u\psi_k|_{L^2}^2
\le
|u|_{L^{p_1}}^2
\sum_{k\in\mathbb I}
|\psi_k|_{L^{p_2}}^2 .
\]
Consequently, by Sobolev embedding, interpolation and Young's
inequality, for every $\varepsilon>0$,
\begin{equation}\label{BGI2}
|m(u)|_{L_\gamma(\mathcal H,L^2)}^2
\le
\varepsilon
|u|_{H^1_2}^2
+
C(\varepsilon)
|u|_{H^{-1}_2}^2
\sum_{k\in\mathbb I}
|\psi_k|_{L^{p_2}}^2 .
\end{equation}

\smallskip

\noindent \textbf{(iii) The case
$E=X_{\frac12}=H^{\frac{2}{\porous+1}}_{\porous+1}(\CO)$.}
This is the space in which the chemoattractant equation is solved in
Proposition~\ref{existencev}, and the estimate below is the one used there.
Recall that in two dimensions the Sobolev embedding
$H^{s_1}_{p_1}(\CO)\hookrightarrow H^{s_2}_{p_2}(\CO)$ holds whenever
$s_1-\frac2{p_1}\ge s_2-\frac2{p_2}$ and $s_1\ge s_2$. Applying this with
$(s_1,p_1)=(2,2)$ and $(s_2,p_2)=\big(\frac2{q+1},q+1\big)$, for which
\[
2-\frac22=1
\ \ge\
\frac{2}{q+1}-\frac{2}{q+1}=0 ,
\]
we obtain, for every $q>1$,
\begin{equation}
\label{eq:H22embed}
H^2_2(\CO)\hookrightarrow H^{\frac{2}{q+1}}_{q+1}(\CO)
\qquad\mbox{and}\qquad
H^2_2(\CO)\hookrightarrow C^{\alpha}(\overline\CO)
\quad\mbox{for every }\alpha<1 .
\end{equation}
Fix $\alpha\in\big(\frac2{q+1},1\big)$, which is possible precisely because
$q>1$. Since $C^\alpha(\overline\CO)$ is a pointwise multiplier on
$H^{s}_{p}(\CO)$ for $0<s<\alpha$ and $1<p<\infty$ (see, e.g.,
\cite{runst}), we get
\[
\big|v\,\psi_k\big|_{H^{\frac{2}{q+1}}_{q+1}}
\le
C\,\big|v\big|_{H^{\frac{2}{q+1}}_{q+1}}\,
\big|\psi_k\big|_{C^{\alpha}(\overline\CO)}
\le
C\,\big|v\big|_{X_{\frac12}}\,
\big|\psi_k\big|_{H^2_2} ,
\]
and therefore
\begin{equation}\label{BGI5}
\big|m(v)\big|_{L_\gamma(\calH_2,X_{\frac12})}^2
\le
\sum_{k\in\mathbb I}
\big|v\,\psi_k\big|_{H^{\frac{2}{q+1}}_{q+1}}^2
\le
C\,\big|v\big|_{X_{\frac12}}^{2}
\sum_{k\in\mathbb I}\big|\psi_k\big|_{H^2_2}^{2} .
\end{equation}
The last sum is finite by Assumption~\ref{wiener1}, which states precisely that
the embedding $\calH_2\hookrightarrow H^2_2(\CO)$ is Hilbert--Schmidt. Since
$B(v)=\sigma_v\,m(v)$, estimate \eqref{BGI5} gives
\[
\big|B(v)\big|_{L_\gamma(\calH_2,X_{\frac12})}
\le
C\,\sigma_v\,\big|v\big|_{X_{\frac12}} ,
\]
which is the bound invoked in Proposition~\ref{existencev}. We note that
\eqref{BGI5} is linear in $|v|_{X_{1/2}}$, so that it is used there in
conjunction with a Gronwall argument rather than by absorption.

\section{Pointwise multiplication}\label{app:multiplication}

In the proofs of the continuity and compactness results we repeatedly use
the following multiplication theorem for Triebel--Lizorkin spaces. Since
this result is standard, we state it here for convenience and refer to
Runst and Sickel~\cite[Theorem~2, p.~171]{runst} for the proof and
the definition of the function spaces involved.

\begin{theorem}[Runst--Sickel]\label{RSaa}
Let $1<p<\infty$, $q,q_1,q_2\ge1$, and let
$s_1<0<s_2$. Assume that \\
(i) $s_1+s_2>0$, \ (ii) $\displaystyle
\frac1p\le
\frac1{p_1}+\frac1{p_2},
$ \ (iii) $\frac1p>
\frac1{p_1} +\frac1d
\left(
\frac1{p_2}-s_2
\right)_+,$ \ (iv) $s_1+s_2>
\frac d{p_1}
+\frac d{p_2}
-d,$ \ (v) $q\ge q_1$. Then, $F^{s_1}_{p,q_1}(\mathbb R^d)
\cdot
F^{s_2}_{p,q_2}(\mathbb R^d)
\hookrightarrow
F^{s_1}_{p,q}(\mathbb R^d).$
\end{theorem}

\section{Technical estimates}\label{app:technical}

In this appendix we collect several auxiliary estimates that are used in
the compactness and entropy arguments.

\begin{lemma}[Gagliardo--Nirenberg absorption]\label{lem:GNabsorb}
Let $\CO\subset\RR^2$ be a bounded domain with Lipschitz boundary, let $p>1$,
and let $w\ge0$ be measurable with $g:=w^{\frac{p}{2}}\in H^1_2(\CO).$ Let $\mu>1$ and $\kappa>0$ and set
\begin{equation}
\label{eq:Lambda-def}
\Lambda:=\Big(1-\frac1\mu\Big)\frac{2\kappa}{p}.
\end{equation}
If $\Lambda<2$, then for every $\varepsilon>0$ there exists a constant
$C_\varepsilon=C_\varepsilon(q,\mu,\kappa,\CO)>0$ such that
\begin{equation}
\label{eq:GNabsorb}
|w|_{L^\mu}^{\kappa}
\le
\varepsilon\,\|\nabla g\|_{L^2}^2
+
C_\varepsilon\Big(1+|w|_{L^1}^{\varrho}\Big),
\qquad
\varrho:=\max\Big\{\frac{\kappa}{\mu}\cdot\frac{2}{2-\Lambda},\ \kappa\Big\}.
\end{equation}
Equivalently, since
\[
\|\nabla g\|_{L^2}^2=\frac{p^2}{4}\int_\CO w^{p-2}|\nabla w|^2\,dx ,
\]
the left-hand side of \eqref{eq:GNabsorb} is absorbed, at the cost of a power of
the $L^1$-mass, by the porous-medium dissipation generated by the
$L^2$-estimate when $p=q+1$, and by the one generated by the entropy estimate
when $p=q$.
\end{lemma}

\begin{proof}
Put $s:=\frac{2}{p}$ and $k:=\frac{2\mu}{p}$, so that
\[
|g|_{L^s}^{s}=\int_\CO w\,dx=|w|_{L^1},
\qquad
|g|_{L^k}^{k}=\int_\CO w^{\mu}\,dx=|w|_{L^\mu}^{\mu}.
\]
Since $\mu>1$ we have $k>s$. By the Gagliardo--Nirenberg inequality in dimension
$d=2$ on a bounded Lipschitz domain,
\begin{equation}
\label{eq:GNaux}
|g|_{L^k}
\le
C\,\|\nabla g\|_{L^2}^{\,a}\,|g|_{L^s}^{\,1-a}
+
C\,|g|_{L^s},
\qquad
1-a=\frac{s}{k}=\frac1\mu ,
\end{equation}
(if $p\le2$ then $s\ge1$ and \eqref{eq:GNaux} is the classical
Gagliardo--Nirenberg inequality), where we used that in two dimensions the interpolation relation
$\frac1k=a\big(\frac12-\frac12\big)+\frac{1-a}{s}$ reduces to
$\frac1k=\frac{1-a}{s}$. We stress that for $p>2$ the inequality \eqref{eq:GNaux} is applied with an
exponent $s=\frac2p\in(0,1)$; this is the form of the Gagliardo--Nirenberg inequality
--- valid on bounded domains thanks to the additive lower-order term --- which
is standard in the analysis of degenerate Keller--Segel systems, see
Sugiyama \cite{Sugiyama2006SubcriticalSupercritical,Sugiyama2007TimeGlobalDegenerate} and Ishida and Yokota \cite{IshidaYokota2012WeakSolutions}.

Raising \eqref{eq:GNaux} to the power $\frac{2\kappa}{p}$ and using
$|w|_{L^\mu}^{\kappa}=|g|_{L^k}^{\frac{2\kappa}{p}}$ together with
$|g|_{L^s}=|w|_{L^1}^{\frac{p}{2}}$, we obtain
\[
|w|_{L^\mu}^{\kappa}
\le
C\,\|\nabla g\|_{L^2}^{\,\Lambda}\,|w|_{L^1}^{\frac{\kappa}{\mu}}
+
C\,|w|_{L^1}^{\kappa},
\]
with $\Lambda=a\frac{2\kappa}{p}=\big(1-\frac1\mu\big)\frac{2\kappa}{p}$ as
in \eqref{eq:Lambda-def}. Since $\Lambda<2$, Young's inequality with the
exponents $\frac{2}{\Lambda}$ and $\frac{2}{2-\Lambda}$ yields, for every
$\varepsilon>0$,
\[
C\,\|\nabla g\|_{L^2}^{\,\Lambda}\,|w|_{L^1}^{\frac{\kappa}{\mu}}
\le
\varepsilon\,\|\nabla g\|_{L^2}^2
+
C_\varepsilon\,|w|_{L^1}^{\frac{\kappa}{\mu}\cdot\frac{2}{2-\Lambda}},
\]
which gives \eqref{eq:GNabsorb}.
\end{proof}

\begin{remark}\label{rem:GNsharp}
The condition $\Lambda<2$ is the only restriction on the exponents, and it is
where the threshold $q>\frac43$ of Theorem~\ref{main.martingal} originates. In
the application of Step~1b of the proof of Proposition~\ref{uniformbound} one has
$p=q+1$ and $\kappa=\mu=2(3-q)$, so that $\Lambda=\frac{10-4q}{q+1}$ and $\Lambda<2$ if and
only if $q>\frac43$. If, instead of the Cauchy--Schwarz inequality, one uses
H\"older's inequality with a free exponent $a\in(1,2)$ and estimates
$|f|_{L^{a'}}$ by the Gagliardo--Nirenberg inequality, then
$\mu=(3-q)a$ and $\kappa=2(3-q)$, and the condition $\Lambda<2$ becomes
\[
\Big(1-\frac{1}{(3-q)a}\Big)\frac{4(3-q)}{q+1}<2 ,
\]
which, letting $a\downarrow1$, is satisfied for every $q>1$. In that regime,
however, the exponent $\varrho$ in \eqref{eq:GNabsorb} tends to infinity and the
leftover terms in the stochastic Gronwall argument of
Proposition~\ref{uniformbound} degenerate into products of two unknowns; making
this rigorous therefore requires a different argument, and we do not pursue it
here. Closing the remaining gap $1<q\le\frac43$ is the main open problem left by
this work.
\end{remark}

\begin{proposition}[Fractional Sobolev estimate]
\label{klausmeier}
Let $p>1$ and $\theta\in\big(0,\frac2p\big)$. Then there exists a constant
$C=C(p,\theta,\CO)>0$ such that, for every measurable $w\ge0$ with
$w^{p/2}\in H^1_2(\CO)$,
\begin{equation}
\label{eq:klausmeier-general}
\|w\|_{H^\theta_{p}(\CO)}^{p}
\le
C\,\big\|w^{p/2}\big\|_{H^1_2(\CO)}^{2}
=
C
\left(
\frac{p^2}{4}
\int_\CO
w^{p-2}|\nabla w|^2\,dx
+
\int_\CO w^{p}\,dx
\right).
\end{equation}
In particular, the following two special cases will be used.
\begin{enumerate}[label=\rm(\roman*)]
\item\label{klausmeier-entropy}
\emph{(Entropy form, $p=q$.)}
For every $\theta\in\big(0,\frac2q\big)$ there is $C_\theta>0$ such that
\begin{equation}
\label{eq:klausmeier-entropy}
\|w\|_{H^\theta_{q}(\CO)}^{q}
\le
C_\theta
\left(
1+\phi(w)
+
\int_\CO
w^{q-2}|\nabla w|^2\,dx
\right),
\qquad
\phi(w)=\int_\CO(w\ln w-w)\,dx .
\end{equation}
\item\label{klausmeier-energy}
\emph{(Energy form, $p=q+1$.)}
For every $\theta\in\big(0,\frac2{q+1}\big)$ there is $C_\theta>0$ such that
\[
\|w\|_{H^\theta_{q+1}(\CO)}^{q+1}
\le
C_\theta
\left(
\int_\CO
w^{q-1}|\nabla w|^2\,dx
+
\|w\|_{L^{q+1}}^{q+1}
\right).
\]
\end{enumerate}
\end{proposition}

\begin{remark}
The distinction between the two cases matters, because the two a~priori
estimates of this paper produce \emph{different} dissipation terms: the entropy
estimate of Proposition~\ref{loguniformbounde} generates
$\int_\CO w^{q-2}|\nabla w|^2\,dx=\frac{4}{q^2}\|\nabla w^{q/2}\|_{L^2}^2$,
whereas the $L^2$-estimate of Proposition~\ref{uniformbound} generates
$\int_\CO w^{q-1}|\nabla w|^2\,dx=\frac{4}{(q+1)^2}\|\nabla w^{(q+1)/2}\|_{L^2}^2$.
Both are used in Section~\ref{app:uniform_bound}, and the form
\ref{klausmeier-entropy} is the one matching the entropy dissipation there.
\end{remark}

\begin{proof}
Set $G:=w^{p/2}$, so that
\[
\nabla G=\frac p2\,w^{\frac p2-1}\nabla w,
\qquad
\|\nabla G\|_{L^2}^2=\frac{p^2}{4}\int_\CO w^{p-2}|\nabla w|^2\,dx,
\qquad
\|G\|_{L^2}^2=\int_\CO w^{p}\,dx ,
\]
which is the identity written on the right-hand side of
\eqref{eq:klausmeier-general}. By the fractional chain-rule estimate
(cf.~\cite[p.~365]{runst}) applied to the function $x\mapsto x^{2/p}$,
\[
\|w\|_{H^\theta_{p}(\CO)}
=
\big\|G^{2/p}\big\|_{H^\theta_{p}(\CO)}
\le
C\,\|G\|_{H^{\theta p/2}_{2}(\CO)}^{2/p},
\]
and since $\theta<\frac2p$ we have $\frac{\theta p}{2}<1$, so that
$H^1_2(\CO)\hookrightarrow H^{\theta p/2}_2(\CO)$. Raising to the power $p$
yields \eqref{eq:klausmeier-general}.

The chain rule just used requires $\sigma:=\frac2p\le1$, i.e. $p\ge2$. For the
entropy form \ref{klausmeier-entropy}, applied with $p=q\in(\frac43,2)$, we also
need $1<p<2$, where $\sigma>1$. There we bound the Slobodeckij seminorm instead,
using $W^{\theta,p}=B^\theta_{p,p}\hookrightarrow F^\theta_{p,2}=H^\theta_p$
(valid as $p\le2$). By $|x^\sigma-y^\sigma|\le\sigma\max(x,y)^{\sigma-1}|x-y|$
applied to $w=G^\sigma$ and H\"older with $\frac1p=\frac1a+\frac1b$,
$[w]_{W^{\theta,p}}\le\sigma\|G^{\sigma-1}\|_{L^a}[G]_{W^{\theta,b}}$. Choosing
$b\in(p,\frac2\theta)$ --- non-empty since $\theta<\frac2p$ --- and $a$ by
$\frac1a=\frac1p-\frac1b$, one has $[G]_{W^{\theta,b}}\le C\|G\|_{H^1_2}$ (as
$\theta-\frac2b\le0$) and $\|G^{\sigma-1}\|_{L^a}\le C\|G\|_{H^1_2}^{\sigma-1}$
(by $H^1_2\hookrightarrow L^r$, $r<\infty$, in 2D). Raising to the power $p$ and
using $p(\sigma-1)=2-p$,
\[
\|w\|_{H^\theta_p(\CO)}^{p}
\le
C\,\|G\|_{H^1_2}^{p(\sigma-1)+p}
=
C\,\|G\|_{H^1_2}^{2},
\]
which is again \eqref{eq:klausmeier-general}. Note that the total homogeneity is
equal to $2$ in both cases, as it has to be by scaling.

For \ref{klausmeier-entropy} it remains to bound the lower-order term
$\int_\CO w^{q}\,dx$. Lemma~\ref{lem:GNabsorb}, applied with $p=\mu=\kappa=q$,
for which
\[
\Lambda=\Big(1-\frac1q\Big)\frac{2q}{q}=\frac{2(q-1)}{q}<2
\qquad\mbox{for every }q>1,
\]
gives, for every $\varepsilon>0$,
\[
\int_\CO w^{q}\,dx
\le
\varepsilon\,\big\|\nabla w^{q/2}\big\|_{L^2}^2
+
C_\varepsilon\big(1+\|w\|_{L^1}^{q}\big).
\]
Finally, the elementary pointwise inequality $x\le e+(x\ln x-x)$, $x\ge0$,
yields $\|w\|_{L^1}\le e\,|\CO|+\phi(w)$, and \eqref{eq:klausmeier-entropy}
follows. Assertion \ref{klausmeier-energy} is \eqref{eq:klausmeier-general}
with $p=q+1$.
\end{proof}

The following interpolation estimate is repeatedly used in the proof of
compactness.

\begin{proposition}\label{propo001}
Let $1\le r<q+1$, $\delta<0$, and $m<\infty$ satisfy $\frac1r
\le
-\frac{\delta}{2}
+\frac1m.$ Then,
\[
\|\xi\|_{L^m(0,T;H^\delta_r)}
\le
C
\left(
\|\xi\|_{L^\infty(0,T;H^{-1}_2)}
+
\|\xi\|_{L^{q+1}(0,T;L^{q+1})}
\right).
\]
\end{proposition}

\begin{proof}
The estimate follows directly from real interpolation between
\[
L^\infty(0,T;H^{-1}_2)
\quad\text{and}\quad
L^{q+1}(0,T;L^{q+1}),
\]
which yields the stated relation $\frac1r
=
-\frac{\delta}{2}
+\frac1m.$
\end{proof}

Finally, we record a weighted Young inequality that is used in the
entropy estimates.

\begin{theorem}\label{modified}
For every $\varepsilon>0$, there exists a constant
$C_\varepsilon>0$ such that
\[
uv
\le
\varepsilon e^u
+
C_\varepsilon
\bigl(
v\ln v-v+1
\bigr),
\qquad
u\in\mathbb R,\;
v>0.
\]
\end{theorem}

\begin{proof}
Applying the Fenchel--Young inequality to the convex function
$f(x)=e^x$ gives
\[
uv
\le
e^u
+
v\ln v-v.
\]
Replacing $u$ by $u+\ln\varepsilon$ and absorbing the resulting constant
into $C_\varepsilon$ yields the desired estimate.
\end{proof}

\medskip

\section*{Funding}

The first author acknowledges the financial support of the Austrian Science Fund (FWF, Project No.~P32295), the second author acknowledges the ANRF Early Career Research Grant (Grant No.~ANRF/ECRG/2025/002863/PMS), and the third author acknowledges the DST--INSPIRE Faculty Research Grant (Reg. No.~IFA21-MA158).

\section*{Conflict of Interest}

The authors declare that they have no conflict of interest.

\section*{Data Availability}

No datasets were generated or analysed during the current study. Data sharing is therefore not applicable to this article.

\end{document}